\documentclass[11pt]{amsart}
\usepackage[a4paper,margin=28mm]{geometry}
\usepackage{tikz-cd}
\usepackage{xcolor}
\usepackage{lineno}
\usepackage{amsmath,amssymb,mathrsfs}
\usepackage[shortlabels]{enumitem}
\usepackage{microtype}

\usepackage[
    pagebackref=true,
    colorlinks=false,
    pdfborder={0 0 1},
    linkbordercolor={1 0 0},
    citebordercolor={0 1 0},
    urlbordercolor={0 1 1}
]{hyperref}

\newtheorem{theorem}{Theorem}[section]
\newtheorem{lemma}[theorem]{Lemma}
\newtheorem{proposition}[theorem]{Proposition}

\newtheorem{setting}[theorem]{Setting}

\newtheorem{problem}[theorem]{Problem}
\theoremstyle{definition}

\theoremstyle{remark}
\newtheorem{remark}[theorem]{Remark}
\numberwithin{equation}{section}
\setlist[enumerate]{label=\textup{(\roman*)},leftmargin=*,itemsep=3pt}
\title[Matsumura's extension problem]
{Matsumura's extension problem for pluricanonical forms in K\"ahler families II: Fujiki
one-parameter degeneration case}
\author{Jian Chen}
\address{School of Mathematics and Statistics, Central China Normal University,
Wuhan 430079, People's Republic of China}
\email{jian-chen@whu.edu.cn}

\author[Sheng Rao]{Sheng Rao}
\address{Sheng Rao, Department of Mathematics, Wuhan University, Hubei, Wuhan 430074, China}
\email{likeanyone@whu.edu.cn}

\author[Kai Wang]{Kai Wang}
\address{Kai Wang, School of Mathematics and statistics, Wuhan University, Wuhan 430072, China}
\email{kaiwang@whu.edu.cn}

\date{\today}

\thanks{The first named author is supported by  NSFC  (Grant No. 12601144). The second and third named authors are partially supported by NSFC (Grant No. 12271412, W2441003, 12671107) and Hubei Provincial Innovation Research Group Project (Grant No. 2025AFA044).}

\begin{document}
\begin{abstract}
Continuing our previous work, we combine pluripotential theory
with the K\"ahler minimal model program to prove that, for a Fujiki
one-parameter degeneration with relatively nef canonical bundle,
the restriction maps for pluricanonical bundles are surjective
in every cohomological degree after shrinking the base.
In particular, this gives an affirmative answer to Matsumura's
extension problem for pluricanonical sections in K\"ahler
one-parameter degenerations.
For a K\"ahler one-parameter degeneration, we also prove that
the canonical bundle of the total space is relatively semiample
near the central fiber if it is nef on each irreducible component
of the central fiber and abundant on one smooth fiber.
Combined with OpenAI's announced results on the K\"ahler
abundance conjecture, this also gives an affirmative answer
to Matsumura's problem.

\end{abstract}
\maketitle

\setcounter{tocdepth}{1}
\tableofcontents

\section{Introduction}

In this paper, we continue our study of Matsumura’s problem on the extension of pluricanonical sections from the central fiber of a K\"ahler  one-parameter degeneration, initiated in \cite{CRW26I}.  We develop two directions from \cite{CRW26I}: one based
on pluripotential theory, and the other on the deformation behavior of
positivity properties of canonical bundles in families.

\begin{problem}[{Matsumura's problem \cite[Problem 1.8]{Mat22}}]\label{prop-matsu}
Let $\pi:\mathcal{X}\to\Delta$ be a K\"ahler one-parameter degeneration.
Assume that $K_{\mathcal{X}}$ is $\pi$-nef. Can every section in $H^0\bigl(X_0,\mathcal O_{X_0}(K_{\mathcal{X}}^m)\bigr)$ be extended to one in $H^0(\mathcal{X},K_{\mathcal{X}}^m)$, after replacing
$\Delta$ by a smaller disk if necessary?
\end{problem}

\subsection{Notions and assumptions}
Throughout this paper, let $\Delta$ denote the unit disk in $\mathbb C$ centered at $0$ with coordinate $t$.
\subsubsection{Families}
We call a proper surjective morphism $\pi:\mathcal{X}\to\Delta$ with connected compact complex analytic fibers a \emph{family} over $\Delta$, where $\mathcal{X}$ is a normal complex analytic space, and write $X_t:=\pi^{-1}(t)$. If this morphism is a submersion, we call it a \emph{smooth family}. We call the family \emph{K\"ahler} if there exists a smooth real $d$-closed $(1,1)$-form $\Omega$ (also referred to as a  \emph{relative K\"ahler form}) on $\mathcal{X}$ whose restriction to every fiber is a K\"ahler form. After shrinking $\Delta$, the total space is itself K\"ahler. If all fibers are K\"ahler, we call it a \emph{fiberwise K\"ahler family}.   We call the family
\emph{Fujiki} if it is bimeromorphic over its base
to a  K\"ahler family (in analogy with compact complex
manifolds in the Fujiki class $\mathscr{C}$, which are
bimeromorphic to compact K\"ahler manifolds).

 By a \emph{one-parameter degeneration} we mean a family  $\pi:\mathcal{X}\to\Delta$  from a connected complex manifold $\mathcal{X}$, such that $\pi$ is smooth over $\Delta\setminus\{0\}$ and the central fiber $X_0:=\pi^{-1}(0)$ is a simple normal crossing divisor. By a \emph{K\"ahler one-parameter degeneration} we mean such a family that is K\"ahler.  By a \emph{Fujiki one-parameter degeneration} we mean such a family that is Fujiki.

\subsubsection{Pluripotential theory}

We refer the reader to \cite[Part I]{Vr89}, \cite[\S\  1]{FS90}, \cite[\S\  4]{BG13},
\cite[\S\  3]{CHP16} and \cite[\S\  3]{GK20}
 for the notions of smooth functions,
Bott--Chern classes,  local potentials and other notions of the potential theory on singular complex
spaces.
Let $X$ be a reduced complex space. We denote
by $\mathcal A_X^0$ the sheaf of smooth real-valued functions
on $X$, where smoothness is understood via local embeddings into
complex Euclidean spaces. Let
$\mathcal{PH}_X\subset\mathcal A_X^0$ be the sheaf of real
pluriharmonic functions, i.e., the sheaf of local real parts
of holomorphic functions.

A \emph{real $(1,1)$-form with smooth local potentials} on $X$
is a global section $\vartheta$ of
$\mathcal A_X^0/\mathcal{PH}_X$. Thus there is an open cover
$\{U_j\}$ of $X$ and smooth real-valued functions
$\varphi_j$ on $U_j$ such that
$\varphi_j-\varphi_k\in\mathcal{PH}_X(U_j\cap U_k)$.
We write $\vartheta|_{U_j}=dd^c\varphi_j$, where
$d^c=\frac{\sqrt{-1}}{2}(\bar\partial-\partial)$ and thus
$dd^c=\sqrt{-1}\partial\bar\partial$.
We define the (real) \emph{Bott--Chern cohomology group} of $X$ by $H_{\rm{BC}}^{1,1}(X):=H^1(X,\mathcal{PH}_X).$
A form $\vartheta$ with smooth local potentials represents  a
{Bott--Chern class} $[\vartheta]\in H_{\rm{BC}}^{1,1}(X)$
via the natural connecting homomorphism.  Since $\mathcal A_X^0$ is fine, each
Bott--Chern class admits a representative with smooth local
potentials.
Two forms with smooth local potentials represent the same
Bott--Chern class iff their difference is $dd^c u$ for some
smooth real-valued function $u$ on $X$.

A real $(1,1)$-form with smooth local potentials is called a
\emph{K\"ahler form} if it has local potentials that extend (via local embeddings)
 to smooth strictly plurisubharmonic
functions. A \emph{K\"ahler class} is a Bott--Chern class
admitting a K\"ahler form as a representative.
On a compact K\"ahler space $X$, the set of K\"ahler classes
in $H_{\rm{BC}}^{1,1}(X)$ is an open convex cone
\cite[Proposition 3.8]{GK20}, called the \emph{K\"ahler cone}.
A class is \emph{nef} if it belongs to the closure of the
K\"ahler cone.
Let $X$ be a K\"ahler space, not necessarily compact, and fix
a K\"ahler form $\omega$ on $X$. A class $[\vartheta]$ is
\emph{nef with respect to $\omega$} if, for each
$\varepsilon>0$, there is a smooth real-valued function
$u_\varepsilon$ on $X$ such that
\[
 \vartheta+\varepsilon\omega+dd^c u_\varepsilon>0,
\]
where the inequality means that the LHS is a
K\"ahler form on $X$. When $X$ is compact, this notion is
independent of the choice of $\omega$ and is equivalent to
nefness defined by the closure of the K\"ahler cone.

 For a morphism
$g$, we write $\equiv_g$ for numerical equality on the compact
curves contracted by $g$. When a line bundle $L$ occurs in an
expression for a class, it denotes $c_1(L)$. For a
$\mathbb Q$-Cartier divisor $D$, we write
\[
 [D]=\frac{1}{m}c_1(\mathcal O_X(mD)),
\]
where $m$ is a positive integer such that $mD$ is Cartier. We
extend this notation by $\mathbb R$-linearity to
$\mathbb R$-Cartier divisors. In expressions involving currents,
$[D]$ denotes the current of integration associated with $D$.
Let $h$ be a smooth Hermitian metric on a line bundle $L$. The curvature form is
locally given by $\theta_h=-dd^c\log|e|_h^2$, where $e$ is a
local holomorphic frame of $L$. Thus $\theta_h$ represents
$2\pi c_1(L)$.

\subsection{Main results}

Our first main result, obtained using pluripotential theory
(together with the K\"ahler minimal model program), gives an
affirmative answer to Problem \ref{prop-matsu}.   In fact, we show that, for a Fujiki
one-parameter degeneration with relatively nef canonical bundle,
the restriction maps for pluricanonical bundles are surjective
in every cohomological degree. In particular, this extends the results of Deng--Ning--Wang--Zhou
\cite[Theorem 1.1]{DNWZ26} and of the authors
\cite[Theorem 1.2]{CRW26I} for smooth K\"ahler families in
cohomological degree $q=0$.

\begin{theorem}[=Theorem \ref{thm-main}]\label{Fuji thm-main}
Let $\pi:\mathcal X\to\Delta$ be a Fujiki one-parameter degeneration.
Assume that $K_{\mathcal X}$ is $\pi$-nef.
Then, after shrinking $\Delta$ around $0$, the restriction map
\begin{equation}
 H^q(\mathcal X,K_{\mathcal X}^{\otimes m})
 \longrightarrow H^q(X_0,K_{\mathcal X}^{\otimes m}|_{X_0})
\end{equation}
is surjective for all integers $m\geq1$ and $q\geq0$.
\end{theorem}

We now outline the proof strategy for Theorem
\ref{Fuji thm-main}.
Inspired by Koll\'ar's treatment on Moishezon morphisms
\cite[Proof of Theorem 28, (29.2)]{K22}, we first construct,
after a finite base change, a crepant K\"ahler model by running
a K\"ahler minimal model program with scaling
(Proposition \ref{prop-model}). In this construction, we use
the transcendental base-point-free and finiteness theorems of
Hacon--Xie \cite[Theorems 1.4 and 5.15.(2)]{HX26}, as well as
Fujino's results on bounded anticanonical degrees
\cite[Theorem 13.1]{Fu23} and the existence of flips
\cite[Theorem 1.14]{Fu22}.  We then obtain the required positivity
of the canonical bundle by combining the crepant relation and
the $\pi$-nefness of $K_{\mathcal X}$. Using this positivity
and pluripotential theoretic methods, we then construct a
singular Hermitian metric on the pullback of the canonical
bundle to a common resolution, with semipositive curvature and
zero Lelong numbers along the central fiber
(Proposition \ref{prop-metric}). Finally, Matsumura's
torsion freeness theorem \cite[Corollary 1.5]{Mat22}, together
with Wells' injectivity theorem \cite[Theorem 3.1.(c)]{Wel74},
gives the torsion freeness of
$R^q\pi_*K_{\mathcal X}^{\otimes m}$ at $0$, from which the
surjectivity follows.

The following proposition is one of the key ingredients in the
proof of Theorem \ref{Fuji thm-main}.  Its proof uses the K\"ahler minimal model program with scaling
and the $\pi$-nefness of $K_{\mathcal X}$.

\begin{proposition}[=Proposition \ref{prop-model}]
Let $\pi:\mathcal X\to\Delta$ be a Fujiki one-parameter degeneration
such that $K_{\mathcal X}$ is $\pi$-nef. After shrinking $\Delta$
around $0$, there is a finite morphism
$\sigma:\Delta'\to\Delta$, $t=s^d$, $d\geq1$, inducing the base change
\[
\begin{tikzcd}
 \mathcal X'
 \arrow[r, "\rho"]
 \arrow[d, "\pi'"']
 &
 \mathcal X
 \arrow[d, "\pi"]
 \\
 \Delta'
 \arrow[r, "\sigma"']
 &
 \Delta
\end{tikzcd}
\]
with the following
properties, where
  $\mathcal X':=\mathcal X\times_\Delta\Delta'$ (which is normal  Gorenstein),  $\rho:\mathcal X'\to\mathcal X$ and
$\pi':\mathcal X'\to\Delta'$ are the  projections, respectively.
\begin{enumerate}[\rm{(}i\rm{)}]
\item
There is a diagram of proper modifications over $\Delta'$
\[
\begin{tikzcd}
 \mathcal X'
 \arrow[dr, "\pi'"']
 &
 \widehat{\mathcal X}
 \arrow[l, "b"']
 \arrow[r, "p"]
 \arrow[d]
 &
 \mathcal X_{\rm{K}}
 \arrow[dl]
 \\
 & \Delta' &
\end{tikzcd}
\]
such that the morphism $\mathcal X_{\rm{K}}\to\Delta'$
is proper and surjective with connected fibers, and the following crepant relation holds
\begin{equation}
 b^*K_{\mathcal X'/\Delta'}\cong p^*K_{\mathcal X_{\rm{K}}/\Delta'},
\end{equation}
where $\widehat{\mathcal X}$ is a  K\"ahler manifold and
$\mathcal X_{\rm{K}}$ is a normal Gorenstein K\"ahler space with
terminal singularities.
\item
Let $\theta$ be the curvature of a smooth Hermitian metric on $K_{\mathcal X_{\rm{K}}}$
and let $\omega_{\rm{K}}$ be a K\"ahler form on $\mathcal X_{\rm{K}}$.
After shrinking $\Delta'$, for each $\varepsilon>0$,  there
is a smooth function $P$ on $\mathcal X_{\rm{K}}$ such that
\begin{equation}
 \theta+\varepsilon\omega_{\rm{K}}+\sqrt{-1}\partial\bar\partial P>0 .
\end{equation}
\end{enumerate}
\end{proposition}

The following proposition is another key ingredient in the proof
of Theorem \ref{Fuji thm-main}. The proof of the vanishing of Lelong numbers is inspired by the
uniform estimates developed in \cite{CRW26I}.
In particular, the uniform exponential integrability
and the comparison estimate in \cite[Lemma 2.6 and Proposition 2.9 ]{CRW26I}
provide the key ideas for controlling the normalized
Monge--Amp\`ere equations even when the volumes of the perturbed
K\"ahler classes tend to zero.

We use the Yau's theorem \cite[Theorem 1
and Theorem 4]{Yau78} to construct smooth boundary data by solving the complex Monge--Ampère equation on the boundary fibers, while use the Guan--Li theorem \cite[Theorem 1.1] {GL10} to solve the corresponding Dirichlet problems on the total space with these prescribed boundary data.
Then we combine the comparison
principle, Green function estimates and integration by parts
arguments with weighted $L^2$ estimates derived from the
Bochner--Kodaira--Nakano inequality
\cite[Chapters VII--VIII]{Dem12} to give these solutions a uniform bound.
Finally, using Skoda's integrability theorem \cite[Proposition 7.1]{Sko72} and the semicontinuity theorem
of Demailly--Koll\'ar \cite{DK01}, together with the local
compactness of quasi-plurisubharmonic functions, we construct a
limiting potential and show that its Lelong numbers vanish along the resolved central fiber.

\begin{proposition}[=Proposition \ref{prop-metric}]\label{intr-prop-metric}
Let \(\pi\colon\mathcal X_{\mathrm K}\to\Delta\) be a proper surjective
holomorphic map with connected fibers from a normal Gorenstein
K\"ahler space with canonical singularities. Let \(\theta\) be the
curvature of a smooth Hermitian metric \(h_{\mathrm K}\) on
\(K_{\mathcal X_{\mathrm K}}\), and let \(\omega_{\mathrm K}\) be a
K\"ahler form on \(\mathcal X_{\mathrm K}\). Suppose that on a fixed
neighborhood of the central fiber, for every \(\varepsilon>0\)
there exists a smooth real function \(P_\varepsilon\) such that
\[
 \theta+\varepsilon\omega_{\mathrm K}
   +\sqrt{-1}\partial\bar\partial P_\varepsilon>0 .
\]
Let \(q\colon\widehat{\mathcal X}\to\mathcal X_{\mathrm K}\) be a
log resolution with \(\widehat{\mathcal X}\) K\"ahler, resolving
also the support of the central fiber, and put \(f=\pi\circ q\).
After shrinking \(\Delta\), the line bundle \(q^*K_{\mathcal X_{\mathrm K}}\)
admits a singular Hermitian metric whose curvature current is
semipositive and whose Lelong numbers vanish at every point of
\(f^{-1}(0)\).
\end{proposition}

We obtain our second main result by studying the behavior of
canonical nefness and semiampleness in families. It gives another
affirmative answer to Problem \ref{prop-matsu} under the additional
assumption that the canonical bundle of one smooth fiber is abundant. In fact, we show that, after shrinking the
base, the canonical bundle of the total space is relatively
semiample and admits a smooth Hermitian metric with
semipositive curvature. In particular, combined with OpenAI's announced results on the K\"ahler
abundance conjecture, this gives another affirmative answer
to Matsumura's problem (see Remark \ref{rk-oai-abdan}).

\begin{theorem}[{=Theorem \ref{thm-matsu-abundantExtension}}]
\label{thm-matsu-abundantExtension-intro}
Let $\pi:X\to\Delta$ be a K\"ahler one-parameter degeneration with $X_0=\sum_{i=1}^kD_i$.
Suppose that
$K_{\mathcal{X}/\Delta}|_{D_i}$ is nef for each $i$, and that
 there exists a base point $\xi\neq 0$ such that $K_{X_{\xi}}$ is \emph{abundant}, i.e.,
\begin{equation}
\label{eq-matsu-oneFiberAbundance-intro}
\kappa(X_{\xi},K_{X_{\xi}})=\nu(X_{\xi},K_{X_{\xi}}).
\end{equation}
Then after shrinking the disk centered at $0$, there exists an
integer $d\geq1$ such that
\begin{enumerate}[\rm{(}i\rm{)}]
\item\label{item-matsu-conclusionRelativeGeneration-intro}
$K_X^{\otimes d}$ is generated relative to
$\pi:X\to\Delta$;

\item\label{item-matsu-conclusionSemipositiveMetric-intro}
$K_X$ carries a smooth Hermitian metric with
semipositive curvature;

\item\label{item-matsu-conclusionTorsionFreeness-intro}
for every $m\geq1$ and $q\geq0$,
\[
  R^q\pi_*K_X^{\otimes m}
\]
is torsion free, and thus locally free on $\Delta$;

\item\label{item-matsu-conclusionExtension-intro}
for every $m\geq1$, the restriction map
\[
  H^0(X,K_X^{\otimes m})
  \longrightarrow H^0(X_0,K_X^{\otimes m}|_{X_0})
\]
is surjective.
\end{enumerate}
\end{theorem}

For the proof of Theorem \ref{thm-matsu-abundantExtension-intro},
we first use the stability of canonical nefness and semiampleness
in families, together with the equivalence of abundance and
semiampleness for nef canonical bundles
(Lemma \ref{lem-abun=semiam}), to deduce that $K_{X_t}$ is
semiample for each $t\in\Delta$ with $t\neq0$. We then combine
Fujino's finite generation theorem \cite[Theorem 1.22]{Fu22}
with the relative semiampleness criterion (Lemma
\ref{lem-matsu-relativeSemiampleness}) to obtain the relative
semiampleness of $K_X$ after shrinking $\Delta$. The resulting
smooth Hermitian metric with semipositive curvature on $K_X$
allows us to apply Matsumura's torsion freeness and extension
theorems \cite[Corollaries 1.5 and 1.9]{Mat22} to obtain the
remaining conclusions.

The rest of the paper is organized as follows. In Section \ref{sec-main}, we prove the extension theorem for
Fujiki one-parameter degenerations in all cohomological degrees,
using a crepant K\"ahler model and a singular Hermitian metric
constructed in the next two sections.   In Section \ref{sec-fujikiModel}, we
construct a crepant K\"ahler model via the K\"ahler minimal model program and study the positivity of its
canonical bundle. In Section \ref{sec-metric}, we construct a
singular Hermitian metric with semipositive curvature and zero
Lelong numbers along the central fiber, using complex Monge--Amp\`ere equations and
pluripotential estimates. Finally, in Section
\ref{sec-matsu-questionsAbundant}, we study relative
semiampleness and extension for K\"ahler one-parameter
degenerations.

\section{Extension for Fujiki one-parameter degenerations}
\label{sec-main}

In this section, we show that, for Fujiki one-parameter
degenerations, the restriction maps for pluricanonical bundles are
surjective in every cohomological degree. In particular, when $\pi$ is a K\"ahler one-parameter
degeneration and $q=0$,  we answer Problem \ref{prop-matsu} affirmatively.

\begin{theorem}\label{thm-main}
Let $\pi:\mathcal X\to\Delta$ be a Fujiki one-parameter degeneration.
Assume that $K_{\mathcal X}$ is $\pi$-nef.
Then, after shrinking $\Delta$ about $0$, the restriction map
\begin{equation}\label{eq-higher}
 H^q(\mathcal X,K_{\mathcal X}^{\otimes m})
 \longrightarrow H^q(X_0,K_{\mathcal X}^{\otimes m}|_{X_0})
\end{equation}
is surjective for all integers $m\geq1$ and $q\geq0$.
\end{theorem}

For the proof of Theorem \ref{thm-main}, the key tools are
Proposition \ref{prop-model} in Section \ref{sec-fujikiModel} and
Proposition \ref{prop-metric} in Section \ref{sec-metric}.
After a finite base change, Proposition \ref{prop-model} provides a
K\"ahler model $\mathcal X_{\rm{K}}$ of $\mathcal X'$ and a common
resolution on which the pullbacks of the relative canonical bundles
of $\mathcal X'$ and $\mathcal X_{\rm{K}}$ are isomorphic. We then use Proposition \ref{prop-metric} to equip the common
pullback line bundle on this resolution with a singular Hermitian
metric whose curvature current is semipositive and whose Lelong
numbers vanish along the central fiber. Then we  apply Matsumura's torsion freeness theorem \cite[Corollary 1.5]{Mat22} to obtain the desired extension.

\newcounter{fujikistep}
\begin{proof}[Proof of Theorem \ref{thm-main}]
We first apply Proposition \ref{prop-model} and keep its notation.  Set
$g=\rho\circ b:\widehat{\mathcal X}\to\mathcal X$ and
$f=\pi'\circ b:\widehat{\mathcal X}\to\Delta'$.
Thus $g$ is a proper surjective morphism of complex manifolds
of the same dimension and $\pi\circ g=\sigma\circ f$. Let $\mathcal X_{{\rm K},0}$ denote the central fiber of the map
$\mathcal X_{\rm K}\to\Delta'$.
After further blowups with smooth centers on
$\widehat{\mathcal X}$, we may assume that $p$ is a log resolution
of the pair $(\mathcal X_{\rm K},\mathcal X_{{\rm K},0})$, i.e., $\widehat{\mathcal X}$ is smooth and
\[
 \operatorname{Exc}(p)\cup
 \operatorname{Supp}\bigl(p^{-1}(\mathcal X_{{\rm K},0})\bigr)
\]
is a simple normal crossings divisor.  After these blowups, we continue to denote the resulting smooth
space and the induced morphisms to $\mathcal X'$ and
$\mathcal X_{\rm K}$ by $\widehat{\mathcal X}$, $b$ and $p$,
respectively.

Note that  $\mathcal X'$ is the principal Cartier divisor
defined by $t\circ\pi-s^d$ in $\mathcal X\times\Delta'$.
Then by the adjunction formula and the formula for canonical bundle of a product space, we have $K_{\mathcal X'/\Delta'}\cong\rho^*K_{\mathcal X/\Delta}$.   Thus it follows from the crepant relation \eqref{eq-crepant}  that
\[
 L:=g^*K_{\mathcal X}
 \cong b^*K_{\mathcal X'/\Delta'}
 \cong p^*K_{\mathcal X_{\rm{K}}/\Delta'}
 \cong p^*K_{\mathcal X_{\rm{K}}}.
\]
By part \ref{item-modelCrepant} of Proposition \ref{prop-model},
$\mathcal X_{\rm{K}}\to\Delta'$ is proper and surjective with
connected fibers.
Then we  may use the positivity
\eqref{eq-positive} and Proposition \ref{prop-metric} to obtain a
singular Hermitian metric $h$ on $L$ with semipositive curvature
current and zero Lelong numbers along $f^{-1}(0)$. We may shrink $\Delta$
around $0$ and replace $\Delta'$ by $\sigma^{-1}(\Delta)$ such that
$h$ is defined on $\widehat{\mathcal X}$.

\medskip\noindent\textbf{Step 1.} \emph{torsion freeness at the origin}

Fix $m\geq1$.  By Skoda's integrability theorem \cite[Proposition 7.1]{Sko72}, we have
$\mathcal I(h^{m-1})_x=\mathcal O_{\widehat{\mathcal X},x}$ for each $x\in f^{-1}(0)$. Clearly, the image of the
support of $\mathcal O_{\widehat{\mathcal X}}/\mathcal I(h^{m-1})$ under $\pi\circ g$
is closed and does not contain $0$. Thus the multiplier ideal is trivial
over a neighborhood of $0$.
Since $\widehat{\mathcal X}$ is K\"ahler, we may apply
\cite[Corollary 1.5]{Mat22} to $\pi\circ g$ with the twist
$(L^{\otimes(m-1)},h^{m-1})$. We obtain that
\begin{equation}\label{tos-fr-matsu-KL}
     \bigl(R^j(\pi\circ g)_*
 (K_{\widehat{\mathcal X}}\otimes L^{\otimes(m-1)})\bigr)_0
 \quad\text{is torsion free for each }j\geq0.
\end{equation}

Note that  for each disk $U\subset\Delta$ centered at $0$, the
restriction $g:(\pi\circ g)^{-1}(U)\longrightarrow\pi^{-1}(U)$
is a proper surjective morphism of complex manifolds of the same  dimension.  Then we may apply   the injectivity theorem   \cite[Theorem 3.1.(c)]{Wel74} to obtain that the natural pullback induces
an injection
\[
 H^j(\pi^{-1}(U),K_{\mathcal X}^{\otimes m})
 \longrightarrow
 H^j\bigl((\pi\circ g)^{-1}(U),
 K_{\widehat{\mathcal X}}\otimes L^{\otimes(m-1)}\bigr).
\]
Then by passing to the direct limit,  we obtain an $\mathcal O_{\Delta,0}$-linear injection
\[
 (R^j\pi_*K_{\mathcal X}^{\otimes m})_0
 \hookrightarrow
 \bigl(R^j(\pi\circ g)_*
 (K_{\widehat{\mathcal X}}\otimes L^{\otimes(m-1)})\bigr)_0
\]  for each $j\geq0$.
 Thus
$(R^j\pi_*K_{\mathcal X}^{\otimes m})_0$ is torsion free for each $j\geq0$ by the torsion free condition \eqref{tos-fr-matsu-KL}.

\medskip\noindent\textbf{Step 2.} \emph{Surjectivity of the restriction map}

Since $t$ is a unit on $\Delta\setminus\{0\}$ and the stalk $(R^j\pi_*K_{\mathcal X}^{\otimes m})_0$ is torsion free for
each $j\geq0$, multiplication by $t$ is injective as a
morphism of sheaves on $\Delta$, i.e., we have
\begin{equation}\label{eq-injective}
 \ker\bigl(t:R^j\pi_*K_{\mathcal X}^{\otimes m}
 \longrightarrow R^j\pi_*K_{\mathcal X}^{\otimes m}\bigr)=0
 \qquad (j\geq0).
\end{equation}

Let $\iota:X_0\hookrightarrow\mathcal X$ be the natural inclusion.
Since $X_0$ is the Cartier divisor of $t\circ\pi$, we have
\begin{equation}\label{eq-fiberSequence}
 0\longrightarrow K_{\mathcal X}^{\otimes m}
 \xrightarrow{\ t\circ\pi\ }K_{\mathcal X}^{\otimes m}
 \longrightarrow
 \iota_*(K_{\mathcal X}^{\otimes m}|_{X_0})
 \longrightarrow0.
\end{equation}
For $q\geq0$, by the Leray spectral
sequence and Cartan's theorem B, we obtain the
 isomorphism
\[
 H^{q+1}(\mathcal X,K_{\mathcal X}^{\otimes m})
 \cong H^0(\Delta,R^{q+1}\pi_*K_{\mathcal X}^{\otimes m}).
\]
By \eqref{eq-injective}, multiplication
by $t$ on the RHS is injective. Thus the long exact cohomology
sequence associated with
\eqref{eq-fiberSequence}  gives the surjectivity of \eqref{eq-higher} for all
$m\geq1$ and $q\geq0$ on the same disk (one can  also apply \cite[Theorem 1.2]{FLR26} to obtain the surjectivity here).
\end{proof}

\section{A crepant K\"ahler model and positivity of the canonical bundle}
\label{sec-fujikiModel}
In this section, we construct a crepant K\"ahler model after a
finite base change and establish the nefness (in the noncompact setting) of its
canonical bundle. This is a key step in the proof of Theorem
\ref{thm-main}.

\begin{proposition}\label{prop-model}
Let $\pi:\mathcal X\to\Delta$ be a Fujiki one-parameter degeneration
such that $K_{\mathcal X}$ is $\pi$-nef. After shrinking $\Delta$
around $0$, there is a finite morphism
$\sigma:\Delta'\to\Delta$, $t=s^d$, $d\geq1$, inducing the base change
\[
\begin{tikzcd}
 \mathcal X'
 \arrow[r, "\rho"]
 \arrow[d, "\pi'"']
 &
 \mathcal X
 \arrow[d, "\pi"]
 \\
 \Delta'
 \arrow[r, "\sigma"']
 &
 \Delta
\end{tikzcd}
\]
with the following
properties, where
  $\mathcal X':=\mathcal X\times_\Delta\Delta'$ (which is normal  Gorenstein),  $\rho:\mathcal X'\to\mathcal X$ and
$\pi':\mathcal X'\to\Delta'$ are the  projections, respectively.
\begin{enumerate}[\rm{(}i\rm{)}]
\item\label{item-modelCrepant}
There is a diagram of proper modifications over $\Delta'$
\[
\begin{tikzcd}
 \mathcal X'
 \arrow[dr, "\pi'"']
 &
 \widehat{\mathcal X}
 \arrow[l, "b"']
 \arrow[r, "p"]
 \arrow[d]
 &
 \mathcal X_{\rm{K}}
 \arrow[dl]
 \\
 & \Delta' &
\end{tikzcd}
\]
such that the morphism $\mathcal X_{\rm{K}}\to\Delta'$
is proper and surjective with connected fibers, and the following crepant relation holds
\begin{equation}\label{eq-crepant}
 b^*K_{\mathcal X'/\Delta'}\cong p^*K_{\mathcal X_{\rm{K}}/\Delta'},
\end{equation}
where $\widehat{\mathcal X}$ is a  K\"ahler manifold and
$\mathcal X_{\rm{K}}$ is a normal Gorenstein K\"ahler space with
terminal singularities.
\item\label{item-modelPositive}
Let $\theta$ be the curvature of a smooth Hermitian metric on $K_{\mathcal X_{\rm{K}}}$
and let $\omega_{\rm{K}}$ be a K\"ahler form on $\mathcal X_{\rm{K}}$.
After shrinking $\Delta'$, for each $\varepsilon>0$,  there
is a smooth function $P$ on $\mathcal X_{\rm{K}}$ such that
\begin{equation}\label{eq-positive}
 \theta+\varepsilon\omega_{\rm{K}}+\sqrt{-1}\partial\bar\partial P>0 .
\end{equation}
\end{enumerate}
\end{proposition}

The remaining part of this section is devoted to proving Proposition \ref{prop-model}. We first outline the proof strategy and describe the
organization of the remainder of this section.
In Subsection \ref{sub-positivity}, following the arguments of
Demailly--P\u{a}un \cite[Proposition 3.3]{DP04} and
Vu \cite[Lemma 3.4]{Vu26}, we show how to extend positivity
from the irreducible components of a fiber to a neighborhood
of the entire fiber. We use this result both in the construction
of the K\"ahler model and in the proof of \ref{item-modelPositive}.

Motivated by Koll\'ar's treatment of Moishezon morphisms over
a disk \cite[Proof of Theorem 28, (29.2)]{K22}, we construct
in Subsection \ref{sec-preparation} a smooth semistable
K\"ahler model after a finite base change. Its relative canonical
bundle differs from the pullback of the relative canonical bundle
of the base-changed family by an effective exceptional divisor.
We run a minimal model program  with scaling to eliminate
this divisor while preserving the pullback of the relative
canonical bundle on common resolutions. We also choose a suitable scaling class and establish a uniform
positive lower bound for the scaling parameters as long as
$E_i\ne0$.

In Subsection \ref{sec-contraction}, we apply the transcendental
base-point-free theorem of Hacon--Xie \cite[Theorem 1.4]{HX26}
to construct a contraction on each irreducible component of the
central fiber. We then glue these contractions and extend the
resulting contraction over the shrinked base to construct the successive
divisorial contractions and flips.

Finally, in Subsection \ref{sub-termination}, we prove termination
of the MMP by studying the strict transforms of a fixed irreducible
component of the central fiber and applying the finiteness theorem
of Hacon--Xie \cite[Theorem 5.15.(2)]{HX26}. The final model is exactly  the desired crepant K\"ahler model $\mathcal X_{\rm{K}}$
in Proposition \ref{prop-model}.  We then construct the proper modifications $b$ and $p$
and establish the crepant relation \eqref{eq-crepant},
thus proving \ref{item-modelCrepant}.
To obtain \ref{item-modelPositive}, we combine the crepant
relation \eqref{eq-crepant} and the $\pi$-nefness of
$K_{\mathcal X}$ with the numerical criterion of
Vu \cite[Corollary 3.8]{Vu26} to establish the nefness of the
canonical bundle on each irreducible component of each reduced
fiber of the model. Lemma \ref{lem-fiberPositivity} then gives
the curvature estimate \eqref{eq-positive} required for
Proposition \ref{prop-metric}.

\subsection{Positivity of the total space near a fiber}\label{sub-positivity}

The following lemma may be viewed as an analogue of the
criterion for the existence of an open K\"ahler neighborhood
of a compact K\"ahler submanifold (e.g., \cite[Theorem 4.2]{C26}).
It applies to possibly singular fibers and also gives a relative
positivity result for nef classes.
We use it in Subsection \ref{sec-contraction} to construct the
contractions and in the proof of \ref{item-modelPositive} of
Proposition \ref{prop-model}.

\begin{lemma}\label{lem-fiberPositivity}
Let $f:Y\to\Delta$ be a proper surjective holomorphic map from a reduced
complex space, and let $\vartheta$ be a smooth representative of
a real Bott--Chern $(1,1)$-class on $Y$ with smooth local potentials.
\begin{enumerate}[\rm{(}i\rm{)}]
\item\label{item-fiberPositivityLocal}
Let $Y_t$ be a fiber of $f$. If $[\vartheta]$ restricts to a
K\"ahler class on each irreducible component of $(Y_t)_{\rm{red}}$,
then $[\vartheta]$ is K\"ahler on a neighborhood of $Y_t$.

\item\label{item-fiberPositivityRelative}
Assume that $Y$ is K\"ahler and that $[\vartheta]$ restricts to a
nef class on each irreducible component of $(Y_t)_{\rm{red}}$ for
each $t\in\Delta$. Fix a K\"ahler form $\omega$ on $Y$. After
shrinking $\Delta$ once, for each $\varepsilon>0$ there exists a
smooth function $P$ on $Y$ such that
\[
 \vartheta+\varepsilon\omega
 +\sqrt{-1}\partial\bar\partial P>0.
\]
\end{enumerate}
\end{lemma}

\begin{proof}
Let $\iota:U\hookrightarrow V\subset\mathbb C^N$ be a local
embedding of a reduced complex space, and let $\varphi$ be a
smooth local potential of a K\"ahler form $\omega$ on $U$. By
\cite[Lemma 2.1]{Vu26}, after shrinking $U$ and $V$, there is a
smooth strictly plurisubharmonic function $\psi$ on $V$ such
that $\iota^*(dd^c\psi)=\omega$.

Since $dd^c(\varphi-\psi\circ\iota)=0$ on $U_{\rm{reg}}$,
\cite[Proposition 1.1]{FS90} shows that, locally on $U$,
$\varphi-\psi\circ\iota=\operatorname{Re}h$ for a holomorphic
function $h$ on $U$. After shrinking $U$ and $V$ further, we
extend $h$ to a holomorphic function $\widetilde h$ on $V$.
Then $\psi+\operatorname{Re}\widetilde h$ is smooth and strictly
plurisubharmonic on $V$, and its restriction to $U$ is
$\varphi$.

We first prove \ref{item-fiberPositivityLocal}. Note that
$(Y_t)_{\rm{red}}$ is compact with finitely many irreducible
components. By assumption, $[\vartheta]|_{(Y_t)_{\rm{red}}}$
restricts to a K\"ahler class on each of these components.
Applying \cite[Proposition 3.3(ii)]{DP04} successively on the
compact complex space $(Y_t)_{\rm{red}}$, we conclude that
$[\vartheta]|_{(Y_t)_{\rm{red}}}$ is a K\"ahler class. Thus
there is a smooth real-valued function $v$ on
$(Y_t)_{\rm{red}}$ such that
$\vartheta|_{(Y_t)_{\rm{red}}}+dd^cv$ is a K\"ahler form on
$(Y_t)_{\rm{red}}$.
By \cite[Lemma 3.4]{Vu26}, there exist an open neighborhood
$U$ of $(Y_t)_{\rm{red}}$ in $Y$ and a smooth real-valued
function $w$ on $U$ such that $\vartheta|_U+dd^cw$ is a K\"ahler
form on $U$. This proves \ref{item-fiberPositivityLocal}.

We now prove \ref{item-fiberPositivityRelative}.
After shrinking $\Delta$ around $0$, we may assume that all
the data are defined over a neighborhood of $\overline\Delta$.
Fix $\varepsilon>0$. Since $[\vartheta]|_B$ is nef for each
irreducible component $B$ of each reduced fiber, the class
$[\vartheta+\varepsilon\omega]|_B$ is K\"ahler.
By \ref{item-fiberPositivityLocal} and the properness of $f$,
there are finitely many open subsets $U_\ell$ covering
$\overline\Delta$ and smooth functions $u_\ell$ on
$f^{-1}(U_\ell)$ such that
\[
 \vartheta+\varepsilon\omega+dd^cu_\ell>0.
\]
Choose a subordinate partition of unity $\{\chi_\ell\}$ on a
neighborhood of $\overline\Delta$ and set
\[
 u=\sum_\ell(\chi_\ell\circ f)u_\ell.
\]

Fix $y\in f^{-1}(\overline\Delta)$ and a local potential
$\varphi$ of $\vartheta+\varepsilon\omega$ near $y$.
In a local embedding, let $F$ be a holomorphic extension of
$t\circ f$, where $t$ is the coordinate on $\Delta$.
By the observation at the beginning of the proof, we may choose
smooth strictly plurisubharmonic extensions $\psi_\ell$ of
$\varphi+u_\ell$ in the same embedding for all indices $\ell$
such that $f(y)\in\operatorname{Supp}\chi_\ell$.
Then $\sum_\ell(\chi_\ell\circ F)\psi_\ell$ is a smooth local
extension of $\varphi+u$. Since all terms involving derivatives
of the weights vanish on $\ker dF$, its Levi form is positive
definite on $\ker dF$ (viewing $F$ as a local function on $\mathbb C^N$).  Then by adding $C|F|^2$ for sufficiently large $C>0$, we obtain a
strictly plurisubharmonic function near the image of $y$.
By compactness of $f^{-1}(\overline\Delta)$, a single constant
$C$ suffices. Thus
\[
 \vartheta+\varepsilon\omega
 +dd^c\bigl(u+C|t\circ f|^2\bigr)>0
\]
on $f^{-1}(\Delta)$.
 We then prove \ref{item-fiberPositivityRelative} by
setting $P=u+C|t\circ f|^2$.  This completes the proof of  Lemma \ref{lem-fiberPositivity}.
\end{proof}

\subsection{Semistable reduction and scaling}\label{sec-preparation}

In this subsection, we take the semistable reduction for the  K\"ahler model of the original family $\pi$, and prepare the construction of the MMP.
We first perform a finite base change and construct a smooth
semistable K\"ahler model. We then specify the inductive properties
to be preserved by the MMP and choose a suitable scaling class.
Finally, we establish a uniform positive lower bound for the
scaling threshold, as long as the transform of the exceptional
divisor is nonzero.

\subsubsection{The initial model}\label{sub-initial}

By the Fujiki assumption, there is a bimeromorphic map over
$\Delta$ from the total space of a K\"ahler family to $\mathcal X$. By eliminating the indeterminacy and taking further resolutions,  we may obtain a
proper modification $\widetilde{\mathcal X}\to\mathcal X$ from
a connected K\"ahler manifold (after shrinking $\Delta$).  By furthur shrinking $\Delta$, we may assume that the flat morphism  $\widetilde{\mathcal X}\to\Delta$  is smooth over $\Delta\setminus \{0\}$.

By the semistable reduction theorem
\cite[Chapter II]{KKMSD}
(see also \cite[Theorem 7.17]{KM98} and
\cite[Theorem 11.11]{PS08}), after shrinking $\Delta$, there
exist a finite morphism
\[
 \sigma:\Delta'\to\Delta,\qquad t=s^d,
\]
for some integer $d\geq1$, and a projective modification
\[
 p_1:\mathcal X_1\longrightarrow
 \widetilde{\mathcal X}\times_\Delta\Delta'
\]
such that $p$ is an isomorphism over
$\Delta'\setminus\{0\}$, $\mathcal X_1$ is smooth, and the
central fiber $X_{1,0}$ of the induced morphism
$\pi_1:\mathcal X_1\to\Delta'$ is a reduced simple normal
crossings divisor. In particular, near each point of $X_{1,0}$,
we can write $s=w_1\cdots w_r$ in local coordinates.

Note that $\widetilde{\mathcal X}\times_\Delta\Delta'$
is a closed  subspace of the K\"ahler manifold
$\widetilde{\mathcal X}\times\Delta'$ and thus K\"ahler. Then $\mathcal X_1$ is also
K\"ahler after shrinking again the base.  Set $\mathcal X':=\mathcal X\times_\Delta\Delta'$ and denote
the projections by $\rho:\mathcal X'\to\mathcal X$ and
$\pi':\mathcal X'\to\Delta'$. For each $s\in\Delta'$, set
$X'_s:=(\pi')^{-1}(s)$.
Clearly, both $\mathcal X'$ and
$\widetilde{\mathcal X}\times_\Delta\Delta'$ are irreducible (e.g., \cite[p. 30]{CRT25}).  Then the base change $\widetilde{\mathcal X}\times_\Delta\Delta'\to \mathcal X'$ of
$\widetilde{\mathcal X}\to\mathcal X$  is a proper
modification.
\[
\begin{tikzcd}[column sep=large, row sep=large]
 \mathcal X_1
 \arrow[r, "p_1"]
 \arrow[dr, "\mu"']
 \arrow[ddr, "\pi_1"']
 &
 \widetilde{\mathcal X}\times_\Delta\Delta'
 \arrow[r]
 \arrow[d]
 &
 \widetilde{\mathcal X}
 \arrow[d]
 \\
 &
 \mathcal X'
 \arrow[r, "\rho"]
 \arrow[d, "\pi'"']
 &
 \mathcal X
 \arrow[d, "\pi"]
 \\
 &
 \Delta'
 \arrow[r, "\sigma"']
 &
 \Delta
\end{tikzcd}
\]
Thus the composition
\[
 \mu:\mathcal X_1
 \xrightarrow{\,p_1\,}
 \widetilde{\mathcal X}\times_\Delta\Delta'
 \longrightarrow\mathcal X'
\]
is a proper modification over $\Delta'$.

We next analyze the singularities of $\mathcal X'$.
Since $X_0$ is a reduced simple normal crossings divisor, we
can choose local coordinates near each point of $X_0$ such
that $t\circ\pi=x_1\cdots x_r$. Thus $\mathcal X'$ has local
equation $x_1\cdots x_r=s^d$ along $X'_0$ and is smooth away
from $X'_0$.
By definition, $\mathcal X'$ is the hypersurface of the manifold $\mathcal X\times\Delta'$ defined by
$t(\pi(x))=s^d$, where $(x,s)\in\mathcal X\times\Delta'$.
Thus $\mathcal X'$ is Gorenstein.
Near $X'_0$, the singular locus of $\mathcal X'$ is contained
in the union of the sets $\{s=x_j=x_k=0\}$ for
$1\leq j<k\leq r$. Thus the singular locus has codimension at
least two. Since $\mathcal X'$ is Gorenstein, Serre's normality
criterion implies that $\mathcal X'$ is normal.
By the normality of $\mathcal X'$ and the local equation
above, it follows from \cite[Proposition 7.23.(2) and (4)]{KM98}
that $\mathcal X'$ has only canonical quotient singularities.

 Since $\mathcal X'$ is the
principal Cartier divisor defined by $t\circ\pi-s^d$ in
$\mathcal X\times\Delta'$, the adjunction formula gives
\begin{equation}\label{adjun-K-rho*}
     K_{\mathcal X'/\Delta'}\cong\rho^*K_{\mathcal X/\Delta}.
\end{equation}
Set $$L:=\mu^*K_{\mathcal X'/\Delta'}.$$ Since $\mathcal X'$
is Gorenstein with canonical singularities, for the resolution $\mu$, we have
\[
 \omega_{\mathcal X_1/\Delta'}
 \cong L\otimes\mathcal O_{\mathcal X_1}(E),
 \qquad E=\sum_j a_jF_j,\qquad a_j\in\mathbb Z_{\geq0},
\]
where the $F_j$ are the distinct prime components of $E$,
all of which are $\mu$-exceptional and meet $X_{1,0}$.
For each irreducible component $B$ of $X_{1,0}$, choose an
irreducible component $D$ of $X_0$ containing $(\rho\circ\mu)(B)$.
Since $K_\Delta$ is trivial, the isomorphism \eqref{adjun-K-rho*} implies that
$$L|_B\cong((\rho\circ\mu)|_B)^*(K_{\mathcal X}|_D),$$ and thus  $L|_B$ is nef by the $\pi$-nefness of $K_{\mathcal X}$.

\subsubsection{Inductive data}

Starting with
$L_1=L$ and $E_1=E$ on $\mathcal X_1$, we run an MMP over
$\Delta'$ with scaling of a K\"ahler class $\omega_1=\omega$.

Let $\phi_i:\mathcal X_1\dashrightarrow\mathcal X_i$ be the
composition of the preceding steps.  For each $s\in\Delta'$,
we denote by $X_{i,s}$ the fiber of
$\mathcal X_i\to\Delta'$ over $s$. Since these steps do not
extract divisors, there are open subsets
$V_i\subset\mathcal X_1$ and $U_i\subset\mathcal X_i$ such that
$\phi_i|_{V_i}:V_i\to U_i$ is an isomorphism and
$\mathcal X_i\setminus U_i$ has codimension at least two.
We define \emph{the strict transform of $L$} on $\mathcal X_i$ by
\begin{equation}\label{eq-strictTransform}
 L_i:=(j_i)_*
 \bigl((\phi_i|_{V_i})^{-1}\bigr)^*(L|_{V_i}),
 \qquad j_i:U_i\hookrightarrow\mathcal X_i.
\end{equation}
We will show that $L_i$ is a line bundle at each step.

Set $N=\dim\mathcal X_1$ and fix an integer $A>2N$.
At the $i$-th step, we construct a projective bimeromorphic contraction $g$ over $\Delta^{\prime}$ such that
$$
\left(K_{\mathcal{X}_i}+A L_i\right) \cdot C<0
$$
for each curve $C$ contracted by $g$. If $g$ is small, we perform the corresponding flip.
For $v>0$, set
\[
 H_i(v)=K_{\mathcal X_i}+A L_i+v\omega_i,
\]
where $\omega_i$ is the corresponding scaling class on
$\mathcal X_i$.

We denote by $E_i$ the strict transform of $E$ on $\mathcal X_i$.
At each step, we preserve the following properties (\emph{the inductive properties}).

\begin{enumerate}[\rm{(}i\rm{)}]
\item $\mathcal X_i$ is K\"ahler and terminal, the pair
$(\mathcal X_i,X_{i,0})$ is dlt, and $X_{i,0}$ is a reduced
Cartier divisor.

\item Each component of $X_{i,0}$ and each prime divisor in
$\operatorname{Supp}E_i$ is $\mathbb Q$-Cartier on the germ
along the central fiber.

\item The line bundle $L_i$ is nef on each component of $X_{i,0}$.

\item On a common resolution
\[
 \mathcal X_1\xleftarrow{\,r\,}\widehat{\mathcal X}
 \xrightarrow{\,h\,}\mathcal X_i,
\]
we have $r^*L\cong h^*L_i$.

\item\label{item-modelCanonical}
We have an isomorphism of rank-one reflexive sheaves
\[
 \omega_{\mathcal X_i/\Delta'}
 \cong L_i\otimes\mathcal O_{\mathcal X_i}(E_i),
\]
where $\omega_{\mathcal X_i/\Delta'}$ denotes the relative
canonical sheaf.

\item $H_i(u_i)$ is K\"ahler near the central fiber for some
$u_i>0$.
\end{enumerate}

Initially, $H_1(u_1)$ is K\"ahler near $X_{1,0}$ for $u_1$
sufficiently large. We stop the MMP as soon as $E_i=0$.

\subsubsection{Choice of the scaling class}

Let $\mathcal D_i$ be the finite set consisting of
$K_{\mathcal X_i}$, $L_i$, and the prime components of
$X_{i,0}$ and $E_i$. We choose the K\"ahler class
$\omega=\omega_1$ so that the following property holds for
$i=1$, and will show that it is preserved at each step.
For any one-cycle $Z$ with rational coefficients on $X_{i,0}$,
\begin{equation}\label{eq-rationalCycles}
 \omega_i\cdot Z=0\quad\Longrightarrow\quad
 J\cdot Z=0\ \text{for each }J\in\mathcal D_i.
\end{equation}

To choose $\omega$, we perturb a K\"ahler class on
$\mathcal X_1$ by small real linear combinations of the first
Chern classes of the elements of $\mathcal D_1$. After shrinking
$\Delta'$ if necessary, sufficiently small perturbations remain
K\"ahler.

Note that the group $H_2(X_{1,0},\mathbb Q)$ is countable. For each class that has nonzero intersection
with some $J\in\mathcal D_1$, the perturbations whose intersection
with that class is zero form a proper affine hyperplane. We choose
the perturbation outside the union of these countably many
hyperplanes. The resulting K\"ahler class $\omega$ satisfies
\eqref{eq-rationalCycles} for $i=1$.

\subsubsection{A uniform lower bound for the scaling thresholds}
We first give the following version of the negativity lemma \cite[Lemma 2.5]{HX26}.

\begin{lemma}[{\cite[Lemma 2.5]{HX26}}]\label{lem-negativity}
Let $f:Y\to S$ be a proper modification of normal complex
spaces, and let $D$ be an $f$-exceptional $\mathbb R$-Cartier
divisor. If $D\cdot C\geq0$ for each curve $C$ contracted by $f$,
then $D\leq0$.
\end{lemma}

\begin{proof}
By the analytic Chow lemma, there is (locally over $S$) a modification
$g:Z\to Y$ from a normal complex space such that $f\circ g$ is
projective.  By the projection formula and the numerical criterion for relative
nefness for projective morphisms, $g^*D$ is $(f\circ g)$-nef.
It is also $(f\circ g)$-exceptional such that
$(f\circ g)_*(-g^*D)=0$. Then applying the negativity lemma
\cite[Lemma 2.5]{HX26} to $-g^*D$, we obtain $g^*D\leq0$.
Pushing forward $g^*D\leq0$ by $g$, we then obtain the desired $D\leq0$.
\end{proof}

For each constructed model $\mathcal X_i$, we define the \emph{scaling threshold}
\[
 \lambda_i:=\inf\bigl\{v>0:
 H_i(v)\text{ is K\"ahler on a neighborhood of }X_{i,0}\bigr\}.
\]
By Lemma \ref{lem-fiberPositivity}
\ref{item-fiberPositivityLocal}, the class $H_i(v)$ is
K\"ahler near $X_{i,0}$ if and only if its restriction to
each irreducible component of $X_{i,0}$ is K\"ahler.
Since the K\"ahler cone of each such component is open
and convex (e.g., \cite[Proposition 3.8]{GK20}), and  $H_i(v)$
varies linearly with $v$ , the set above is an open interval
containing $u_i$.

\begin{lemma}\label{lem-scaling-bound}
Let $\mathcal X_i$ be a model in the above construction with
$E_i\ne0$. Suppose that, for each $k<i$, we have $\lambda_k>0$ and the
transformation formula \eqref{eq-transform} holds. Suppose also
that the inverse of each $k$-th step contracts no divisor and that
the $k$-th step contracts only components of $E_k$ for each $k<i$.
Then $\lambda_i$ admits a positive lower bound depending only
on the initial data and independent of $i$.
\end{lemma}

\begin{proof}
For each prime component $F_j$ of $E$ on the germ along
$X_{1,0}$, fix a point $x\in F_j\cap X_{1,0}$ and a local
branch of $F_j$ at $x$. Recall that $\mathcal X'$ has quotient singularities. Choose
a small Stein neighborhood $U$ of $\mu(x)$ that is isomorphic
to the quotient of a smooth Stein space by a finite group.   By the analytic Chow lemma and
resolution of singularities, there is a projective modification
\[
 \tau:Z\xrightarrow{\,w\,}\mu^{-1}(U)
 \xrightarrow{\,\mu\,}U
\]
with $Z$ smooth.
Note that
after shrinking $U$, a sufficiently large multiple $H$ (still denoted by $H$) of a
$\tau$-very ample Cartier divisor satisfies
\[
 H\cdot C\geq w^*\omega\cdot C
\]
for each curve $C$ contracted by $\tau$.

Since $U$ is locally $\mathbb Q$-factorial, after shrinking $U$
we may assume that $\tau_*H$ is $\mathbb Q$-Cartier. Set
$G:=\tau^*(\tau_*H)-H$. Then
\[
 \tau_*G=0
 \text{~and~}
 \bigl(-[G]-w^*\omega\bigr)\cdot C\geq0
\]
for each curve $C$ contracted by $\tau$.
Denote by $b_j$ the coefficient of $G$ along the strict
transform of the chosen branch of $F_j$. These choices are
independent of $i$.

Take a common resolution of the preceding steps
\[
 \mathcal X_1\xleftarrow{\,r\,}\widehat{\mathcal X}
 \xrightarrow{\,h\,}\mathcal X_i
\]
and set $q=\mu\circ r$. Summing \eqref{eq-transform} over
$k<i$, we obtain
\[
 h^*\omega_i=r^*\omega+[B_i],
\]
where $B_i$ is an $\mathbb R$-divisor and $B_1=0$.
Since none of the preceding steps extracts a divisor, the
differences of the canonical pullbacks in \eqref{eq-transform}
are $h$-exceptional. Thus $B_i$ is $h$-exceptional.
Moreover, since only components of the strict transforms of
$E$ are contracted, each $h$-exceptional prime divisor is
$q$-exceptional. Thus both $B_i$ and $h^*E_i$ are
$q$-exceptional.

Fix any $F_j$ that is not contracted by the preceding steps.
Over the corresponding neighborhood $U$, take a higher
resolution admitting a morphism $a:\widehat{\mathcal X}\to Z$
such that
\[
 r=w\circ a
 \text{~and~}
 q=\tau\circ a.
\]
Let $v>0$ be such that $H_i(v)$ is K\"ahler near $X_{i,0}$.
Since $q$ is proper and $h(q^{-1}(\mu(x)))\subset X_{i,0}$,
we may shrink $U$ such that $H_i(v)$ is K\"ahler on a
neighborhood of $h(q^{-1}(U))$.

By inductive property \ref{item-modelCanonical} and the
triviality of $K_{\Delta'}$, we have
$c_1(K_{\mathcal X_i})=c_1(L_i)+[E_i]$.
Together with $h^*L_i\cong q^*K_{\mathcal X'/\Delta'}$,
this gives
\[
 \begin{aligned}
 h^*H_i(v)
 &\equiv_q [h^*E_i]+v h^*\omega_i\\
 &= [h^*E_i+vB_i]+v a^*w^*\omega.
 \end{aligned}
\]
Consequently, we have
\[
 [h^*E_i+vB_i-va^*G]
 \equiv_q h^*H_i(v)+v a^*(-[G]-w^*\omega).
\]
Note that the class on the RHS has nonnegative intersection with each
curve contracted by $q$. Since the divisor on the LHS is
$q$-exceptional, Lemma \ref{lem-negativity} then gives
\[
 h^*E_i+vB_i-va^*G\leq0.
\]

Along the strict transform of the chosen branch of $F_j$,
the coefficients of $h^*E_i$, $B_i$ and $a^*G$ are
$a_j$, $0$ and $b_j$, respectively, since $F_j$ is not
contracted and $B_i$ is $h$-exceptional. Thus
\[
 a_j\leq vb_j.
\]
Taking $i=1$ and $v=u_1$ gives $b_j\geq a_j/u_1>0$
for each $j$ with $a_j>0$.
Since $E_i\ne0$, at least one prime component of $E$
is not contracted. Taking the infimum over $v$, we obtain
\begin{equation}\label{eq-geom-bound}
 \lambda_i\geq\min_{a_j>0}\frac{a_j}{b_j}>0.
\end{equation}
This completes the proof of Lemma \ref{lem-scaling-bound}.
\end{proof}

\subsection{Contractions and flips over the disk}\label{sec-contraction}

In this subsection, we construct the $i$-th step of the MMP
when $E_i\ne0$ and verify the inductive properties on
$\mathcal X_{i+1}$. We first construct a contraction on each
irreducible component of the central fiber $X_{i,0}$. We then
glue these contractions and extend the resulting contraction
to the total space after shrinking the base. Using the bound on
the anticanonical degrees of certain contracted rational curves
from \cite[Theorem 13.1]{Fu23} and a cohomological argument, we
show that $L_i$ and $\alpha$ descend to the target of the
contraction. Finally, we construct a divisorial contraction or
a flip. We study the transforms of the relevant classes and
verify the inductive properties.

\subsubsection{Contractions on the components of the central fiber}
\label{sub-contractions}

Write $X_{i,0}=\sum_jD_j$ and set $P=K_{\mathcal X_i}+A L_i$
and $\Omega=H_i(u_i)$. Since $E_i\ne0$, Lemma \ref{lem-scaling-bound} gives
$\lambda_i>0$.  Since $\Omega=H_i(u_i)$ is K\"ahler near $X_{i,0}$, the
openness of K\"ahler positivity implies that $H_i(u_i-\delta)$
is K\"ahler near $X_{i,0}$ for sufficiently small $\delta>0$.
Thus $\lambda_i<u_i$.  Setting $a=\lambda_i/u_i$,
we then have
\[
 \alpha:=H_i(\lambda_i)=(1-a)P+a\Omega,\qquad 0<a<1.
\]
By the definition of the  scaling threshold $\lambda_i$, there is a sequence
$v_\ell\downarrow\lambda_i$ such that $H_i(v_\ell)$ is
K\"ahler near $X_{i,0}$. Thus, for each $j$,
\[
 \alpha|_{D_j}
 =\lim_{\ell\to\infty}H_i(v_\ell)|_{D_j}
\]
is nef.

By the inductive properties, $\mathcal X_i$ is terminal and
$(\mathcal X_i,X_{i,0})$ is dlt. Thus $\mathcal X_i$ is smooth
in codimension two, and the pair has simple normal crossings
at general points of $D_j\cap D_k$ for $j\ne k$.
Set
\[
 \Gamma_j=(X_{i,0}-D_j)|_{D_j}.
\]
By the simple normal crossings structure at general points of
$D_j\cap D_k$, the divisor $\Gamma_j$ is reduced. It is
$\mathbb Q$-Cartier by the inductive properties. By adjunction
for dlt pairs,
$D_j$ is normal and $(D_j,\Gamma_j)$ is dlt.

Since $X_{i,0}$ is principal, adjunction gives
$ K_{\mathcal X_i}|_{D_j}=K_{D_j}+\Gamma_j.$
Choose a sufficiently small rational number $\eta>0$ and set
\[
 \beta_j
 =A L_i|_{D_j}
  +\frac{a}{1-a}\Omega|_{D_j}
  +\eta\Gamma_j.
\]
Then
\[
 \frac{\alpha|_{D_j}}{1-a}
 =K_{D_j}+(1-\eta)\Gamma_j+\beta_j.
\]

Since $(D_j,\Gamma_j)$ is dlt, the pair
$(D_j,(1-\eta)\Gamma_j)$ is klt. Moreover,
$L_i|_{D_j}$ is nef and $\Omega|_{D_j}$ is K\"ahler.
Thus, for sufficiently small $\eta>0$, the class $\beta_j$
is K\"ahler.
We regard $\beta_j$ as the nef part of a generalized pair.
Then
\[
 \bigl(D_j,(1-\eta)\Gamma_j+\beta_j\bigr)
\]
is generalized klt. Since $\Gamma_j$ is
effective and $\beta_j$ is K\"ahler,   the generalized boundary
$(1-\eta)\Gamma_j+\beta_j$ is (modified) big.   Furthermore, the class
$$K_{D_j}+(1-\eta)\Gamma_j+\beta_j
=\alpha|_{D_j}/(1-a)$$ is nef.

By the transcendental base-point-free theorem \cite[Theorem 1.4]{HX26}, we obtain a Moishezon
contraction $g_j:D_j\to T_j$ and a K\"ahler class $\gamma_j$
on $T_j$ such that $\alpha|_{D_j}=g_j^*\gamma_j$ in
Bott--Chern cohomology. Moreover,
\[
 -K_{\mathcal X_i}|_{D_j}
 \equiv_{g_j}\left(A L_i+\frac{a}{1-a}\Omega\right)\bigg|_{D_j}.
\]
Since the class on the RHS is K\"ahler,  \cite[Lemma 2.39]{HX26}
gives projectivity of $g_j$ and $g_j$-ampleness of
$-K_{\mathcal X_i}|_{D_j}$.
If all $g_j$ were finite, they would be isomorphisms since
$(g_j)_*\mathcal O_{D_j}=\mathcal O_{T_j}$. By Lemma
\ref{lem-fiberPositivity}, $\alpha$ would be K\"ahler near
$X_{i,0}$, contradicting the definition of $\lambda_i$ by
openness. Thus some $g_j$ contracts a curve.

For each curve $C$ contracted by some $g_j$,  we have
\[
 K_{\mathcal X_i}\cdot C\leq P\cdot C
 =-\frac{a}{1-a}\Omega\cdot C<0.
\]
For any two such curves $C,C'$, since
$\alpha=P+\lambda_i\omega_i$ and
$\alpha\cdot C=\alpha\cdot C'=0$, the one-cycle
\[
 \frac{C}{P\cdot C}-\frac{C'}{P\cdot C'}
\]
has rational coefficients and pairs trivially with $\omega_i$.  Thus it follows from
\eqref{eq-rationalCycles} that
\begin{equation}\label{eq-curveRatios}
 \frac{J\cdot C}{P\cdot C}=\frac{J\cdot C'}{P\cdot C'}
 \qquad\text{for each }J\in\mathcal D_i.
\end{equation}

\subsubsection{Gluing the contractions on the components of the central fiber}

\begin{lemma}\label{lem-filtration}
Fix $j$. Let $H$ be the sum of some of the irreducible
components of $X_{i,0}$ other than $D_j$, where $H=0$ is allowed.   Then we have
\[
 \frac{\mathcal O_{\mathcal X_i}(-H)}
      {\mathcal O_{\mathcal X_i}(-H-D_j)}
 \cong \mathcal O_{D_j}(-H|_{D_j}),\qquad
 R^\ell(g_j)_*\mathcal O_{D_j}(-H|_{D_j})=0
 \quad(\ell>0).
\]
\end{lemma}

\begin{proof}
Since $\mathcal X_i$ is normal, the divisorial sheaves
$\mathcal O_{\mathcal X_i}(-H)$ and
$\mathcal O_{\mathcal X_i}(-H-D_j)$ are the ideal sheaves of
the reduced divisors $H$ and $H+D_j$, respectively.  The restriction map
\[
 \mathcal O_{\mathcal X_i}(-H)\longrightarrow\mathcal O_{D_j}
\]
has kernel $\mathcal O_{\mathcal X_i}(-H-D_j)$. Thus it induces
an injection
\[
 \frac{\mathcal O_{\mathcal X_i}(-H)}
      {\mathcal O_{\mathcal X_i}(-H-D_j)}
 \hookrightarrow\mathcal O_{D_j}.
\]  By the inductive properties, $H$ and $H+D_j$ are
$\mathbb Q$-Cartier. Each therefore admits a local index-one
cover, which is quasi-\'etale. Since $\mathcal X_i$ is terminal,
these covers are klt and thus Cohen--Macaulay. The ideal sheaves
$\mathcal O_{\mathcal X_i}(-H)$ and
$\mathcal O_{\mathcal X_i}(-H-D_j)$ are locally direct summands
of the direct images of the structure sheaves of their
corresponding covers. Thus both ideal sheaves are
Cohen--Macaulay. By the depth lemma, the quotient
$ \frac{\mathcal O_{\mathcal X_i}(-H)}
      {\mathcal O_{\mathcal X_i}(-H-D_j)}$
is Cohen--Macaulay on $D_j$ and thus satisfies Serre's $S_2$
condition. Since it embeds into $\mathcal O_{D_j}$, it is
torsion free. Since $D_j$ is normal, the quotient is therefore
reflexive.
At a general point of each irreducible component of
$D_j\cap\operatorname{Supp}H$, the pair
$(\mathcal X_i,X_{i,0})$ is simple normal crossings. Thus
the restrictions of $\frac{\mathcal O_{\mathcal X_i}(-H)}
      {\mathcal O_{\mathcal X_i}(-H-D_j)}$ and
$\mathcal O_{D_j}(-H|_{D_j})$
are isomorphic outside an analytic subset of $D_j$ of codimension
at least two. Since both sheaves are reflexive on the normal
space $D_j$, this isomorphism extends across that subset.

Set $R_j=\Gamma_j-H|_{D_j}$. Since $0\leq R_j\leq\Gamma_j$,
the pair $(D_j,(1-\varepsilon)R_j)$ is klt for
$0<\varepsilon<1$. By adjunction,
\begin{equation}\label{eq-filter}
 -H|_{D_j}-\bigl(K_{D_j}+(1-\varepsilon)R_j\bigr)
 =-K_{\mathcal X_i}|_{D_j}+\varepsilon R_j.
\end{equation}
The RHS of \eqref{eq-filter} is $g_j$-ample for small
rational $\varepsilon>0$. Applying \cite[Theorem 2.21]{DH25}
to the integral $\mathbb Q$-Cartier Weil divisor $-H|_{D_j}$, we then obtain the desired vanishing. This completes the proof of Lemma  \ref{lem-filtration}.
\end{proof}

We construct a contraction $g_B:B\to T_B$ by induction on the
number of irreducible components of $B$, where $B$ is a reduced
union of components of $X_{i,0}$.  We construct $g_B$ such that $(g_B)_*\mathcal O_B=\mathcal O_{T_B}$
and, for each $D_j\subset B$, there is a closed embedding
$\iota_j:T_j\hookrightarrow T_B$ satisfying
\[
 g_B|_{D_j}=\iota_j\circ g_j.
\]
If $B$ consists of a single component $D_j$, we take
$T_B=T_j$ and $g_B=g_j$.

Suppose that $g_B$ has been constructed. Let $J$ be a sum of
some of the irreducible components of $X_{i,0}$ that are not
contained in $B$, where $J$ may be $0$. Since
\[
 \mathcal O_{\mathcal X_i}(-J)\cap
 \mathcal O_{\mathcal X_i}(-B)
 =\mathcal O_{\mathcal X_i}(-J-B),
\]
we have
\[
 \mathcal I_{B\cap J/B}
 \cong
 \frac{\mathcal O_{\mathcal X_i}(-J)}
      {\mathcal O_{\mathcal X_i}(-J-B)},
\]
where $B\cap J$ is the analytic subspace of $\mathcal X_i$
defined by $\mathcal I_B+\mathcal I_J$, and
$\mathcal I_{B\cap J/B}$ denotes its ideal sheaf in $B$.
Order the components of $B$ and let $B_k$ be the sum of the
first $k$, with $B_0=0$. Filtering the quotient by the ideals
$\mathcal O_{\mathcal X_i}(-J-B_k)$ gives successive quotients
$\mathcal O_{D_j}(-(J+B_{k-1})|_{D_j})$ for $D_j=B_k-B_{k-1}$.
Since each $\iota_j:T_j\hookrightarrow T_B$ is a closed embedding,
its direct image functor is exact. Thus Lemma \ref{lem-filtration}
shows that the higher direct images under $g_B$ of the successive
quotients vanish. The long exact sequences associated with the
filtration then give
\begin{equation}\label{eq-unionVanishing}
 R^\ell(g_B)_*\mathcal I_{B\cap J/B}=0\qquad(\ell>0).
\end{equation}

Let $D$ be an irreducible component of $X_{i,0}$ not contained
in $B$, and put $C=B\cap D$.  If $C\ne\varnothing$, applying
\eqref{eq-unionVanishing} to $(B,D)$ and $(D,B)$ gives
surjections
\[
 \mathcal O_{T_B}\twoheadrightarrow(g_B|_C)_*\mathcal O_C,
 \qquad
 \mathcal O_{T_D}\twoheadrightarrow(g_D|_C)_*\mathcal O_C
\]
(if $C=\varnothing$, we take
$T_{B\cup D}=T_B\sqcup T_D$).
By these surjections and Stein factorization, the fibers of
$g_B|_C:C\to T_B$ and $g_D|_C:C\to T_D$ are connected.
Each such fiber is a finite union of closed subspaces of
projective fibers of the component contractions $g_j$. Thus any
two distinct points in such a fiber can be joined by a chain of
curves contained in that fiber.

Both restrictions contract precisely the curves in $C$ on which
$\alpha$ has degree zero. Consequently, for any $x,y\in C$, we have
\[
 g_B(x)=g_B(y)
 \quad\Longleftrightarrow\quad
 g_D(x)=g_D(y).
\]
Since both restrictions are proper and have the same fibers,
they induce a homeomorphism between their images. By the
preceding surjections, the structure sheaves of both images are
the direct images of $\mathcal O_C$. Thus this homeomorphism is
an isomorphism of analytic spaces.
We glue $T_B$ and $T_D$ along their common analytic image using
\cite[Lemma 2.49]{HX26}. Both $T_B$ and $T_D$ embed as closed
subspaces of the resulting pushout.   The maps $g_B$ and $g_D$ induce $g_{B\cup D}$,
and pushing forward the exact sequence
\[
 0\longrightarrow\mathcal O_{B\cup D}
 \longrightarrow\mathcal O_B\oplus\mathcal O_D
 \longrightarrow\mathcal O_C\longrightarrow0
\]
gives $(g_{B\cup D})_*\mathcal O_{B\cup D}=\mathcal O_{T_{B\cup D}}$
by the description of the structure sheaf of the pushout.
This completes the induction.

Taking $B=X_{i,0}$ and $J=0$
in \eqref{eq-unionVanishing}, we obtain a contraction
$g_0:X_{i,0}\to X_{i,0}^{\rm{c}}$ with
\[
 (g_0)_*\mathcal O_{X_{i,0}}=\mathcal O_{X_{i,0}^{\rm{c}}},
 \qquad R^1(g_0)_*\mathcal O_{X_{i,0}}=0.
\]

\subsubsection{Extending the contraction over the disk}

Note that  $\mathcal X_i\to\Delta'$ is flat and $\operatorname{Exc}(g_0)$ is compact.
By \cite[Lemma 35]{Kol24KSB}, after shrinking $\Delta'$, we
can extend $g_0$ to a proper morphism
$g:\mathcal X_i\to\mathcal X_i^{\rm{c}}$ over $\Delta'$ with
$\mathcal X_i^{\rm{c}}$ flat over $\Delta'$
(see also \cite[Proposition 11.4]{KM92} and the proof of
\cite[Proposition 3.1]{Im26}).

By construction, the composition
\[
 \mathcal O_{\mathcal X_i^{\rm{c}}}/s\mathcal O_{\mathcal X_i^{\rm{c}}}
 \longrightarrow
 g_*\mathcal O_{\mathcal X_i}/s g_*\mathcal O_{\mathcal X_i}
 \longrightarrow (g_0)_*\mathcal O_{X_{i,0}}
\]
is an isomorphism. Since $\mathcal X_i\to\Delta'$ is flat, multiplication by $s$
gives the exact sequence
\[
 0\longrightarrow\mathcal O_{\mathcal X_i}
 \xrightarrow{\cdot s}\mathcal O_{\mathcal X_i}
 \longrightarrow\mathcal O_{X_{i,0}}
 \longrightarrow0.
\]
Applying $g_*$, we then obtain that the second map above is injective.  Thus the first map is an
isomorphism.
Since multiplication by $s$ is injective on
$g_*\mathcal O_{\mathcal X_i}$, Nakayama's lemma applied to the
cokernel and then to the kernel of the natural map $\mathcal O_{\mathcal X_i^{\rm{c}}}\to g_*\mathcal O_{\mathcal X_i}$  gives
\[
 \mathcal O_{\mathcal X_i^{\rm{c}}}
 \cong g_*\mathcal O_{\mathcal X_i}
\]
near the central fiber. By properness of
$\mathcal X_i\to\Delta'$,  we may assume that this isomorphism
holds on $\mathcal X_i^{\rm{c}}$ (after shrinking $\Delta'$).
Since $\mathcal X_i$ is normal, Stein factorization shows that
$g$ is surjective with connected fibers and that
$\mathcal X_i^{\rm{c}}$ is normal. Moreover,
$\mathcal X_i^{\rm{c}}\to\Delta'$ is proper.

After shrinking $\Delta'$, choose a positive integer $\ell$
such that $-\ell K_{\mathcal X_i}$ is Cartier on
$\mathcal X_i$. Fix $z\in X_{i,0}^{\rm{c}}$. Each irreducible
component of $(g^{-1}(z))_{\rm{red}}$ lies in a fiber of some
$g_j$. Thus
$\mathcal O_{\mathcal X_i}(-\ell K_{\mathcal X_i})$ is ample
on each such component. By \cite[Proposition 3.3.(ii)]{DP04}, its first Chern class
restricts to a K\"ahler class on $(g^{-1}(z))_{\rm{red}}$.
By \cite[Lemma 3.4]{Vu26}, this line bundle admits a smooth
Hermitian metric with positive curvature on a neighborhood of
$g^{-1}(z)$.

By properness, there is a Stein neighborhood $U$ of $z$ such
that $g^{-1}(U)$ is contained in this neighborhood. Since $g$
is proper and $U$ is Stein, $g^{-1}(U)$ is holomorphically
convex. Applying
\cite[Lemma 3 and the remark after Theorem 2]{Fuj75}, we conclude
that, after shrinking $\Delta'$, the divisor
$-K_{\mathcal X_i}$ is $g$-ample and $g$ is projective.

We call a curve in $X_{i,0}$ contracted by $g$ a \emph{contracted
central curve}. These are precisely the curves contracted by
some $g_j$.

\subsubsection{Bounded anticanonical degree and descent of the line bundle and the K\"ahler class}

Choose a positive-dimensional irreducible component $B$ of a
fiber of $g$ over $X_{i,0}^{\rm{c}}$. Since $\mathcal X_i$ is klt and
$-K_{\mathcal X_i}$ is $g$-ample, \cite[Theorem 13.1]{Fu23}
gives a rational curve $C\subset B$ with
$0<-K_{\mathcal X_i}\cdot C\leq 2\dim B$. As $P\cdot C<0$,
\[
 0\leq L_i\cdot C<\frac{-K_{\mathcal X_i}\cdot C}{A}
 \leq\frac{2N}{A}<1.
\]
Thus $L_i\cdot C=0$. By \eqref{eq-curveRatios},
$L_i$ has degree zero on all contracted central curves.

Fix $z\in X_{i,0}^{\rm{c}}$ and a line bundle $J$ on a
neighborhood of $g^{-1}(z)$ such that $J\cdot C=0$ for each
curve $C\subset g^{-1}(z)$. Since $-K_{\mathcal X_i}$ is
$g$-ample, the restriction of $J-K_{\mathcal X_i}$ to
$g^{-1}(z)$ is ample. Moreover, $J$ is $g$-nef over $\{z\}$.
Thus \cite[Theorem 9.1 and Remark 9.2]{Fu23} gives, after
shrinking around $z$, that $J^{\otimes m}$ and
$J^{\otimes(m+1)}$ are relatively generated for sufficiently
large $m$.
Note that the fiber $g^{-1}(z)$ is connected and projective. Since $J$
has degree zero on each curve in the fiber, the restrictions
of these two powers to $(g^{-1}(z))_{\rm{red}}$ define constant
morphisms to projective spaces. We can therefore choose a section
of each power that does not vanish anywhere on $g^{-1}(z)$.
By properness, after shrinking around $z$ further, these
sections are nowhere vanishing on the inverse image of the
neighborhood. The quotient of these nowhere-vanishing sections is a
nowhere-vanishing section of $J$ on the inverse image of this
neighborhood. Thus $J$ is trivial there.

Now let $J$ be a line bundle on $\mathcal X_i$ that has degree
zero on each contracted central curve. For each $z\in X_{i,0}^{\rm{c}}$, the preceding argument gives
an open neighborhood $U$ of $z$ such that $J$ is trivial on
$g^{-1}(U)$. Since
$g_*\mathcal O_{\mathcal X_i}
 =\mathcal O_{\mathcal X_i^{\rm{c}}}$,
the transition functions descend to the target. Thus, after
shrinking $\Delta'$, $J$ is the pullback of a line bundle on
$\mathcal X_i^{\rm{c}}$. In particular, there is a line bundle
$L_i^{\rm{c}}$ on $\mathcal X_i^{\rm{c}}$ such that
\[
 L_i\cong g^*L_i^{\rm{c}}.
\]

For the descent of $\alpha$, we adapt the proof of
\cite[Lemma 8.7]{DHP22} to the germ along the central fiber.
Since $\mathcal X_i$ is klt and $-K_{\mathcal X_i}$ is
$g$-ample, \cite[Theorem 2.21]{DH25} gives
\[
 R^\ell g_*\mathcal O_{\mathcal X_i}=0
 \qquad(\ell>0).
\]
Since $g_*\mathcal O_{\mathcal X_i}^*
=\mathcal O_{\mathcal X_i^{\rm{c}}}^*$, the exponential sequence gives
$R^1g_*\mathbb Z=0$ and
$R^1g_*\mathcal O_{\mathcal X_i}^*\cong R^2g_*\mathbb Z$.
Thus $R^1g_*\mathbb R=0$ by the
universal coefficient theorem. Denote by $\mathcal H$  the
sheaf of real pluriharmonic functions. Then the real-part sequence
\[
 0\longrightarrow\sqrt{-1}\mathbb R
 \longrightarrow\mathcal O
 \xrightarrow{\operatorname{Re}}\mathcal H
 \longrightarrow0
\]
and the Leray spectral sequence give
\[
 0\longrightarrow H^1(\mathcal X_i^{\rm{c}},\mathcal H_{\mathcal X_i^{\rm{c}}})
 \xrightarrow{\,g^*\,} H^1(\mathcal X_i,\mathcal H_{\mathcal X_i})
 \longrightarrow H^0(\mathcal X_i^{\rm{c}},R^2g_*\mathbb R).
\]

For each $z\in X_{i,0}^{\rm{c}}$, the stalk of the image of a
class under the last map is the restriction of its associated
real cohomology class to $g^{-1}(z)$, viewed as an element of
$H^2(g^{-1}(z),\mathbb R)$.   For a class $\xi\in H^2(g^{-1}(z),\mathbb R)$, the conditions
\[
 \langle\xi,[C]\rangle=0
 \quad\text{for each curve }C\subset g^{-1}(z)
\]
are linear equations with integer coefficients with respect to
a basis of the free part of $H^2(g^{-1}(z),\mathbb Z)$. Thus
their common solution space is spanned over $\mathbb R$ by
classes in the image of $H^2(g^{-1}(z),\mathbb Z)$.

Set $F_z=g^{-1}(z)$. Let $\eta\in H^2(F_z,\mathbb Z)$ be a
class such that
\[
 \langle\eta,[C]\rangle=0
 \quad\text{for each curve }C\subset F_z.
\]
By the isomorphism
\[
 (R^1g_*\mathcal O_{\mathcal X_i}^*)_z
 \cong (R^2g_*\mathbb Z)_z
 \cong H^2(F_z,\mathbb Z),
\]
there are a neighborhood $U$ of $z$ and a line bundle $J$ on
$g^{-1}(U)$ such that $c_1(J)|_{F_z}=\eta$. In particular,
$J\cdot C=0$ for each curve $C\subset F_z$. By the preceding
argument, after shrinking $U$, the line bundle $J$ is trivial
on $g^{-1}(U)$. Thus
\[
 \eta=c_1(J)|_{F_z}=0.
\]
Since the subspace of $H^2(F_z,\mathbb R)$ annihilating all
curves in $F_z$ is spanned by integral classes, this subspace
is zero.

Since $\alpha$ has degree zero on all contracted central curves,
its image in
$H^0(\mathcal X_i^{\rm{c}},R^2g_*\mathbb R)$ vanishes near
$X_{i,0}^{\rm{c}}$. Thus, after shrinking $\Delta'$, the exact
sequence gives a class
\[
 \gamma\in H^1(\mathcal X_i^{\rm{c}},
               \mathcal H_{\mathcal X_i^{\rm{c}}})
 \quad\text{such that}\quad
 \alpha=g^*\gamma.
\]

For each $j$, we have $g_j^*(\gamma|_{T_j})=g_j^*\gamma_j$.
Lemma \ref{lem-filtration} with $H=0$ then gives
$R^1(g_j)_*\mathcal O_{D_j}=0$. Arguing as in the descent of $\alpha$, we apply the exponential
sequences and   the real-part sequences
for the structure sheaves $\mathcal O_{D_j}$ and
$\mathcal O_{T_j}$ to obtain
$(g_j)_*\mathcal H_{D_j}=\mathcal H_{T_j}$. The Leray spectral
sequence then gives an injection
\[
 g_j^*:H^1(T_j,\mathcal H_{T_j})
 \longrightarrow H^1(D_j,\mathcal H_{D_j}).
\]
Thus $\gamma|_{T_j}=\gamma_j$ for each $j$, and Lemma
\ref{lem-fiberPositivity} gives a K\"ahler representative
of $\gamma$ near $X_{i,0}^{\rm{c}}$.

\subsubsection{Divisorial contractions, flips and the inductive properties}

Since $L_i$ and $\alpha$ descend to $\mathcal X_i^{\rm{c}}$,
each curve $C'$ contracted by $g$ (including those lying over
$s\ne0$) satisfies
\[
 E_i\cdot C'=K_{\mathcal X_i}\cdot C'=P\cdot C'
 =-\frac{a}{1-a}\Omega\cdot C'<0.
\]
Since each positive-dimensional fiber of $g$ is connected and
covered by contracted curves, and each such curve lies in
$\operatorname{Supp}E_i$ by the preceding inequality, every
positive-dimensional fiber of $g$ is contained in
$\operatorname{Supp}E_i$.  Since the preceding steps contract only components of the
transforms of $E$, each component of $X'_0$ has a strict
transform on $\mathcal X_i$ that is not contained in
$\operatorname{Supp}E_i$.   Thus $g$
has a zero-dimensional fiber and is generically finite. Since
$g_*\mathcal O_{\mathcal X_i}=\mathcal O_{\mathcal X_i^{\rm{c}}}$,
$g$ is bimeromorphic with $\operatorname{Exc}(g)\subset
\operatorname{Supp}E_i$.

Fix a curve $C\subset X_{i,0}$ contracted by $g$.  For
$\theta\in\mathcal D_i\cup\{\omega_i\}$, set
\begin{equation}\label{def-c-theta}
c_\theta:=\frac{\theta\cdot C}{K_{\mathcal X_i}\cdot C}.
\end{equation}
We claim that there is a class $\theta^{\rm{c}}$ on
$\mathcal X_i^{\rm{c}}$ such that
\[
 \theta-c_\theta K_{\mathcal X_i}=g^*\theta^{\rm{c}}.
\]
Indeed, for $\theta\in\mathcal D_i$ case, \eqref{eq-curveRatios}
shows that $\theta-c_\theta K_{\mathcal X_i}$ has degree zero
on each contracted central curve.  Choose a positive integer $m$ such that
$m(\theta-c_\theta K_{\mathcal X_i})=c_1(\mathcal L)$ for a line bundle
$\mathcal L$ on $\mathcal X_i$. By the preceding descent argument, there
is a line bundle $M$ on $\mathcal X_i^{\rm{c}}$ such that
$\mathcal L\cong g^*M$. Setting $\theta^{\rm{c}}=c_1(M)/m$, we obtain
$\theta-c_\theta K_{\mathcal X_i}=g^*\theta^{\rm{c}}$.
For $\theta=\omega_i$ case, we have $c_\theta=-1/\lambda_i$. Set
\[
 \theta^{\rm{c}}
 =\frac{\gamma-A L_i^{\rm{c}}}{\lambda_i}.
\]
Then $\alpha=g^*\gamma$ and $L_i=g^*L_i^{\rm{c}}$ give
$\theta-c_\theta K_{\mathcal X_i}=g^*\theta^{\rm{c}}$.

If $g$ contracts a prime divisor $J$, then $J$ is a component
of $E_i$. By Lemma \ref{lem-negativity}, $J$ has negative
degree on some curve contracted by $g$. Since
$J-c_JK_{\mathcal X_i}$ (see \eqref{def-c-theta} for $c_J$) descends to $\mathcal X_i^{\rm{c}}$
and $-K_{\mathcal X_i}$ is $g$-ample, $J$ has negative degree
on each curve contracted by $g$. Thus every such curve is
contained in $J$, and we then obtain
$\operatorname{Exc}(g)=J$.
Set
$\mathcal X_{i+1}=\mathcal X_i^{\rm{c}}$ and
$g^+=\operatorname{id}_{\mathcal X_i^{\rm{c}}}$.
By the preceding descent argument, for a sufficiently divisible
positive integer $m$, there is a line bundle $M$ on
$\mathcal X_{i+1}$ such that
\[
 g^*M\cong
 \omega_{\mathcal X_i}^{[m]}
 \otimes\mathcal O_{\mathcal X_i}(-m c_J^{-1}J).
\]
Since $g$ is an isomorphism over
$\mathcal X_{i+1}\setminus g(J)$, the restrictions of $M$ and
$\omega_{\mathcal X_{i+1}}^{[m]}$ to this open subset are
isomorphic. The space $\mathcal X_{i+1}$ is normal and $g(J)$
has codimension at least two. Since both sheaves are reflexive,
the isomorphism extends to
\[
 M\cong\omega_{\mathcal X_{i+1}}^{[m]}.
\]
Thus $K_{\mathcal X_{i+1}}$ is $\mathbb Q$-Cartier.

If $g$ contracts no prime divisor, then $g$ is small. Since $\mathcal X_i$ is klt and
$-K_{\mathcal X_i}$ is $g$-ample, \cite[Theorem 1.14]{Fu22}
gives the flip $g^+:\mathcal X_{i+1}\to\mathcal X_i^{\rm{c}}$,
which is small and projective with $K_{\mathcal X_{i+1}}$
$\mathbb Q$-Cartier and $g^+$-ample.

In both cases set
\[
 \theta^+=(g^+)^*\theta^{\rm{c}}+c_\theta K_{\mathcal X_{i+1}},
 \qquad \omega_{i+1}=\omega_i^+,\qquad
 L_{i+1}=(g^+)^*L_i^{\rm{c}}.
\]

Put $U=\mathcal X_i^{\rm{c}}\setminus g(\operatorname{Exc}(g))$
and $U^+=(g^+)^{-1}(U)$. Both $g$ and $g^+$ are isomorphisms
over $U$. Indeed, in the flipping case, $K_U$ is
$\mathbb Q$-Cartier and the smallness of $g^+$ gives
$K_{U^+}=(g^+|_{U^+})^*K_U$ as rational line bundles.
Since $K_{\mathcal X_{i+1}}$ is $g^+$-ample and
$K_{U^+}=(g^+|_{U^+})^*K_U$, every fiber of $g^+$ over $U$
is zero-dimensional. Since $g^+|_{U^+}:U^+\to U$ is a proper
modification and $U$ is normal, it is an isomorphism.  Note that in both cases $\mathcal X_{i+1}\setminus U^+$ has codimension
at least two, and the inverse map contracts no divisor.

Let $J\in\mathcal D_i$ be a prime divisor that is not contracted
by $g$, and let $J_{i+1}$ be its strict transform on
$\mathcal X_{i+1}$ (the associated reflexive sheaf is obtained
as in \eqref{eq-strictTransform} after taking a sufficiently
divisible positive multiple). On $U^+$, the rational line bundles $J^+$ and $J_{i+1}$ are
isomorphic.  Note that the isomorphism extends to $\mathcal X_{i+1}$ by the
reflexivity of the sheaf associated with the resulting integral
Weil divisor (a sufficiently divisible positive multiple of
$J_{i+1}$).
Thus $J_{i+1}$ is $\mathbb Q$-Cartier. In particular, the
components of $X_{i+1,0}$ and $E_{i+1}$ are $\mathbb Q$-Cartier.

Since $L_i\cong g^*L_i^{\rm{c}}$ and
$L_{i+1}=(g^+)^*L_i^{\rm{c}}$, the isomorphism in
\ref{item-modelCanonical} on $g^{-1}(U)$ transfers to $U^+$
without taking any tensor power. As $E_{i+1}$ is the strict
transform of $E_i$, reflexivity gives
\[
 \omega_{\mathcal X_{i+1}/\Delta'}
 \cong L_{i+1}\otimes\mathcal O_{\mathcal X_{i+1}}(E_{i+1})
\]
on $\mathcal X_{i+1}$.

Let $W$ be the normalized graph with projections $u_W,v_W$,
and set $h_W=g\circ u_W=g^+\circ v_W$. Comparing the
birational Jacobians for a common Cartier multiple gives the
$v_W$-exceptional divisor
$\Phi=u_W^*K_{\mathcal X_i}-v_W^*K_{\mathcal X_{i+1}}$.
We claim that $-\Phi$ is $h_W$-ample.  Indeed, for a divisorial contraction,  this follows from $g$-ampleness
of $-K_{\mathcal X_i}$. For a flip, the sum of the pullbacks of $-K_{\mathcal X_i}$ and
$K_{\mathcal X_{i+1}}$ to
$\mathcal X_i\times_{\mathcal X_i^{\rm{c}}}\mathcal X_{i+1}$
is ample over $\mathcal X_i^{\rm{c}}$. Its restriction to the
closure of the graph of the birational map
$\mathcal X_i\dashrightarrow\mathcal X_{i+1}$ remains ample
over $\mathcal X_i^{\rm{c}}$, as does its pullback to the
normalization $W$.  Thus $-\Phi$ is $v_W$-nef, so
$\Phi\geq0$ by Lemma \ref{lem-negativity}. Furthermore, over $g(\operatorname{Exc}(g))$ each fiber of $h_W$ is
connected, projective and positive-dimensional. Each point
lies on a curve in that fiber on which $\Phi$ has negative
degree. Consequently,
\begin{equation}\label{eq-stepSupport}
 h_W^{-1}\bigl(g(\operatorname{Exc}(g))\bigr)
 \subset\operatorname{Supp}\Phi.
\end{equation}

We now verify that $\mathcal X_{i+1}$ is terminal and that the
central fiber $X_{i+1,0}$ is reduced.
Take a projective common log resolution
$w:\widehat{\mathcal X}\to W$ with projections
$u=u_W\circ w$ and $v=v_W\circ w$. Start with a projective
log resolution of
$(\mathcal X_i,X_{i,0})$ on which all exceptional discrepancies
are greater than $-1$ (see \cite[Lemma 3.9]{Fu22}). Dominate
both this resolution and $W$ by resolving the main component
of their fiber product, making further modifications only
over $g(\operatorname{Exc}(g))$. Since $u^*X_{i,0}=v^*X_{i+1,0}$,
for each prime divisor $B$ on $\widehat{\mathcal X}$ we have
\[
 a(B,\mathcal X_{i+1},X_{i+1,0})
 =a(B,\mathcal X_i,X_{i,0})+\operatorname{ord}_B(w^*\Phi).
\]
By \eqref{eq-stepSupport}, the last term is strictly positive
over $g(\operatorname{Exc}(g))$, while the two models are
isomorphic away from this set.
Applying the same formula with both boundaries zero shows that
$\mathcal X_{i+1}$ is terminal. Since the bimeromorphic map $\mathcal X_i\dashrightarrow
\mathcal X_{i+1}$ extracts no divisors and $X_{i,0}$ is
reduced, the central fiber $X_{i+1,0}$ is generically reduced.
Moreover, $X_{i+1,0}$ is Cohen--Macaulay, as it is a Cartier
divisor on the Cohen--Macaulay space $\mathcal X_{i+1}$. Thus
$X_{i+1,0}$ is reduced (e.g., \cite[Corollary 5.10]{PR94}).

Note that  the pair $(\mathcal X_{i+1},X_{i+1,0})$ is dlt.  Indeed, let $B$ be a $v$-exceptional divisor on $\widehat{\mathcal X}$.
If $h_W(w(B))\subset g(\operatorname{Exc}(g))$, then
\eqref{eq-stepSupport} gives $\operatorname{ord}_B(w^*\Phi)>0$.
Since $(\mathcal X_i,X_{i,0})$ is log canonical, the
discrepancy formula yields
\[
 a(B,\mathcal X_{i+1},X_{i+1,0})
 >a(B,\mathcal X_i,X_{i,0})\geq-1.
\]
For a $v$-exceptional divisor $B$ whose image is not contained
in $g(\operatorname{Exc}(g))$, our choice of resolution and the
isomorphism of the two models outside this set give
\[
 a(B,\mathcal X_{i+1},X_{i+1,0})>-1.
\]

We now show that \eqref{eq-rationalCycles} remains valid after
the $i$-th contraction or flip. For each $\theta\in\mathcal D_i\cup\{\omega_i\}$, we pull back
the equalities
\[
 \theta-c_\theta K_{\mathcal X_i}=g^*\theta^{\rm{c}}
 \text{~and~}
 \theta^+-c_\theta K_{\mathcal X_{i+1}}
 =(g^+)^*\theta^{\rm{c}}
\]
by $u$ and $v$, respectively. Since $g\circ u=g^+\circ v$,
we obtain
\begin{equation}\label{eq-transform}
 u^*\theta-v^*\theta^+=c_\theta[\Phi_i],\qquad
 \Phi_i:=w^*\Phi
 =u^*K_{\mathcal X_i}-v^*K_{\mathcal X_{i+1}}.
\end{equation}
Since $L_i\cong g^*L_i^{\rm{c}}$ and
$L_{i+1}=(g^+)^*L_i^{\rm{c}}$, the equality
$g\circ u=g^+\circ v$ also gives
$u^*L_i\cong v^*L_{i+1}$.
Let $Z^+$ be a $1$-cycle with rational coefficients on
$X_{i+1,0}$ such that $\omega_{i+1}\cdot Z^+=0$. Since $v$
is projective, we can take multisections and divide by their
degrees to obtain a $1$-cycle $\widetilde Z$ with rational
coefficients on the central fiber of $\widehat{\mathcal X}$
such that $v_*\widetilde Z=Z^+$.
Set
\[
 Z:=u_*\widetilde Z-
 \frac{\Phi_i\cdot\widetilde Z}
 {K_{\mathcal X_i}\cdot C}C.
\]
Since $\Phi_i$ is a $\mathbb Q$-Cartier divisor and
$K_{\mathcal X_i}\cdot C\ne0$, the cycle $Z$ has rational
coefficients and is supported on $X_{i,0}$. By
\eqref{eq-transform} and the projection formula, for each
$\theta\in\mathcal D_i\cup\{\omega_i\}$ we have
\[
\begin{aligned}
 \theta\cdot Z
 &=\theta^+\cdot Z^+
   +c_\theta\Phi_i\cdot\widetilde Z
   -\frac{\Phi_i\cdot\widetilde Z}
    {K_{\mathcal X_i}\cdot C}\,\theta\cdot C\\
 &=\theta^+\cdot Z^+,
\end{aligned}
\]
where the last equality follows from
$c_\theta=(\theta\cdot C)/(K_{\mathcal X_i}\cdot C)$.
Taking $\theta=\omega_i$, we obtain
$\omega_i\cdot Z=\omega_{i+1}\cdot Z^+=0$.
Thus \eqref{eq-rationalCycles} gives $J\cdot Z=0$ for each
$J\in\mathcal D_i$. Since each class in $\mathcal D_{i+1}$ is
the transform of a class in $\mathcal D_i$, we conclude that
\[
 J^+\cdot Z^+=0
 \quad\text{for each }J^+\in\mathcal D_{i+1}.
\]
This proves that \eqref{eq-rationalCycles} holds for
$\mathcal X_{i+1}$, i.e.,  \eqref{eq-rationalCycles} remains valid after the
$i$-th contraction or flip.

 We now show that $H_{i+1}(u_{i+1})$ is K\"ahler near
$X_{i+1,0}$ for some $0<u_{i+1}<\lambda_i$.
By the definition of $\omega_{i+1}$ and the expression for
$\theta^{\rm{c}}$ with $\theta=\omega_i$, we obtain
$H_{i+1}(\lambda_i)=(g^+)^*\gamma$.   Thus
\[
 H_{i+1}((1-\delta)\lambda_i)
 =(1-\delta)(g^+)^*\gamma+
 \delta(K_{\mathcal X_{i+1}}+A L_{i+1}).
\]
For a divisorial contraction this is K\"ahler near $X_{i+1,0}$
for all sufficiently small $\delta>0$ by openness. For a flip,
$K_{\mathcal X_{i+1}}+A L_{i+1}$ is $g^+$-ample since
$L_{i+1}$ comes from the base. As in Subsection \ref{sub-positivity}, since
$K_{\mathcal X_{i+1}}+A L_{i+1}$ is $g^+$-ample and $\gamma$ is
K\"ahler, the class
\[
 K_{\mathcal X_{i+1}}+A L_{i+1}+t(g^+)^*\gamma
\]
is K\"ahler near $X_{i+1,0}$ for sufficiently large $t>0$.
Thus $\mathcal X_{i+1}$ is K\"ahler after shrinking $\Delta'$,
and we can take $u_{i+1}=(1-\delta)\lambda_i<\lambda_i$.

Finally, we show that $L_{i+1}|_B$ is nef for each irreducible
component $B$ of $X_{i+1,0}$.
Let $B$ be an irreducible component of $X_{i+1,0}$. After
passing to a higher projective resolution if necessary, we may
assume that the strict transform $\widehat B$ of $B$ under $v$
is smooth. Since $\widehat B$ is projective over the compact
K\"ahler space $B$, it is compact K\"ahler. The map $v$ sends
$\widehat B$ onto $B$, and $u$ maps $\widehat B$ into an
irreducible component $D_j$ of $X_{i,0}$. The isomorphism
$u^*L_i\cong v^*L_{i+1}$ gives
\[
 (u|_{\widehat B})^*(L_i|_{D_j})
 \cong
 (v|_{\widehat B})^*(L_{i+1}|_B).
\]
Since $L_i|_{D_j}$ is nef, its pullback to $\widehat B$ is nef.
Thus $(v|_{\widehat B})^*(L_{i+1}|_B)$ is nef. By dlt
adjunction, $B$ is normal. We apply \cite[Lemma 2.38]{DHP22}
to $v|_{\widehat B}:\widehat B\to B$ and conclude that
$L_{i+1}|_B$ is nef.  This completes the construction of the $i$-th contraction or
flip and the verification of the inductive properties on
$\mathcal X_{i+1}$.  In conclusion, we have  constructed each step of the MMP.

\subsection{Termination and positivity of the canonical bundle}
\label{sub-termination}
 In this subsection, we prove that the MMP
terminates and establish the crepant relation and positivity of
the canonical bundle on the final model. We first control
divisors on the transforms of a fixed component of the central
fiber and use a finiteness result to prove termination. We then
construct the final model and verify its positivity.

We argue by contradiction and suppose that the MMP does not
terminate. Since each divisorial contraction removes a component
of $E$ and no step extracts a divisor, there are only finitely
many divisorial contractions. Thus, after finitely many steps, each
step is a flip that contracts a curve in the central fiber. Since
$X_{1,0}$ has only finitely many irreducible components, there is
an irreducible component $D$ of $X_{1,0}$ whose strict transform
$D_i$ exists for each $i$ and contains a curve contracted at the
$i$-th step for infinitely many indices $i$.

Write $\Gamma_i=(X_{i,0}-D_i)|_{D_i}$ and
$\Gamma=\Gamma_1$. As discussed in \S\ \ref{sub-contractions},
$\Gamma_i$ is reduced and $(D_i,\Gamma_i)$ is dlt.
For each comparison below, we consider only finitely many steps
and shrink $\Delta'$ if necessary.

\subsubsection{Control of divisors on the transforms of $D$}  We control the divisors on the transforms of $D$ and show that,
after passing to a subsequence, the induced maps extract no
divisors and send the boundaries to the corresponding
boundaries.

Fix integers $i<j$. Take a common resolution $Y$ that
dominates the graphs of the maps
$\mathcal X_k\dashrightarrow\mathcal X_{k+1}$ for
$i\leq k<j$. Let $r_k:Y\to\mathcal X_k$ be the induced
morphism for $i\leq k\leq j$. Let $T$ be the strict transform
of $D_i$ on $Y$, and set $p_k=r_k|_T:T\to D_k$.

We denote the pullback of each $\Phi_k$ to $Y$ by the same
symbol. Set
\[
 F_{ij}=\sum_{k=i}^{j-1}\Phi_k
 \text{~and~}
 B_{ij}=\sum_{k=i}^{j-1}\lambda_k^{-1}\Phi_k.
\]
On any higher resolution, we use the same notation for the
total pullbacks of $\Phi_k$, $F_{ij}$ and $B_{ij}$.
The divisors $F_{ij}$ and $B_{ij}$ are effective and
$r_j$-exceptional. Since $r_j(T)=D_j$ is a divisor on
$\mathcal X_j$, neither support contains $T$. By
\eqref{eq-transform}, we have
\[
 [B_{ij}]=r_j^*\omega_j-r_i^*\omega_i.
\]
Since the central Cartier fibers have the same pullback to $Y$, by the
adjunction formula, we have
\begin{equation}\label{eq-ordinary}
 p_i^*(K_{D_i}+\Gamma_i)
 -p_j^*(K_{D_j}+\Gamma_j)
 =F_{ij}|_T.
\end{equation}
 Since
$F_{ij}|_T\geq0$, the discrepancies do not decrease from
$(D_i,\Gamma_i)$ to $(D_j,\Gamma_j)$.

Let $Q$ be a prime divisor on $T$ whose coefficient in
$F_{ij}|_T$ is zero. Since each $\Phi_k$ is effective, the
general point of $Q$ lies outside $\operatorname{Supp}\Phi_k$
for each $i\leq k<j$. By \eqref{eq-stepSupport}, each of these
steps is an isomorphism near the general point of the center
of $Q$.

By \eqref{eq-geom-bound}, fix $0<\lambda_*<\inf_k\lambda_k$.
Choose $c>0$ so large that $c\omega-[D]$ is K\"ahler near the
central fiber. Since $D$ survives and no step extracts a
divisor, the divisor
\[
 cB_{1j}+r_1^*D-r_j^*D_j
\]
is $r_j$-exceptional. The divisor
$-cB_{1j}-r_1^*D+r_j^*D_j$ is numerically equivalent over
$r_j$ to $r_1^*(c\omega-[D])$. Since $c\omega-[D]$ is
K\"ahler near the central fiber, this divisor is $r_j$-nef.
Thus Lemma \ref{lem-negativity} gives
\[
 cB_{1j}+r_1^*D-r_j^*D_j\geq0.
\]

Fix a rational number $0<\varepsilon<1$ such that
$\varepsilon c<\lambda_*$. Since
$B_{1j}\leq F_{1j}/\lambda_*$, we obtain
\[
 F_{1j}+\varepsilon(r_1^*D-r_j^*D_j)
 \geq(1-\varepsilon c/\lambda_*)F_{1j}\geq0.
\]
We restrict this inequality to $T$ and apply adjunction to
$K_{\mathcal X_1}+D+(1-\varepsilon)(X_{1,0}-D)$ and its
transform. We obtain
\begin{equation}\label{eq-comparison}
 p_1^*(K_D+(1-\varepsilon)\Gamma)
 -p_j^*(K_{D_j}+(1-\varepsilon)\Gamma_j)
 \geq(1-\varepsilon c/\lambda_*)F_{1j}|_T.
\end{equation}

We now show that there are only finitely many divisorial
valuations $P$ over $D$ such that
$a(P,D,(1-\varepsilon)\Gamma)<0$.
Since $(D,\Gamma)$ is a smooth simple normal crossings pair,
$a(P,D,\Gamma)$ is an integer and $a(P,D,\Gamma)\geq-1$.
Thus
\[
 a(P,D,\Gamma)=-1
 \text{~and~}
 \operatorname{ord}_P\Gamma<1/\varepsilon.
\]
We first show that the center of $P$ on $D$ is a stratum of
$\Gamma$. At a general point of the center, let $l$ be the
number of boundary branches containing the center, and let
$r$ be its codimension. We complete the equations of these
branches to a set of parameters cutting out the center. The
log canonicity of the corresponding reduced coordinate
boundary gives
\[
 1+a(P,D,\Gamma)\geq r-l.
\]
Since $l\leq r$ and $a(P,D,\Gamma)=-1$, we obtain $r=l$.
Thus the center is a stratum of $\Gamma$.
If $r\geq2$, we blow up this stratum. Let $J$ be the
exceptional divisor and let $\Gamma'$ be the reduced total
transform of $\Gamma$. This blowup is log crepant, and
\[
 \operatorname{ord}_P\Gamma'
 =\operatorname{ord}_P\Gamma-(r-1)\operatorname{ord}_P J
 \leq\operatorname{ord}_P\Gamma-1.
\]
We repeat this construction until $P$ is represented by a
component of the boundary. Since
$\operatorname{ord}_P\Gamma<1/\varepsilon$, the number of
blowups is bounded. At each stage, only finitely many strata
are available by compactness. Thus there are only finitely
many such valuations $P$.

We now control the valuations in the finite set of divisorial
valuations $P$ over $D$ with
$a(P,D,(1-\varepsilon)\Gamma)<0$ by passing to a subsequence,  and  control the remaining valuations by the discrepancy
inequality induced by \eqref{eq-comparison}.
Among the infinitely many indices selected above, we pass to a
subsequence on which each valuation in the finite set has one
fixed status on $D_i$: it is either absent as a divisor, a
component of $\Gamma_i$, or a prime divisor outside $\Gamma_i$.
Let $P$ be a prime divisor on $D_j$ whose corresponding valuation
is not in the finite set. Then
\[
 a(P,D,(1-\varepsilon)\Gamma)\geq0
 \text{~and~}
 a(P,D_j,(1-\varepsilon)\Gamma_j)\leq0.
\]
By \eqref{eq-comparison}, both discrepancies are zero. Moreover,
if $\widetilde P$ is the strict transform of $P$ on $T$, then
the coefficient of $\widetilde P$ in $F_{1j}|_T$ is zero. By
the argument following \eqref{eq-ordinary}, the strict transform
of $P$ is a nonboundary divisor on each $D_k$ for $1\leq k\leq j$.
Now let $P$ be a valuation in the finite set that is represented
by a divisor on two selected models $D_i$ and $D_j$. Since its
boundary status is the same on both models, we have
\[
 a(P,D_i,\Gamma_i)=a(P,D_j,\Gamma_j).
\]
Thus, for any two selected indices $i<j$, the map
$\phi_{ij}:D_i\dashrightarrow D_j$ extracts no divisor,
$(\phi_{ij})_*\Gamma_i=\Gamma_j$, and $F_{ij}|_T$ is
$p_j$-exceptional by \eqref{eq-ordinary}.

\subsubsection{Termination via the finiteness theorem of Hacon--Xie}
Fix the first index $i$ in the infinite subsequence selected
above, and set $\Omega_i=H_i(u_i)$. For
$\lambda_*\leq v\leq\lambda_i<u_i$, set $w=v/(u_i-v)$.
By the  adjunction, we have
\[
 \frac{H_i(v)|_{D_i}}{1-v/u_i}
 =K_{D_i}+(1-\eta)\Gamma_i+\beta(w),\qquad
 \beta(w)=A L_i|_{D_i}+w\Omega_i|_{D_i}+\eta[\Gamma_i],
\]
where $\eta>0$ is fixed, rational and sufficiently small. Indeed,
the first two summands of $\beta(w)$ have K\"ahler sum already
at the left endpoint, and $[\Gamma_i]$ is a fixed
$\mathbb Q$-Cartier class. Thus $\beta(w)$ varies in a compact
line segment of K\"ahler classes. Since $(D_i,\Gamma_i)$ is dlt, the pair
$(D_i,(1-\eta)\Gamma_i)$ is klt.

For any later selected $j$, take $v=u_j$ and $w_j=u_j/(u_i-u_j)$.
Then $\lambda_*<u_j<\lambda_k$ for $i\leq k<j$. By \eqref{eq-transform} and the descent of $L_k$ to
$\mathcal X_k^{\rm{c}}$ for each $i\leq k<j$, we have
\begin{equation}\label{eq-corrected}
 p_i^*(K_{D_i}+(1-\eta)\Gamma_i+\beta(w_j))
 =p_j^*\alpha_j+[G_{ij}],
\end{equation}
where
\[
 \alpha_j=\frac{H_j(u_j)|_{D_j}}{1-u_j/u_i},\qquad
 G_{ij}=\frac{1}{1-u_j/u_i}
 \left.\left(\sum_{k=i}^{j-1}(1-u_j/\lambda_k)\Phi_k\right)\right|_T .
\]
Since $H_j(u_j)$ is K\"ahler near $X_{j,0}$ and
$u_j<u_i$, the class $\alpha_j$ is K\"ahler. Since $u_j<\lambda_k$ and
$\Phi_k|_T$ is effective with support contained in the
$p_j$-exceptional divisor $F_{ij}|_T$ for each $i\leq k<j$,
the divisor $G_{ij}$ is effective and $p_j$-exceptional.

Let $\overline{\beta}(w_j)$ be the nef b-$(1,1)$ current
defined by a K\"ahler representative of $\beta(w_j)$ on
$D_i$. We now show that $\phi_{ij}:D_i\dashrightarrow D_j$
is a weak log canonical model of the generalized pair
\[
 (D_i,(1-\eta)\Gamma_i+\overline{\beta}(w_j))
\]
in the sense of \cite[Definition 2.15]{HX26}.
After replacing $Y$ by a further resolution, we may assume that
$T$ is a common log resolution of $(D_i,\Gamma_i)$ and
$(D_j,\Gamma_j)$, and that the union of the exceptional
divisors, the strict transforms of the boundaries and the
support of $G_{ij}$ has simple normal crossings. We keep the
notation and write
\[
 K_T+\Lambda=p_i^*(K_{D_i}+(1-\eta)\Gamma_i).
\]
Then
\[
 [K_T+\Lambda-G_{ij}]+p_i^*\beta(w_j)=p_j^*\alpha_j
 \text{~and~}
 (p_j)_*(\Lambda-G_{ij})=(1-\eta)\Gamma_j.
\]
For the second equality, we use the facts that $\phi_{ij}$
extracts no divisor, $(\phi_{ij})_*\Gamma_i=\Gamma_j$ and
$G_{ij}$ is $p_j$-exceptional.
Since $(D_i,(1-\eta)\Gamma_i)$ is klt and $G_{ij}\geq0$,
the coefficients of $\Lambda-G_{ij}$ are less than one.
Moreover, the difference of the two boundaries on any higher
resolution is the effective pullback of $G_{ij}$. Thus the
target generalized pair is generalized klt, and the generalized
discrepancies do not decrease; see
\cite[Definitions 2.7 and 2.9]{DHY23}. Its generalized adjoint
class is $\alpha_j$, which is K\"ahler and thus nef. Therefore
$\phi_{ij}$ is a weak log canonical model.

Fix a resolution $a:W\to D_i$. For each $w$, the nef part
defined by $\beta(w)$ descends to $D_i$, and the generalized
pair $(D_i,(1-\eta)\Gamma_i+\beta(w))$ is generalized klt.
Since $(1-\eta)\Gamma_i$ is effective and $\beta(w)$ is
K\"ahler, the generalized boundary is modified big. For each
later selected index $j$, the adjoint class
$K_{D_i}+(1-\eta)\Gamma_i+\beta(w_j)$ is pseudo-effective
by pushing \eqref{eq-corrected} forward by $p_i$. It follows
from \cite[Theorems 1.1 and 1.4]{HX26} that the dimensional
conditions in \cite[Theorem 5.15.(2)]{HX26} are also satisfied.
Thus we can apply \cite[Theorem 5.15.(2)]{HX26} to the compact
segment of pairs $((1-\eta)\Gamma_i,a^*\beta(w))$.
Thus there are two later selected indices $j<l$ such that the
induced map $\phi_{jl}:D_j\dashrightarrow D_l$ is an
isomorphism. Since $(\phi_{jl})_*\Gamma_j=\Gamma_l$, this
isomorphism carries $\Gamma_j$ to $\Gamma_l$. By
\eqref{eq-ordinary}, we obtain
\begin{equation}\label{contr-FjT=0}
    F_{jl}|_T=0
\end{equation}
on a common
resolution of these steps.

On the other hand, the $j$-th step contracts a curve
$C\subset D_j$. Since $p_j:T\to D_j$ is surjective, the inverse
image $p_j^{-1}(C)$ is nonempty. By \eqref{eq-stepSupport},
$p_j^{-1}(C)\subset\operatorname{Supp}\Phi_j$. Since $T$ is not
contained in $\operatorname{Supp}\Phi_j$, we obtain
\[
 0<\Phi_j|_T\leq F_{jl}|_T.
\]
This contradicts \eqref{contr-FjT=0} and proves the termination.

\subsubsection{The final model $\mathcal X_{\rm{K}}$ and positivity of the canonical bundle}

After finitely many steps, the MMP stops at a model
$\mathcal X_i$ with $E_i=0$. We set
$\mathcal X_{\rm{K}}=\mathcal X_i$.   By the inductive property \ref{item-modelCanonical}, we have
$\omega_{\mathcal X_{\rm{K}}/\Delta'}\cong L_i$.
Since $K_{\Delta'}\cong\mathcal O_{\Delta'}$, the canonical
sheaf $\omega_{\mathcal X_{\rm{K}}}$ is invertible.
Moreover, $\mathcal X_{\rm{K}}$ is terminal and thus
Cohen--Macaulay. It follows that $\mathcal X_{\rm{K}}$
is Gorenstein.
Let $\widehat{\mathcal X}$ be a projective resolution of the
graph of $\mathcal X_1\dashrightarrow\mathcal X_{\rm{K}}$.
Since $\mathcal X_1$ and $\mathcal X_{\rm{K}}$ are  K\"ahler,
the manifold $\widehat{\mathcal X}$ is K\"ahler (after shrinking the base).
Write $r:\widehat{\mathcal X}\to\mathcal X_1$ and
$p:\widehat{\mathcal X}\to\mathcal X_{\rm{K}}$ for the resulting
maps and set $b=\mu\circ r$. Descent of the line bundle $L$ at each step gives
\[
 b^*K_{\mathcal X'/\Delta'}\cong r^*L\cong p^*L_i\cong p^*K_{\mathcal X_{\rm{K}}/\Delta'}.
\]
Since $\mathcal X'$ is normal, $b$ has connected fibers. Thus
$\pi'\circ b$ has connected fibers. Its properness, surjectivity
and connectedness of the fibers pass to
$\mathcal X_{\rm{K}}\to\Delta'$ by surjectivity of $p$.
This proves \ref{item-modelCrepant} of Proposition \ref{prop-model}.

We now prove  \ref{item-modelPositive} directly from \eqref{eq-crepant}
and the $\pi$-nefness of $K_{\mathcal X}$. Let $Z$ be any
irreducible analytic subset of dimension $r>0$ in a reduced fiber
of $\mathcal X_{\rm{K}}\to\Delta'$. Resolve a component of
$p^{-1}(Z)$ dominating $Z$ to obtain a smooth compact K\"ahler
manifold $W$ with maps $h:W\to Z$ and $k:W\to\mathcal X$ induced
by $p$ and $\rho\circ b$, respectively. Since the image of $k$
lies in a single component of a fiber of $\pi$, $k^*K_{\mathcal X}$ is nef.
Since $\mathcal X'$ is the Cartier divisor defined by
$t\circ\pi-s^d$ in $\mathcal X\times\Delta'$, the adjunction
formula gives
\[
 K_{\mathcal X'/\Delta'}\cong\rho^*K_{\mathcal X/\Delta}.
\]
Since $K_\Delta$ and $K_{\Delta'}$ are trivial, it follows from
\eqref{eq-crepant} that
\[
 p^*K_{\mathcal X_{\rm{K}}}\cong b^*\rho^*K_{\mathcal X}.
\]
Pulling back this isomorphism to $W$, we obtain
\[
 h^*(K_{\mathcal X_{\rm{K}}}|_Z)\cong k^*K_{\mathcal X}.
\]
Thus $h^*[\theta]$ is nef.

Choose a K\"ahler form $\Omega$ on $W$ and put
$a=\dim W-r$. We view $h_*(\Omega^a)$ as a current on
$\mathcal X_{\rm{K}}$ via the inclusion of $Z$ in
$\mathcal X_{\rm{K}}$. It is a positive closed current of
bidimension $(r,r)$ supported on $Z$. Since $Z$ is irreducible
of dimension $r$, the support theorem (e.g., \cite[Chapter III, Corollary 2.14]{De12}) applied in local embeddings
of $\mathcal X_{\rm{K}}$
 gives
$h_*(\Omega^a)=c[Z]$ for some $c\geq0$. For a general point
$z\in Z$, we have $c=\int_{h^{-1}(z)}\Omega^a>0.$
Thus, for $1\leq l\leq r$, the projection formula gives
\[
 c\int_Z\theta^l\wedge\omega_{\rm{K}}^{r-l}
 =\int_W(h^*\theta)^l
 \wedge(h^*\omega_{\rm{K}})^{r-l}\wedge\Omega^a
 \geq0,
\]
where the inequality follows from the nefness of the pullbacks of
$[\theta]|_Z$ and $[\omega_{\rm{K}}]|_Z$.
Since $\omega_{\rm{K}}$ is K\"ahler, for each $\varepsilon>0$
we obtain
\[
 \int_Z(\theta+\varepsilon\omega_{\rm{K}})^l
 \wedge\omega_{\rm{K}}^{r-l}>0
 \text{~for~}1\leq l\leq r.
\]   By \cite[Corollary 3.8]{Vu26},
$[\theta+\varepsilon\omega_{\rm{K}}]$ is K\"ahler on each reduced
fiber. Thus $[\theta]$ restricts to a nef class on each irreducible
component of each reduced fiber. By
\ref{item-fiberPositivityRelative} of Lemma
\ref{lem-fiberPositivity}, after shrinking $\Delta'$ again, we
obtain \eqref{eq-positive} for each $\varepsilon>0$.
This proves \ref{item-modelPositive} and completes the proof of
Proposition \ref{prop-model}.

\section{A singular Hermitian metric with zero Lelong numbers}\label{sec-metric}
In this section, we construct a singular Hermitian metric with semipositive curvature such that
its Lelong numbers vanish at every point of the central fiber.

\begin{setting}\label{kahler-setting} Let \(\pi\colon\mathcal X\to\Delta\) be a proper surjective
holomorphic map with connected fibers. Assume that \(\mathcal X\) is
a normal Gorenstein K\"ahler space with canonical singularities.
Fix a smooth Hermitian metric \(h_0\) on \(K_{\mathcal X}\) and a
K\"ahler form \(\omega_0\) on \(\mathcal X\).
In a local holomorphic frame \(\sigma\), the curvature of \(h_0\) is
\(\theta=-dd^c\log|\sigma|_{h_0}^2\).
Fix a neighborhood \(U\) of the central fiber.
Assume that for each \(\varepsilon>0\) there is a smooth real function
\(P_\varepsilon\) on \(U\) with
\begin{equation}\label{eq-metric-positivity}
 \theta+\varepsilon\omega_0+dd^c P_\varepsilon>0,
 \qquad d^c=\frac{\sqrt{-1}}2(\bar\partial-\partial).
\end{equation}
Let \(q\colon\widehat{\mathcal X}\to\mathcal X\) be a K\"ahler log
resolution of $(\mathcal{X},X_0)$ and put \(f=\pi\circ q\).
\end{setting}
Set \(N=\dim\widehat{\mathcal X}\geq2\) and put \(n=N-1\).
Canonical singularities assumption of $\mathcal{X}$ gives
\[
 K_{\widehat{\mathcal X}}=q^*K_{\mathcal X}+E
\]
for an effective exceptional divisor \(E\).
Normality of \(\mathcal X\) gives connected fibers for \(q\) and
thus \(f\) also has connected fibers.

By properness, after shrinking and rescaling the disk, we may assume that (\ref{eq-metric-positivity}) holds on the resulting neighborhood of the central fiber. The shrinking can be chosen independently of  \(\varepsilon\). We work on
\(\widehat{\mathcal X}=f^{-1}(\Delta)\),
\(\overline{\widehat{\mathcal X}}:=f^{-1}(\overline\Delta)\) and  \(\partial\widehat{\mathcal{X}}:=f^{-1}(\partial\Delta)\).

By properness again, exclude the bad points away from $0$.
After shrinking the disk and rescaling this smaller disk to the unit disk, we can assume that \(f\) is a submersion for
\(0<|t|\leq1\), and \(E\) has relative normal crossings there.
The fibers of \(f\) are connected, so the open tube is connected.

Fix a K\"ahler form \(\omega\) near \(\overline{\widehat{\mathcal X}}\).
Let \(h_E\) be a smooth Hermitian metric on
\(\mathcal O_{\widehat{\mathcal X}}(E)\) over the same neighborhood.
In a local holomorphic frame \(e_E\), the curvature of \(h_E\) is
\(-dd^c\log|e_E|_{h_E}^2\). Let \(s_E\) be the canonical section.
The Poincar\'e--Lelong formula
\cite[Chapter~V, Section~13, formula~(13.2)]{De12} gives
\[
 dd^c\log|s_E|_{h_E}^2=2\pi[E]+dd^c\log|e_E|_{h_E}^2 .
\]
Under the identification
\(K_{\widehat{\mathcal X}}\simeq q^*K_{\mathcal X}\otimes\mathcal O(E)\),
equip \(K_{\widehat{\mathcal X}}\) with the product metric
\(q^*h_0\otimes h_E\). In holomorphic coordinates
\(z=(z_1,\ldots,z_N)\), let \(d\lambda\) be the volume form
$$(\sqrt{-1})^{N^2} dz_1\wedge\cdots\wedge dz_N
\wedge d\bar z_1\wedge\cdots\wedge d\bar z_N.$$ The reciprocal
of the product metric defines the smooth volume form
\[
 \mu=\frac{d\lambda}
 {|dz_1\wedge\cdots\wedge dz_N|_{q^*h_0\otimes h_E}^{2}},
\]
and the logarithm of its density has curvature
\[
 dd^c\log\frac{\mu}{d\lambda}=q^*\theta-dd^c\log|e_E|_{h_E}^2.
\]
In submersion coordinates, the fiber measures \(\mu_t\) are determined by
\[
 \mu=\sqrt{-1}\,dt\wedge d\bar t\wedge\mu_t .
\]

With $1\geq\varepsilon_j\downarrow0$, $\varepsilon_j>0$,
and $0<\delta\leq1$, write
\[
 \begin{aligned}
 T_v&=q^*(\theta+\varepsilon_j\omega_0)+\delta\omega+dd^cv,\\
 V
 &:=V(j,\delta)=\int_{\widehat X_t}\bigl(q^*(\theta+\varepsilon_j\omega_0)
                          +\delta\omega\bigr)^n
 \qquad(t\ne0).
 \end{aligned}
\]
Let
\(\varepsilon=\varepsilon_j/2\) and
\(P_j=q^*P_{\varepsilon_j/2}\) in \eqref{eq-metric-positivity}, and thus
\[
 T_{P_j}
 \geq \frac{\varepsilon_j}{2}q^*\omega_0+\delta\omega .
\]
Since the smooth fibers are homologous over the punctured
disk, Stokes' theorem and closedness give
\[
 \begin{aligned}
 V&=\int_{\widehat X_t}T_{P_j}^n\\
  &=\sum_{\ell=0}^n\binom n\ell\delta^\ell
    \int_{\widehat X_t}
    \bigl(q^*(\theta+\varepsilon_j\omega_0)+dd^cP_j\bigr)^{n-\ell}
    \wedge\omega^\ell .
 \end{aligned}
\]
being independent of \(t\neq0\). And \(V|_{\delta=0}>0\). For each \(j\), take \(\delta>0\) small
enough that
\[
 \left.V\right|_{\delta=0}\leq V\leq 2\left.V\right|_{\delta=0}.
\]

\subsection{Monge--Amp\`ere equations on a resolution}\label{sub-measure}

In this subsection, we solve two regularized Monge--Amp\`ere equations used below and establish a uniform upper bound and comparison estimates for their solutions.

For the uniform exponential integrability on compact
K\"ahler manifolds, we refer to \cite[Lemma~2.6]{CRW26I}.
Here we use its local analogue based on the compactness
of quasi-plurisubharmonic functions.

\begin{lemma}
\label{lem:uniform-exponential-integrability}
Let \(\mathcal F\) be a locally uniformly upper-bounded family of
quasi-plurisubharmonic functions on \(\widehat{\mathcal X}\).
Assume that \(dd^cv\geq-C\omega\) for all \(v\in\mathcal F\), with
a common constant \(C\). If no sequence in \(\mathcal F\) tends
locally uniformly to \(-\infty\), then \(\mathcal F\) is relatively
compact in \(L^1_{\mathrm{loc}}(\widehat{\mathcal X})\).
Moreover, for each compact \(K\subset\widehat{\mathcal X}\) there are
\(\alpha>0\) and \(C_K<\infty\) such that
\[
 \int_K e^{-\alpha v}\,\mu\leq C_K
 \qquad\text{for all }v\in\mathcal F.
\]
\end{lemma}

\begin{proof}
Choose a local potential $\varphi$ such that $\omega=dd^c\varphi$, and then $C\varphi+v$ is a plurisubharmonic function by assumption. The assumption that no sequence in \(\mathcal F\) tends locally uniformly to \(-\infty\) excludes the identically \(-\infty\) limit. So the compactness theorem \cite[Theorem~2.4.8]{DS05}
gives the first assertion by diagonal extraction.

 On a finite coordinate cover of \(K\), apply
\cite[1.4.(8) and Theorem 0.2.(2)]{DK01} to the corrected potentials.
The exponential integrals are bounded for some positive exponent
in an \(L^1_{\mathrm{loc}}\) neighborhood of each limit.
Take a finite cover of the compact closure of \(\mathcal F\)
and the smallest of the resulting exponents. The estimate follows
from \(e^{-\alpha s}\leq 1+e^{-\alpha' s}\) for \(0<\alpha\leq\alpha'\).
\end{proof}

The following sublevel set argument is motivated by
 the uniform volume-capacity estimates established in
\cite[Lemma~2.7 and Proposition~2.8]{CRW26I}.
We adapt the argument to the setting of a compact complex
manifold with boundary.
\begin{lemma}\label{lem-level}
On \(\overline{\widehat{\mathcal X}}\), take \((d,\sigma)=(N,\mu)\), while on a
smooth fiber \(\widehat X_t\), \(0<|t|\leq 1\), take \((d,\sigma)=(n,\mu_t)\) and restrict \(T_v\)
to \(\widehat X_t\). Integrals without a specified domain are over
the chosen space. Let \(u,\psi\) be smooth with \(T_u,T_\psi\geq 0\), and assume
\[
  V>0,\qquad 0\leq c\leq c_{\max},\qquad \psi\leq C.
\]
Assume either
\begin{equation}
  \frac{T_u^d}{V}\leq C e^{(1+c)u-c\psi}\sigma
  \tag{H1}\label{eq:sublevel-H1}
\end{equation}
or
\begin{equation}
  \frac{T_u^d}{V}\leq C\sigma,\qquad
  \int e^{-\alpha u}\,\sigma\leq C,
  \tag{H2}\label{eq:sublevel-H2}
\end{equation}
where \(\alpha\) is the exponent in condition~(3) below.
Let \(\mathcal P\) be a convex family of smooth functions \(w\leq C\)
with \(T_w\geq0\). For any \(w_1,\ldots,w_k\in\mathcal P\) and
\(\xi>0\), assume that there is \(w\in\mathcal P\) such that
\[
  \max_i w_i-\xi\leq w\leq\max_i w_i.
\]
Fix \(c_{\max}/(1+c_{\max})<r<1\). Assume the following.
\begin{enumerate}
\renewcommand{\labelenumi}{(\arabic{enumi})}
\item\label{it:sublevel-solve}
For each smooth \(f>0\) with \(\int f\,\sigma=1\), there is
\(v\in\mathcal P\) with \(T_v^d/V=f\sigma\).

\item\label{it:sublevel-boundary}
On \(\overline{\widehat{\mathcal X}}\), there is \(\ell_0\geq0\)
such that
\[
  u>r\psi+(1-r)w-\ell
  \quad\text{on }\partial\widehat{\mathcal X}
  \qquad(\ell\geq\ell_0,\ w\in\mathcal P).
\]
On \(\widehat X_t\), this condition is vacuous and we take \(\ell_0=0\).

\item\label{it:sublevel-integrability}
For some \(\alpha>0\), the solutions \(v\) in
\ref{it:sublevel-solve} can be chosen so that
\(\int(1+e^{-\alpha v})\,\sigma\leq C\).
\end{enumerate}
Then \(u\geq r\psi+(1-r)w-C'\) for every \(w\in\mathcal P\), with
\(C'\) depending only on \(d,C,c_{\max},r,\ell_0,\alpha\).
\end{lemma}

\begin{proof}
For \(\ell\geq\ell_0\), set
\[
  A_\ell=\bigcup_{w\in\mathcal P}
    \{u<r\psi+(1-r)w-\ell\},
  \qquad b=\sigma(A_\ell).
\]
If \(b=0\), then \(A_\ell=\varnothing\) by openness.
For \(b>0\), set \(\tau=\eta b^{1/d}\) and \(s=L b^{1/(2d)}\).
Under \eqref{eq:sublevel-H1}, take \(\eta=(1-r)/(2C^{1/d})\).
By \ref{it:sublevel-integrability}, \(b\leq C\), and thus
\(\tau\leq (1-r)/2\).
Under \eqref{eq:sublevel-H2}, choose \(\eta>0\) so that
\(\eta^d>8C\). Since \(A_\ell\subset\{u<C-\ell\}\), we have
\[
  b\leq e^{\alpha(C-\ell)}\int e^{-\alpha u}\,\sigma
      \leq Ce^{\alpha(C-\ell)}.
\]
Thus \(\tau<1-r\) for large \(\ell\) in this case as well.

\medskip
\noindent\textit{Claim.} For sufficiently large \(L\) and \(\ell\),
\(\sigma(A_{\ell+s})\leq b/2\).

\smallskip
\noindent
Suppose \(\sigma(A_{\ell+s})>b/2\). Choose a compact set
\(K'\subset A_{\ell+s}\) with \(\sigma(K')>b/2\).
By compactness, finitely many competitors \(w_1,\ldots,w_k\)
suffice to cover \(K'\) by their strict sublevel sets.
Choose \(\varepsilon>0\) such that
\[
  (1-r)\varepsilon
    < \min_{x\in K'}\bigl(
      r\psi(x)+(1-r)\max_i w_i(x)-\ell-s-u(x)\bigr).
\]
Approximating \(\max_i w_i\) from below in \(\mathcal P\) gives
\(w\in\mathcal P\) with \(u<r\psi+(1-r)w-\ell-s\) on \(K'\).
Take a smooth cutoff \(0\leq\chi\leq1\) supported in \(A_{\ell+s}\)
with \(\chi=1\) on \(K'\). For \(0<\xi\leq b/C\), set
\[
  f=\frac{\chi+\xi}{\int(\chi+\xi)\,\sigma}.
\]
Since \(\sigma(A_{\ell+s})\leq b\) and \(\int\sigma\leq C\),
we have \(f\geq 1/(2b)\) on \(K'\).
Choose \(v\) as in \ref{it:sublevel-solve}
and \ref{it:sublevel-integrability}, and set
\[
  W=r\psi+(1-r-\tau)w+\tau v,\qquad B=\{u<W-\ell\}.
\]
By convexity, \(((1-r-\tau)w+\tau v)/(1-r)\in\mathcal P\),
so \(B\subset A_\ell\).
On \(\overline{\widehat{\mathcal X}}\),
\ref{it:sublevel-boundary} gives \(B\cap\partial\widehat{\mathcal X}
=\varnothing\). The fiber \(\widehat X_t\) has no boundary.
On \(K'\setminus B\),
\[
  W-\ell\leq u<r\psi+(1-r)w-\ell-s,
  \qquad v<w-\frac{s}{\tau}\leq C-\frac{s}{\tau}.
\]
By \ref{it:sublevel-integrability},
\[
  \sigma(K'\setminus B)
  \leq e^{\alpha(C-s/\tau)}\int e^{-\alpha v}\,\sigma
  \leq C e^{\alpha C}
    \exp\Bigl(-\frac{\alpha L}{\eta b^{1/(2d)}}\Bigr)
  <\frac{b}{4}
\]
for sufficiently large \(L\), uniformly in \(0<b\leq C\).
Thus \(\sigma(K'\cap B)>b/4\), and
$$\int_B f\,\sigma\geq \sigma(K'\cap B)/(2b)>1/8.$$

Since \(T_W\geq\tau T_v\) and \(T_v^d/V=f\sigma\), the comparison
principle gives
\[
  \frac{\tau^d}{8}
  < \tau^d\int_B f\,\sigma
  \leq \frac{1}{V}\int_B T_W^d
  \leq \frac{1}{V}\int_B T_u^d.
\]
For the last inequality, \(u\) and \(W-\ell\) have the same closed
background form (cf.\ \cite[Lemma~3.4]{CKZ11}).
On \(\overline{\widehat{\mathcal X}}\), compare first on
\(\{u<W-\ell-\varepsilon\}\), which is relatively compact in the
interior by \ref{it:sublevel-boundary}, and let
\(\varepsilon\downarrow0\). On \(\widehat X_t\) there is no boundary
condition.

Under \eqref{eq:sublevel-H1}, since \(u<W-\ell\) on \(B\),
\begin{align*}
  (1+c)u-c\psi
  &\leq ((1+c)r-c)\psi+(1+c)(1-r-\tau)w
       +(1+c)\tau v-(1+c)\ell\\
  &\leq C-\ell.
\end{align*}
Since \(\sigma(B)\leq b\), \eqref{eq:sublevel-H1}
gives \(V^{-1}\int_B T_u^d\leq Ce^{C-\ell}b\), whereas
\eqref{eq:sublevel-H2} gives \(V^{-1}\int_B T_u^d\leq Cb\).
Taking \(\ell\) large in \eqref{eq:sublevel-H1} and using
\(\eta^d>8C\) in \eqref{eq:sublevel-H2}, we get in either case
\[
  \frac{1}{V}\int_B T_u^d
  <\frac{\eta^d b}{8}=\frac{\tau^d}{8}.
\]
This contradicts the lower bound and proves the claim.

Starting at a sufficiently large level \(\ell_1\geq\ell_0\),
define \(\ell_{i+1}=\ell_i+L\,\sigma(A_{\ell_i})^{1/(2d)}\).
Then
\[
  \sigma(A_{\ell_i})\leq 2^{1-i}C,\qquad
  \lim_{i\to\infty}\ell_i
  \leq \ell_1+\frac{L C^{1/(2d)}}{1-2^{-1/(2d)}}=:C'.
\]
Consequently \(\sigma(A_{C'})=0\). Since \(A_{C'}\) is open,
it is empty, which proves the result.
\end{proof}

We now solve the fiber equation and obtain estimates away from the
central fiber. Return to the resolution \(q\) and the fibers
\(\widehat X_t=f^{-1}(t)\) of \(f=\pi\circ q\), where
\(N=\dim\widehat{\mathcal X}\) and \(n=N-1\). In the fiber equation,
\[
 T_v=q^*(\theta+\varepsilon_j\omega_0)+\delta\omega+dd^cv,
 \qquad V=\int_{\widehat X_t}T_{P_j}^n,
 \qquad P_j=q^*P_{\varepsilon_j/2}.
\]
Here \(\theta\) is the curvature of \(h_0\). The K\"ahler forms
\(\omega_0\) and \(\omega\) are on \(\mathcal X\) and its resolution,
respectively. The section \(s_E\) is the canonical section of the
exceptional divisor \(E\), and \(h_E\) is the chosen metric on
\(\mathcal O(E)\). The measure \(\mu_t\) is the fiber density of
the volume form \(\mu\) induced by \(q^*h_0\otimes h_E\):
\(\mu=\sqrt{-1}\,dt\wedge d\bar t\wedge\mu_t\).

\begin{lemma}\label{lem-metric-collar}
For \(0<\tau\leq1\) there is a unique smooth function \(Q\) over
\(0<|t|\leq1\) satisfying
\begin{equation}\label{eq-metric-fiber}
 (T_Q|_{\widehat X_t})^n=V e^Q \bigl(|s_E|_{h_E}^2+\tau\bigr)\mu_t,\qquad T_Q|_{\widehat X_t}>0.
\end{equation}
Fix \(0<b<1\). On \(b\leq|t|\leq1\) the estimates below are uniform
in \(\delta,\tau\). Then:
\begin{enumerate}
\item We have \(-C_{j,b}\leq Q\leq C_b\).
\item For some \(\alpha_b>0\), every smooth function \(v\) on a fiber
with \(T_v|_{\widehat X_t}\geq0\) and \(\sup_{\widehat X_t}v=0\)
satisfies
\begin{equation}\label{eq-metric-fiber-exp}
 \int_{\widehat X_t} e^{-\alpha_b v}\mu_t\leq C_b .
\end{equation}
\item For each \(C_0\) and each smooth \(w\) on a fiber,
\begin{equation}\label{eq-collar}
 T_w|_{\widehat X_t}\geq0,\quad \sup_{\widehat X_t}w\leq C_0
 \quad\Longrightarrow\quad w\leq Q+C_b(C_0).
\end{equation}
\end{enumerate}
\end{lemma}
\begin{proof}
\medskip\noindent\textbf{Step 1.} \emph{Solvability and smooth dependence.}
 The existence, uniqueness, and smooth dependence on the
fiber parameter of the solution of
\(T_{P_j}|_{\widehat X_t}\) to
\[
 (T_{P_j}|_{\widehat X_t}+dd^c(Q-P_j))^n
 = V e^{Q-P_j} e^{P_j}\,\bigl(|s_E|_{h_E}^2+\tau\bigr)\mu_t.
\]
follow by the same argument as in
\cite[Lemma~3.1]{CRW26I}, using the Aubin--Yau theorem,
the maximum principle, and the implicit function theorem.

\medskip\noindent\textbf{Step 2.} \emph{The uniform upper bound.}
Integrating \eqref{eq-metric-fiber} gives
\[
 \int_{\widehat X_t}e^Q |s_E|_{h_E}^2\,\mu_t
 \leq\int_{\widehat X_t}e^Q\bigl(|s_E|_{h_E}^2+\tau\bigr)\mu_t=1.
\]
In any local holomorphic frame \(e_E\), the Poincar\'e--Lelong formula gives
\[
 \begin{aligned}
 dd^c\bigl(Q+\log|s_E|_{h_E}^2\bigr)\big|_{\widehat X_t}
 &\geq-\bigl(q^*(\theta+\varepsilon_j\omega_0)+\delta\omega
              -dd^c\log|e_E|_{h_E}^2\bigr)\big|_{\widehat X_t}.
 \end{aligned}
\]
In uniformly sized fiber charts, add a fixed quadratic correction
and apply the submean inequality to the exponential. This gives
\(Q+\log |s_E|_{h_E}^2\leq C_b\) on smaller charts. Applying the submean
inequality to the corrected \(Q\) on a fiber ball of fixed radius \(r>0\)
centered at \(z\) gives
\[
 Q(z)\leq C_b+
 \frac{1}{\operatorname{Vol}(B(z,r))}
 \int_{B(z,r)}\bigl|\log|s_E|_{h_E}^2\bigr|\,d\lambda
 \leq C_b .
\]
The final bound follows from relative normal crossings:
\(\log |s_E|_{h_E}^2=\sum_i m_i\log|z_i|^2+O(1)\), with a uniform bound
on the logarithmic integrals. In particular,
\begin{equation}\label{eq-metric-fiber-upper-density}
 V^{-1}(T_Q|_{\widehat X_t})^n\leq C_b e^Q\mu_t .
\end{equation}

\medskip\noindent\textbf{Step 3.} \emph{Uniform fiberwise exponential integrability.}
Suppose \eqref{eq-metric-fiber-exp} fails. Choose normalized \(v_i\)
with \(\int_{\widehat X_{t_i}}e^{-v_i/i}\mu_{t_i}>i\).
Pass to a subsequence with convergent parameters and cover the limiting fiber by finitely many nested product charts.
By properness, their smaller slices also cover nearby fibers. In the
fiber coordinates \(v_i\leq0\) and \(dd^cv_i\geq-C\,dd^c|z|^2\).
Extract a subsequence using local compactness on these charts.
A limit of maximum points rules out collapse in one chart.
A smaller box in each overlap rules out collapse in adjacent charts.
Connectedness gives \(L^1_{\mathrm{loc}}\) convergence in every chart.
Apply Lemma \ref{lem:uniform-exponential-integrability} on the smaller
slices, and for a common \(\alpha>0\), we get
\[
 i<\int_{\widehat X_{t_i}}e^{-v_i/i}\mu_{t_i}
 \leq\int_{\widehat X_{t_i}}(1+e^{-\alpha v_i})\mu_{t_i}
 \leq C_b\qquad (i^{-1}\leq\alpha).
\]
It is a contradiction.

\medskip\noindent\textbf{Step 4.} \emph{Comparison and the lower bound.}
To obtain \eqref{eq-collar}, apply Lemma~\ref{lem-level} with
$$
\sigma=\mu_t, u=Q, c=c_{\max}=0, r=1/2,\ \text{and}\
\psi=w-C_0.$$

The competitor family consists of the smooth
functions \(v\) on \(\widehat X_t\) with
\(T_v|_{\widehat X_t}\geq0\) and supremum at most zero.
Using the regularized maximum of \cite[Chapter~I, Lemma~5.18]{De12}, we get a approximation from below and preserve the
upper bound zero. Both volumes have mass \(V\).
Yau's theorem with background \(T_{P_j}|_{\widehat X_t}\) gives the
prescribed density solution. One normalizes its supremum to zero.
The fiber has no boundary and the integral bound is
\eqref{eq-metric-fiber-exp}. Testing with \(\psi\) gives
\(w\leq Q+C_b(C_0)\) and taking \(w=P_j-\sup_{\widehat X_t}P_j\) yields
\[
 Q\geq \inf_{\widehat X_t}P_j-\sup_{\widehat X_t}P_j-C_b\geq-C_{j,b}.
\]
\end{proof}

We next construct strict subsolutions on the closed tube.
They give smooth solutions of the Dirichlet problems.
We also bound admissible potentials from above.

\begin{lemma}\label{lem-metric-dirichlet}
Fix \(j,\delta,\tau\) and prescribe the boundary values of \(Q\) from
Lemma~\ref{lem-metric-collar}. Then there is a smooth function \(P\) on the
closed tube with \(T_P>0\) and boundary value \(Q\).
For this \(P\) and each smooth function \(F>0\), there is a smooth function
\(\underline u\) satisfying
\begin{equation}\label{eq-subsolution}
 T_{\underline u}>0,\quad
 T_{\underline u}^N\geq F\mu,\quad
 \underline u|_{\partial \widehat{\mathcal X}}=Q,\quad
 \underline u\leq P .
\end{equation}
For \(0<\gamma\leq\tau\), smooth function \(g>0\), smooth real function \(\psi\),
and \(c\geq0\), the two Dirichlet problems
\begin{equation}\label{eq-dir}
\begin{aligned}
 T_v^N/V&=g\mu,& v|_{\partial\widehat{\mathcal X}}&=Q,\\
 T_u^N/V&=e^{(1+c)u-c\psi}\bigl(|s_E|_{h_E}^2+\gamma\bigr)\mu,&
 u|_{\partial\widehat{\mathcal X}}&=Q
\end{aligned}
\end{equation}
admit unique smooth solutions with \(T_v,T_u>0\). With the other
data fixed, \(u\) depends smoothly on \(c\). Moreover,
\begin{equation}\label{eq-metric-upper}
 T_w\geq0,\qquad w|_{\partial\widehat{\mathcal X}}\leq Q+C_0
 \quad\Longrightarrow\quad
 \sup_{\overline{\widehat{\mathcal X}}}w\leq C(C_0)
\end{equation}
for every smooth \(w\), uniformly in the regularization parameters.
\end{lemma}

\begin{proof}
\medskip\noindent\textbf{Step 1.} \emph{A strictly positive extension of the boundary data.}
Write \(M=\overline{\widehat{\mathcal X}}\) and fix a collar
\(a\leq|t|\leq1\). Fiberwise positivity and the Schur complement give
\[
 T_{Q+A(|t|^2-1)}=T_Q+A\sqrt{-1}\,dt\wedge d\bar t>0
\]
on the collar for \(A\) large. Fix \(\varepsilon>0\).
Choose \(C>\sup_{|t|=1}(P_j-Q)+2\varepsilon\).
Then increase \(A\) so that
\[
 \begin{aligned}
 Q-(P_j-C)&>2\varepsilon &&(|t|=1),\\
 (P_j-C)-\bigl(Q+A(|t|^2-1)\bigr)&>2\varepsilon &&(|t|=a).
 \end{aligned}
\]
On the collar, let \(P\) be the regularized maximum of
\(Q+A(|t|^2-1)\) and \(P_j-C\), with both regularization radii
equal to \(\varepsilon\), as in
\cite[Chapter~I, Lemma~5.18]{De12}.
Moreover, \(P=Q\) on \(|t|=1\) and \(P\)
extends smoothly by \(P_j-C\) across \(|t|=a\).
Adding a local potential of \(q^*(\theta+\varepsilon_j\omega_0)+\delta\omega\),
we obtain \(T_P>0\).
By compactness, \(T_P\geq m\omega\) for some \(m>0\).

\medskip\noindent\textbf{Step 2.} \emph{Construction of subsolutions.}
Let \(D_i\) be the components of the reduced central fiber. Choose a
smooth Hermitian metric \(h_i\) on \(\mathcal O_{\widehat{\mathcal X}}(D_i)\)
such that \(r_i=|s_{D_i}|_{h_i}^2<1/2\) on \(M\), where \(s_{D_i}\) is the
canonical section. Choose a cutoff \(0\leq\chi_0(t)\leq1\) equal to
one near \(0\) and supported in the disk. For \(0<\eta<1/2\), set
\[
 P_\eta=P+\lambda\chi_0(t)\sum_i\log(r_i+\eta).
\]
Off \(D_i\), convexity of \(x\mapsto\log(e^x+\eta)\) gives
\[
 dd^c\log(r_i+\eta)\geq\frac{r_i}{r_i+\eta}dd^c\log r_i
 \geq-C\omega.
\]
On \(D_i\) we have \(r_i=dr_i=0\), so
\[
 dd^c\log(r_i+\eta)=\eta^{-1}dd^cr_i \qquad\text{on }D_i.
\]
It is
semipositive of rank one because \(s_{D_i}\) vanishes simply.
On the support of the derivatives of \(\chi_0\), each \(r_i\) is
bounded away from zero and the cutoff terms are therefore uniformly
bounded as \(\eta\downarrow0\). Choose a small \(\lambda>0\)
so that
\[
 \begin{aligned}
 T_{P_\eta}&\geq (m/2)\omega &&\text{on }M,\\
 T_{P_\eta}&\geq (m/2)\omega+(\lambda/\eta)dd^cr_i
 &&\text{on }D_i.
 \end{aligned}
\]

Since the reduced central fiber has finitely many irreducible
components and is compact, the normal positivity of
$dd^c r_i$ along each $D_i$ admits a uniform positive lower
bound. More precisely, by taking a finite covering of the
central fiber by adapted coordinate charts, there exists
$c_0>0$, independent of $\eta$, such that
\[
dd^c r_i\wedge\omega^{N-1}
\geq c_0\omega^N
\quad\text{along }D_i.
\]
Here the inequality is understood pointwise as an inequality
of ambient $(N,N)$-forms.

Consequently, using the positivity of $T_{P_\eta}$ and
\[
T_{P_\eta}\geq \frac m2\omega
+\frac{\lambda}{\eta}dd^c r_i
\quad\text{along }D_i,
\]
we obtain
\[
\begin{aligned}
T_{P_\eta}^N
&\geq
\frac{N\lambda}{\eta}
dd^c r_i\wedge
\left(\frac m2\omega\right)^{N-1}\\
&\geq c\eta^{-1}\omega^N
\quad\text{along }D_i,
\end{aligned}
\]
where $c>0$ is independent of $\eta$.
Since the components $D_i$ cover the central fiber, the
same lower bound holds everywhere on the central fiber.

Then fix \(\eta\) small enough that \(T_{P_\eta}^N>F\mu\) on a neighborhood
of the central fiber.
Set $$\underline u=P_\eta+B(|t|^2-1).$$ Then
\[
 T_{\underline u}^N=T_{P_\eta}^N+NB\sqrt{-1}\,dt\wedge d\bar t\wedge T_{P_\eta}^{N-1}.
\]
Since \(M\setminus U\) is compact and \(dt\neq0\) there, we have
\[
  b_0:=\min_{M\setminus U}
  \frac{N\sqrt{-1}\,dt\wedge d\bar t\wedge T_{P_\eta}^{N-1}}{\mu}>0.
\]
Consequently, for \(B\geq b_0^{-1}\sup_{M\setminus U} F\),
\[
  T_{\underline u}^{N}
  \geq NB\sqrt{-1}\,dt\wedge d\bar t\wedge T_{P_\eta}^{N-1}
  \geq Bb_0\mu\geq F\mu
  \qquad\text{on }M\setminus U.
\]

Since both corrections are
nonpositive and vanish at the boundary, \(\underline u\leq P\) and \(\underline u=Q\) on \(\partial M\).

\medskip\noindent\textbf{Step 3.} \emph{Solvability of the Dirichlet problems.}
Apply \cite[Theorem~1.1]{GL10} to the compact Hermitian manifold
\((M,\omega)\) with smooth boundary. For the first equation in \eqref{eq-dir}, use \eqref{eq-subsolution}
with \(F=Vg\). For the second equation, take
\[
 F=V e^{(1+c)P-c\psi}(|s_E|_{h_E}^2+\gamma).
\]
Since \(\underline u\leq P\), we obtain
\[
 T_{\underline u}^N\geq F\mu
 \geq V e^{(1+c)\underline u-c\psi}\bigl(|s_E|_{h_E}^2+\gamma\bigr)\mu .
\]
Thus \cite[Theorem~1.1]{GL10} gives both solutions and comparison
gives uniqueness. Since the Dirichlet linearization
\(\operatorname{tr}_{T_u}dd^c-(1+c)\) is invertible, the Banach space
implicit function theorem
\cite[Theorem~15.1 and Corollary~15.1]{Deim85} gives smooth dependence
on \(c\).

\medskip\noindent\textbf{Step 4.} \emph{The uniform upper bound.}
If \(T_w\geq0\), then
\[
 \operatorname{tr}_\omega dd^c w
 \geq-\operatorname{tr}_\omega\bigl(q^*(\theta+\varepsilon_j\omega_0)
                                   +\delta\omega\bigr)\geq-C .
\]
The constant \(C\) is independent of the regularization parameters.
Solve
\[
 \operatorname{tr}_\omega dd^c b=-C\quad\text{on }M,
 \qquad b=0\quad\text{on }\partial M .
\] The maximum principle applied to \(w-b\) gives
\[
 \sup_M w\leq \sup_{\partial M}Q+C_0+\sup_M b
 \leq C(C_0),
\]
by the uniform upper bound in Lemma~\ref{lem-metric-collar}. This
proves \eqref{eq-metric-upper}.
\end{proof}

\subsection{Uniform exponential integrability on the tube}
In this subsection, we give a uniform
exponential integral bound on the whole tube.

Let \(U\) be smooth on \(\overline{\widehat{\mathcal X}}\) with
\(T_U>0\) and \(U=Q\) on \(\partial\widehat{\mathcal X}\), and set \(T=T_U\).
For \(0<s\leq1\) set
\[
 D_s=-dd^c\log|e_E|_{h_E}^2+dd^c\log(|s_E|_{h_E}^2+s),\qquad
 b_s=\log(1+s/|s_E|_{h_E}^2).
\]
We take the positive part of a Hermitian form with respect to \(T\).
Put
$\Sigma=\sum_{\ell=0}^{n-1}T^\ell\wedge T_{P_j}^{n-1-\ell}$
and define a positive measure \(\lambda\) and distributions
\(A,A_s\) on \(\Delta\) by
\[
\begin{aligned}
 \lambda&=\frac{2\pi}{V} f_*([E]\wedge T_{P_j}^n),\qquad
 A_s=\frac1V f_*(b_s T^n),\\
 A&=\frac{2\pi}{V} f_*\big((U-P_j)[E]\wedge \Sigma\big).
\end{aligned}
\]

The next lemma separates the exceptional curvature into three terms.
\begin{lemma}\label{lem-metric-exception}
Let \(\mu\) be the volume form induced by \(q^*h_0\otimes h_E\),
and \(\mu_t\) its fiber density with respect to
\(\sqrt{-1}\,dt\wedge d\bar t\). With the above notation,
\begin{equation}\label{eq-trace-error}
 \sigma_s:=\operatorname{tr}_T (D_s)_+
 \leq \operatorname{tr}_T D_s+C\frac{s}{|s_E|_{h_E}^2+s}\operatorname{tr}_T\omega .
\end{equation}
Fix \(j,\delta,\tau,C_1\). For \(U\) with \(T^N\leq C_1\mu\),
the following estimates are uniform in \(U\). Here \(C\) may
depend on \(j,\delta,\tau,C_1\).
\begin{equation}\label{eq-log-control}
 \lim_{s\downarrow0}\int_{\widehat{\mathcal X}}
 \frac{s}{|s_E|_{h_E}^2+s}\omega\wedge T^n=0 .
\end{equation}
On $\Delta$, we have the identity of currents
\begin{equation}\label{eq-exception}
 \frac1V f_*(D_s\wedge T^n)=\lambda+dd^c(A+A_s),
 \qquad A_s\geq0 .
\end{equation}
If $\|U\|_\infty\leq K$, then
\begin{equation}\label{eq-exception-bound}
 \lambda(\Delta)+\|A\|_{L^\infty(\Delta)}
 \leq C_j(1+K)\delta/V .
\end{equation}
On $\partial\Delta$,
\begin{equation}\label{eq-log-boundary}
 \sup_{|t|=1}A_s(t)\leq C\quad(0<s\leq1),\qquad
 \lim_{s\downarrow0}\sup_{|t|=1}A_s(t)=0 .
\end{equation}
The bound and convergence are uniform in the remaining parameters
and in \(U\).
\end{lemma}
\begin{proof}
\medskip\noindent\textbf{Step 1.} \emph{The positive part trace bound.}
Write \(r=|s_E|_{h_E}^2\) and
\(\Theta_E=-dd^c\log|e_E|_{h_E}^2\). On $\widehat{\mathcal X}\setminus\operatorname{Supp}E$, we have
\[
 D_s-\frac{s}{r+s}\Theta_E
 =\frac{s r}{(r+s)^2}\sqrt{-1}\,
   \partial\log r\wedge\bar\partial\log r\geq0.
\]
For fixed \(s>0\), the left-hand side is smooth across \(E\), so the
inequality holds everywhere. Since \(\Theta_E\geq-C\omega\), we get
\[
  D_s\geq-\frac{Cs}{r+s}\,\omega.
\]
At a fixed point, choose a \(T\)-unitary coframe in which \(D_s\)
is diagonal with eigenvalues \(\lambda_1,\ldots,\lambda_N\).
Writing \(\omega_{k\bar k}\) for the diagonal coefficients of
\(\omega\) in this coframe, we have
\[
  -\lambda_k\leq \frac{Cs}{r+s}\,\omega_{k\bar k}
  \qquad\text{whenever }\lambda_k<0.
\]
Consequently,
\begin{align*}
  \operatorname{tr}_T\bigl((D_s)_+\bigr)-\operatorname{tr}_T D_s
  &=\sum_{k=1}^{N}\bigl(\max\{\lambda_k,0\}-\lambda_k\bigr)\\
  &=\sum_{\lambda_k<0}(-\lambda_k)\\
  &\leq \frac{Cs}{r+s}\sum_{\lambda_k<0}\omega_{k\bar k}\\
  &\leq \frac{Cs}{r+s}\operatorname{tr}_T\omega.
\end{align*}
This proves \eqref{eq-trace-error}.

\medskip\noindent\textbf{Step 2.} \emph{Logarithmic integrability.}
For \eqref{eq-log-control}, fix \(j,\delta,\tau,C_1\). Choose a
fixed $U_0$ as in \eqref{eq-subsolution} with $T_0=T_{U_0}>0$
and $T_0^N\geq C_1\mu$. By comparison and the upper bound for $U$,
$h=U-U_0$ is nonnegative and uniformly bounded, with zero boundary
value. For \(0<e\leq1\), choose a constant $C_0$ such that
\(b(e):=C_0-\log(|s_E|_{h_E}^2+e)\geq1\) on the closed tube. Since $dd^cb(e)=-dd^c\log|e_E|_{h_E}^2-D_e$, the
identity for \(D_e\) above gives \(dd^cb(e)\leq C\omega\)
independently of $e$. Put
$\Sigma_{T_0}=\sum_{\ell=0}^{n-1}T^\ell\wedge T_0^{n-1-\ell}$. Green's formula gives
\[
\begin{aligned}
 \int_{\widehat{\mathcal X}} b(e)\,\omega\wedge(T^n-T_0^n)
 &=\int_{\widehat{\mathcal X}} h\,dd^cb(e)\wedge\omega\wedge \Sigma_{T_0}
   +\int_{\partial \widehat{\mathcal X}} b(e)\,d^ch\wedge\omega\wedge \Sigma_{T_0}\\
 &\leq C\|h\|_\infty\int_{\widehat{\mathcal X}}\omega^2\wedge \Sigma_{T_0} .
\end{aligned}
\]
Near the boundary write \(h=(1-|t|^2)a\) with \(a\geq0\). In particular, the boundary term above is
nonpositive. Stokes' theorem gives, for every closed semipositive
\((N-1,N-1)\)-form \(R_0\),
\[
 \int_{\widehat{\mathcal X}}(T-T_0)\wedge R_0
 =\int_{\partial\widehat{\mathcal X}}d^ch\wedge R_0\leq0.
\]
Replace the factors \(T\) one at a time to obtain
\[
 \int_{\widehat{\mathcal X}}\omega^2\wedge\Sigma_{T_0}
 \leq n\int_{\widehat{\mathcal X}}\omega^2\wedge T_0^{n-1}.
\]
Since \(\log |s_E|_{h_E}^2\) is integrable against the smooth measure
\(\omega\wedge T_0^n\), monotone convergence as \(e\downarrow0\)
gives the first bound in \eqref{eq-log-control}.

For \(0<s<1\), we have
\[
 \frac{s}{|s_E|_{h_E}^2+s}\leq
 \begin{cases}
 2|\log |s_E|_{h_E}^2|/|\log s|,&0<|s_E|_{h_E}^2\leq\sqrt s,\\
 \sqrt s,&|s_E|_{h_E}^2>\sqrt s.
 \end{cases}
\]
 It gives
\[
 \begin{aligned}
 \int_{\widehat{\mathcal X}}\frac{s}{|s_E|_{h_E}^2+s}\omega\wedge T^n
 &\leq \frac{2}{|\log s|}\int_{\widehat{\mathcal X}}|\log |s_E|_{h_E}^2|\,\omega\wedge T^n
       +\sqrt s\int_{\widehat{\mathcal X}}\omega\wedge T^n\\
 &\leq C\left(\frac{2}{|\log s|}+\sqrt s\right).
 \end{aligned}
\]

\medskip\noindent\textbf{Step 3.} \emph{Pushforward and the exceptional terms.}
To prove \eqref{eq-exception}, observe that
\(D_s=2\pi[E]+dd^cb_s\) as currents and
\[
 T^n-T_{P_j}^n=dd^c(U-P_j)\wedge\Sigma.
\]
The logarithm $b_s$ is locally integrable, and the forms in
$\Sigma$ are closed. Thus, as currents on
$\widehat{\mathcal X}$,
\begin{equation}\label{current identity}
 D_s\wedge T^n
 =2\pi[E]\wedge T_{P_j}^n
 +dd^c\bigl(2\pi(U-P_j)[E]\wedge\Sigma+b_s T^n\bigr).
\end{equation}
Since $f$ is proper, $f_{*}$ on (\ref{current identity})
gives \eqref{eq-exception} on the whole disk.

Since off \(0\) their
densities are given by fiber integrals and wedging with \(\sqrt{-1}\,dt\wedge d\bar t\)
gives no mass to \(0\), the degree-zero
currents \(A_s\) and \(A\) are locally integrable.

For \eqref{eq-exception-bound}, assume \(\|U\|_\infty\leq K\).
The form \(\left.T_{P_j}\right|_{\delta=0}\) is pulled back from \(\mathcal X\), and
each component \(D\) of \(E\) has image of codimension at least two.
Therefore, at a general point of \(D\),
\[
 \operatorname{rank}\bigl(T_{P_j}|_{\delta=0,\,D}\bigr)
 \leq\dim q(D)\leq n-1 .
\]
Thus \(\bigl(T_{P_j}|_{\delta=0}\bigr)^n|_D=0\) and
\[
 \lambda(\Delta)
 =\frac{2\pi}{V}\sum_{\ell=1}^n\binom n\ell\delta^\ell
   \int_{\widehat{\mathcal X}}[E]\wedge \bigl(T_{P_j}|_{\delta=0}\bigr)^{n-\ell}\wedge\omega^\ell
 \leq C_j\frac{\delta}{V}.
\]
Because the pullback
of a test $(1,1)$-form
on the disk vanishes on it, a vertical component contributes zero to $A$. For a horizontal component, since $t$ is nonconstant
on \(q(D)\), the slice
$q(D)\cap\pi^{-1}(t)$ has dimension at most $n-2$. and thus the rank of the restriction of \(\left.T_{P_j}\right|_{\delta=0}\) to \(D_t\)
is at most \(n-2\) at general points of a general fiber. For \(n=1\)
there are no horizontal components. The integrals of the closed
background forms on \(D_t\) are constant over the punctured disk,
so \(\bigl(T_{P_j}|_{\delta=0}\bigr)^{n-1}\) vanish on a general fiber.

Since $T_{P_j}|_{\widehat X_t}$ and
$T|_{\widehat X_t}$ belong to the same
Bott--Chern cohomology class, we have
\[
\begin{aligned}
\int_{D_t}\Sigma
&=
\sum_{\ell=0}^{n-1}
\int_{D_t}
T^\ell\wedge T_{P_j}^{n-1-\ell}\\
&=
n\int_{D_t}T_{P_j}^{n-1}.
\end{aligned}
\]
Indeed, each integral in the sum depends only on the
Bott--Chern classes of the closed forms involved.

At $\delta=0$, the restriction of $T_{P_j}$ to $D_t$
has rank at most $n-2$ at a general point. Hence
\[
\int_{D_t}
\left(T_{P_j}|_{\delta=0}\right)^{n-1}=0.
\]
Since the background forms are fixed for each $j$ and
the fiber integrals are constant over the punctured disk,
expanding in $\delta$ gives
\[
\int_{D_t}T_{P_j}^{n-1}=O_j(\delta).
\]
Consequently,
\[
{
\int_{D_t}\Sigma=O_j(\delta).
}
\]

Write \(m_D\) for the multiplicity of \(D\) in \(E\). For \(t\ne0\),
\[
 \begin{aligned}
 |A(t)|
 &=\frac{2\pi}{V}\left|
   \sum_{D:\,f(D)=\Delta}m_D\int_{D_t}(U-P_j)\Sigma\right|\\
 &\leq\frac{2\pi}{V}(K+\|P_j\|_\infty)
       \sum_{D:\,f(D)=\Delta}m_D\int_{D_t}\Sigma\\
 &\leq C_j(1+K)\frac{\delta}{V}.
 \end{aligned}
\]
For each \(D\) with \(f(D)=\Delta\),
\(\dim_{\mathbb C}(D\cap f^{-1}(0))<\dim_{\mathbb C}D\). Hence
\[
 \begin{aligned}
 (A\sqrt{-1}\,dt\wedge d\bar t)(\{0\})
 &=\frac{2\pi}{V}\sum_{D:\,f(D)=\Delta}m_D
   \int_{D\cap f^{-1}(0)}
      (U-P_j)\Sigma\wedge f^*(\sqrt{-1}\,dt\wedge d\bar t)\\
 &=0.
 \end{aligned}
\]
This proves
\eqref{eq-exception-bound}.

\medskip\noindent\textbf{Step 4.} \emph{The boundary term.}
In relative normal crossings charts on the collar,
\[|s_E|_{h_E}^2=e^\phi\prod_i|z_i|^{2m_i},\] where the \(z_i\) are fiber
coordinates and \(\phi\) is smooth and bounded. For \(0<s\leq1\),
\[
 0\leq b_s
 \leq\log\left(1+\frac{Cs}{\prod_i|z_i|^{2m_i}}\right)
 \leq C'+\sum_i m_i|\log|z_i|^2|.
\]
After a partition of unity, the fiber integrals defining \(A_s\)
are over fixed fiber polydisks. The bound above and dominated
convergence give continuity up to \(|t|=1\) for fixed data. On the
boundary, \(U=Q\) gives \(T|_{\widehat X_t}=T_Q|_{\widehat X_t}\), so \eqref{eq-metric-fiber} gives
\[
 A_s(t)=\int_{\widehat X_t}b_s e^Q(|s_E|_{h_E}^2+\tau)\mu_t .
\]
Index the fixed
fiber polydisks by \(B_1,\ldots,B_L\). In the \(\ell\)-th chart,
let \(m_{\ell i}\) be the multiplicity of \(E\) along \(z_i=0\),
with \(m_{\ell i}=0\) if this hyperplane is not a component. Since the density is uniformly bounded in the charts, then
\[
 0\leq\sup_{|t|=1}A_s(t)\leq
 C\sum_{\ell=1}^L\int_{B_\ell}
 \log\left(1+\frac{Cs}{\prod_{i=1}^n|z_i|^{2m_{\ell i}}}\right)
 d\lambda(z)\xrightarrow[s\downarrow0]{}0 .
\]
The last convergence is dominated by the same integrable logarithms
and is independent of \(U\) and the regularization parameters.
\end{proof}

The uniform exponential integrability on the smooth fibers are closely related to
\cite[Lemma~2.6]{CRW26I}.
We give the argument below to ensure that the constants are
uniform in the fiber parameter and the regularization parameters.
\begin{lemma}\label{prop-exp}
For every \(M_0>0\), there are constants \(\alpha>0\) and \(C>0\)
that depend only on \(M_0\) and the fixed geometric data.
Fix any \(j\), there are positive numbers \(\delta_j\), \(0<\delta\leq\delta_j\), and \(0<\tau\leq1\).
Use the boundary value \(Q\) for these parameters from
Lemma~\ref{lem-metric-collar}. Then every smooth function \(v\)
on \(\overline{\widehat{\mathcal X}}\) satisfies the implication
\begin{equation}\label{eq-collarint}
 T_v>0,\qquad v|_{\partial\widehat{\mathcal X}}=Q,\qquad
 \frac{1}{V}\int_{\widehat{\mathcal X}}T_v^N\leq M_0
 \quad\Longrightarrow\quad
 \int_{\widehat{\mathcal X}}e^{-\alpha v}\,\mu\leq C .
\end{equation}
\end{lemma}

\begin{proof}

\medskip
\noindent\textbf{Step 1.} \emph{Reference solution and Green estimate.}

For $0<s\leq\tau$ solve the equation:
\begin{equation}\label{eq-auxiliary}
 \rho_s:=T_U^N/V=s e^U(|s_E|_{h_E}^2+s)\mu,\qquad U|_{\partial \widehat{\mathcal X}}=Q .
\end{equation}
Use the strictly positive extension \(P\) of \(Q\) from
Lemma~\ref{lem-metric-dirichlet}. Apply Lemma \ref{lem-metric-dirichlet} with
\(F=Vs e^P(|s_E|_{h_E}^2+s)\) to obtain \(U\leq C\).
Choose \(C'_j\) from \eqref{eq-collar} so that
\(P_j-C'_j\leq Q\) on the boundary. At fixed \(j,\delta,\tau\) and
for \(s>0\) sufficiently small, we have
\[
 T_{P_j}^N\geq\delta^N\omega^N
 \geq Vs e^{P_j-C'_j}(|s_E|_{h_E}^2+s)\mu,
 \qquad U\geq P_j-C'_j
\]
by comparison. Thus \(\|U\|_\infty\leq C_j\) independently of
\(\delta,\tau,s\) once \(s\) is sufficiently small. Choose \(\delta_j\)
so that \(V\leq 2\left.V\right|_{\delta=0}\) and
\(\lambda(\Delta)+\|A\|_\infty\leq C_j\delta/\bigl(V|_{\delta=0}\bigr)\leq1\)
for \(0<\delta\leq\delta_j\).

Write $T=T_U$, $G=|\partial t|_T^2$, $L=(\log(sG/N))_+$, setting
$L=0$ at critical points. On a smooth fiber put
\[
 p_t=\frac{(T|_{\widehat X_t})^n}{V},\qquad
 H_0(t)=\int_{\widehat X_t} L\,p_t .
\]
Here $p_t$ is a probability measure. Since
$G T^N=N\,\bigl(\sqrt{-1}\,dt\wedge d\bar t\bigr)\wedge T^n$, on each such fiber
\begin{equation}\label{eq-density-ratio}
 \frac{sG}{N}=\frac{p_t}{e^U(|s_E|_{h_E}^2+s)\mu_t}.
\end{equation}
On $|t|=1$ we have $U=Q$ and
\[
 1\leq\frac{sG}{N}=\frac{|s_E|_{h_E}^2+\tau}{|s_E|_{h_E}^2+s}\leq1+\frac{\tau}{|s_E|_{h_E}^2},
 \qquad 0\leq H_0(t)\leq A_\tau(t)\leq C
\]
by \eqref{eq-log-boundary}.

Taking \(-dd^c\) of the logarithmic density in \eqref{eq-auxiliary}
and applying Bochner to \(\partial t\) gives
\[
 \operatorname{Ric}(T)=-T+\varepsilon_jq^*\omega_0
                      +\delta\omega-D_s,\qquad
 \operatorname{tr}_T dd^c\log G\geq-1-\sigma_s\quad(G>0).
\]
A convex smoothing of the positive part with derivative in \([0,1]\)
gives \(\operatorname{tr}_T dd^c L\geq-1-\sigma_s\) in distributions. The truncation
vanishes near the critical set. Then we have
\[
 dd^c H_0\geq -N^{-1}f_*\rho_s-N^{-1}f_*(\sigma_s\rho_s).
\]
Using Lemma~\ref{lem-metric-exception}, we obtain
\[
\begin{aligned}
 dd^c(H_0+A+A_s)&\geq-\lambda-\nu_s,
 \text{where}\ \nu_s&=\frac1N f_*\rho_s+
 \frac C V f_*\left(\frac{s}{|s_E|_{h_E}^2+s}\omega\wedge T^n\right).
\end{aligned}
\]
At fixed \(j,\delta,\tau\), \(T_U^N\leq CsV\mu\).
Thus \eqref{eq-log-control} applies with a common density bound,
and the two terms in \(\nu_s\) have masses \(O(s)\) and \(o(1)\),
respectively, as \(s\downarrow0\). Choose \(s\) so that
\(\nu_s(\Delta)\leq1\), independently of \(v\).

For a positive measure $\Lambda$ of finite mass on $\Delta$,
let $g_\Lambda\leq0$ be its Green potential so that
$dd^c g_\Lambda=\Lambda$.
 For $m=\Lambda(\Delta)>0$ choose $c_0$ so that
$c_0m/\pi\leq1$ for all masses under consideration. Jensen's
inequality gives
\[
 e^{-c_0g_\Lambda(t)}
 \leq\frac1m\int_{\Delta}
       \left|\frac{1-\bar zt}{t-z}\right|^{c_0m/\pi}d\Lambda(z)
 \leq\frac2m\int_{\Delta}\frac{d\Lambda(z)}{|t-z|}.
\]
The area integral of $|t-z|^{-1}$ over $\Delta$ is uniformly
bounded in $z$. For $m=0$ we have $g_\Lambda=0$.
So there exist $C$ such that
\begin{equation}\label{eq-green}
 \int_{\Delta} e^{-c_0 g_\Lambda}\,\sqrt{-1}\,dt\wedge d\bar t\leq C
\end{equation}
for any fixed upper bound on its mass.
The function \(H_0+A+A_s+g_{\lambda+\nu_s}\) is subharmonic.
Its boundary upper limits are bounded by \eqref{eq-log-boundary}
and the boundary bound for \(H_0\), since \(g_{\lambda+\nu_s}\leq0\).
The maximum principle gives \(H_0\leq C-g_{\lambda+\nu_s}\). On the outer annulus,
\eqref{eq-density-ratio} and Jensen's inequality give
\begin{equation}\label{eq-entropy}
 -\int_{\widehat X_t} U\,p_t
 \leq H_0(t)+\log\int_{\widehat X_t}(|s_E|_{h_E}^2+s)\mu_t
 \leq C-g_{\lambda+\nu_s}(t).
\end{equation}

\medskip
\noindent\textbf{Step 2.} \emph{Fiberwise energy and the outer annulus.}
Let \(W\) be the regularized maximum of \(v\) and \(U-1\) with
both radii equal to \(1/4\), as in \cite[Chapter~I, Lemma~5.18]{De12}. Then \(T_W\geq0\) and \(W=v\) near the boundary. Set
\[
 \mathcal E=\frac1V f_*\left((v-W)
                 \sum_{\ell=0}^n T_v^\ell\wedge T_W^{n-\ell}\right),
 \qquad \lambda_v=\frac1V f_*T_v^N .
\]
Then we obtain
\[
 \begin{aligned}
 dd^c\mathcal E
 &=\frac1V f_*\left((T_v-T_W)\wedge
       \sum_{\ell=0}^n T_v^\ell\wedge T_W^{n-\ell}\right)\\
 &=\frac1V f_*(T_v^N-T_W^N)\leq\lambda_v.
 \end{aligned}
\]
Near $\partial\Delta$ we have $\mathcal E=0$ and $g_{\lambda_v}\leq0$.
The distribution \(\mathcal E-g_{\lambda_v}\) is superharmonic.
Its lower boundary limits are nonnegative, so the minimum principle
gives \(\mathcal E\geq g_{\lambda_v}\) almost everywhere.

Write $m(t)=\sup_{\widehat X_t}v$. Then we have
\[
 \mathcal E(t)\leq
 \int_{\widehat X_t\cap\{U-v>2\}}(v-U+1)\,p_t
 \leq\int_{\widehat X_t}(v-U+2)\,p_t .
\]
The last integrand is nonnegative on the complementary set.
By \eqref{eq-entropy}, almost everywhere on $1/2\leq|t|\leq1$,
\[
 g_{\lambda_v}(t)\leq\mathcal E(t)
 \leq m(t)+2-\int_{\widehat X_t}U\,p_t
 \leq m(t)+C-g_{\lambda+\nu_s}(t).
\]
Thus $m(t)\geq g_{\lambda_v+\lambda+\nu_s}(t)-C$. The sum of the
three masses is at most $M_0+2$. Choose $\alpha>0$ small enough
for both \eqref{eq-green} and the normalized fiber estimate
\eqref{eq-metric-fiber-exp} with \(b=1/2\). We obtain
\[
 \begin{aligned}
 \int_{\{1/2\leq |t|<1\}}e^{-\alpha v}\mu
 &=\int_{1/2\leq |t|<1}e^{-\alpha m(t)}
   \left(\int_{\widehat X_t}e^{-\alpha(v-m(t))}\mu_t\right)\sqrt{-1}\,dt\wedge d\bar t\\
 &\leq C\int_{\Delta}
       e^{-\alpha g_{\lambda_v+\lambda+\nu_s}}\sqrt{-1}\,dt\wedge d\bar t\leq C'.
 \end{aligned}
\]

\medskip\noindent\textbf{Step 3.} \emph{Exponential integrability on the inner tube.}
On the compact annulus \(1/2\leq|t|\leq3/4\) this estimate
rules out local uniform collapse on the connected total space.
Together with \(v\leq C\) and \(dd^cv\geq-C\omega\), it allows
Lemma~\ref{lem:uniform-exponential-integrability} to be applied
on \(f^{-1}(\{|t|\leq1/2\})\). Take the smaller of the two
exponents. The choice of \(\delta_j\) preceded the use of \(M_0\),
so it is independent of \(M_0\).
\end{proof}

\subsection{The limiting potential and its auxiliary equations}
\label{sub-test}

In this subsection, we construct a limiting potential with semipositive curvature and
bounded Lelong numbers.

Let \(p\) solve the second equation of \eqref{eq-dir} at \(c=0\).
Thus
\[
  T_p^N/V=e^p\,\bigl(|s_E|_{h_E}^2+\gamma\bigr)\mu,\qquad
  p|_{\partial\widehat{\mathcal X}}=Q .
\]
For \(C_0\geq0\), let \(\mathcal P(C_0)\) be the family of smooth
functions \(w\) on the closed tube with \(T_w\geq0\) and boundary
values at most \(Q+C_0\).

The uniform comparison estimate in
\cite[Proposition~2.9]{CRW26I} provides a lower bound for
the solution relative to the potential with minimal
singularities, even when the volume of the perturbed
K\"ahler class tends to zero. Here we establish the
corresponding estimate for the Dirichlet problem. And since
uniform integrability prevents collapse, it gives a limit
\(\varphi\) with semipositive curvature and an initial Lelong number
bound.

\begin{lemma}\label{lem-metric-limit}
For every \(w\in\mathcal P(C_0)\), we have
\begin{equation}\label{eq-pcomp}
 p\geq w-C(C_0),\qquad -C_j\leq p\leq C .
\end{equation}
Along suitable subsequences the successive limits
\[
 p^{(j)}=\lim_{\delta,\tau\downarrow0}\lim_{\gamma\downarrow0}p,
 \qquad \varphi=\lim_{j\to\infty}p^{(j)}
\]
exist locally in \(L^1\) and almost everywhere. Moreover, the functions
\(p^{(j)}\) are \(q^*(\theta+\varepsilon_j\omega_0)\)-plurisubharmonic and satisfy
\(-C_j\leq p^{(j)}\leq C\). For some \(\alpha_0>0\) independent
of \(j\), we have
\[
 q^*\theta+dd^c\varphi\geq0,\qquad
 \sup_j\int_{\widehat{\mathcal X}}e^{-\alpha_0 p^{(j)}}\mu
       +\int_{\widehat{\mathcal X}}e^{-\alpha_0\varphi}\mu\leq C .
\]
In particular, \(\varphi\not\equiv-\infty\), and for every point
\(x\in\widehat{\mathcal X}\),
\begin{equation}\label{eq:metric-initial-lelong-bound}
 \nu(\varphi,x)\leq N/\alpha_0 .
\end{equation}
\end{lemma}

\begin{proof}
\medskip\noindent\textbf{Step 1.} \emph{Uniform comparison.}
The family \(\mathcal P(C_0)\) is convex and uniformly bounded
above by \eqref{eq-metric-upper}. Its logarithmic regularized maxima
satisfy
\[
 \max_\ell w_\ell-b^{-1}\log l
 \leq b^{-1}\log\!\left(l^{-1}\sum_{\ell=1}^l e^{bw_\ell}\right)
 \leq\max_\ell w_\ell
\]
and belong to the same family. Applying Lemma~\ref{lem-level} to \(p\)
with \(c=c_{\max}=0\), \(r=1/2\), \(\sigma=\mu\) and \(\psi=w\),
we obtain the density bound \(\bigl(|s_E|_{h_E}^2+\gamma\bigr)\mu\leq C\mu\). The first equation in
\eqref{eq-dir} and Lemma~\ref{prop-exp} for \(M_0=1\) give the
normalized competitors. The boundary inequality follows from
\[
 p-\tfrac12(w+w')+\ell\geq \ell-C_0>0
 \qquad(\ell\geq C_0+1).
\]
Testing with \(w\) gives \(p\geq w-C(C_0)\). By \eqref{eq-collar},
\(P_j-C'_j\in\mathcal P(0)\) for a fixed \(C'_j\). Therefore
\[
 -C_j\leq P_j-C'_j-C(0)\leq p\leq C,\qquad
 V^{-1}\int_{\widehat{\mathcal X}}T_p^N
     =\int_{\widehat{\mathcal X}}e^p\,\bigl(|s_E|_{h_E}^2+\gamma\bigr)\mu\leq C .
\]
\medskip\noindent\textbf{Step 2.} \emph{Successive limits and the Lelong bound.}
Lemma~\ref{prop-exp} gives a uniform integral bound for
\(e^{-\alpha_0 p}\). Fix \(j\), the pointwise bounds and
Lemma~\ref{lem:uniform-exponential-integrability} allow successive extractions as \(\gamma\downarrow0\)
and then \(\delta,\tau\downarrow0\). Positivity passes to the
\(L^1_{\mathrm{loc}}\) limit and Fatou's lemma gives
\[
 q^*(\theta+\varepsilon_j\omega_0)+dd^cp^{(j)}\geq0,\qquad -C_j\leq p^{(j)}\leq C,\qquad
 \int_{\widehat{\mathcal X}}e^{-\alpha_0p^{(j)}}\mu\leq C.
\]
The last estimate rules out collapse as \(j\to\infty\). Extracting
again, we have
$
 q^*\theta+dd^c\varphi\geq0$ and Fatou's lemma gives
 $\int_{\widehat{\mathcal X}}e^{-\alpha_0\varphi}\mu\leq C .
$
If \(N/\alpha_0<\lambda<\nu(\varphi,x)\), the local logarithmic
upper bound gives
\[
 C\geq\int_{B(0,r)}e^{-\alpha_0\varphi}\mu
 \geq C^{-1}\int_0^r s^{2N-1-2\alpha_0\lambda}\,ds=+\infty .
\]
It is a contradiction.
\end{proof}

We next choose a smooth auxiliary potential. The resulting
Dirichlet family starts at \(p\).

\begin{lemma}
\label{lem-metric-auxiliary-family}
Fix an integer \(a>N/\alpha_0\) and \(c_{\max}>0\). Along the chosen
subsequences, for each \(k>j\) and fixed \(\delta,\tau\), one can choose
smooth approximants \(\widetilde p_k\) from the defining sequence of
\(p^{(k)}\) so that \(\widetilde\delta\leq\delta\) and
\(\widetilde p_k\to p^{(k)}\) in \(L^1_{\mathrm{loc}}\) as
\(\gamma\downarrow0\). The choice is independent of \(c\).

Define
\begin{equation}\label{eq-metric-test-potential}
 \psi=\log\bigl(e^{\widetilde p_k}+|t|^{2a}e^p\bigr).
\end{equation}
Then \(\psi\) is smooth and
\[
 T_\psi\geq0\quad\text{on }\overline{\widehat{\mathcal X}},
 \qquad Q\leq\psi\leq Q+C\quad\text{on }\partial\widehat{\mathcal X},
\]
where \(C\) is a uniform constant.
For this \(\psi\), the second problem in \eqref{eq-dir}
has a unique smooth solution \(u_c\) for each \(c\in[0,c_{\max}]\).
Moreover, the solution depends smoothly on \(c\), and \(u_0=p\).
\end{lemma}

\begin{proof}
Take a compact exhaustion \(K_\ell\) of \(\widehat{\mathcal X}\).
By the successive \(L^1_{\mathrm{loc}}\) limits in
Lemma~\ref{lem-metric-limit}, at the \(\ell\)-th term of the chosen
sequence \(\gamma\downarrow0\) we can choose the outer parameters
\((\widetilde\delta,\widetilde\tau)\) and then the inner parameter
\(\widetilde\gamma\) from the defining sequence for \(p^{(k)}\) so that
\[
 0<\widetilde\delta\leq\min\{\delta,1/\ell\},\qquad
 \|\widetilde p_k-p^{(k)}\|_{L^1(K_\ell,\mu)}<1/\ell .
\]
Since \(k>j\) and \(\widetilde\delta\leq\delta\),
\[
 (\varepsilon_j-\varepsilon_k)q^*\omega_0
             +(\delta-\widetilde\delta)\omega\geq0 .
\]

Thus both branches of the logarithmic maximum
\(\psi=\log(e^{\widetilde p_k}+e^{p+a\log|t|^2})\)
are $(q^*(\theta+\varepsilon_j\omega_0)+\delta\omega)$-plurisubharmonic and smooth at $t=0$.
The collar bound gives \(\widetilde p_k\leq Q+C\) on the boundary,
so
\[
 Q\leq\log(e^{\widetilde p_k}+e^Q)\leq Q+\log(1+e^C).
\]
Lemma~\ref{lem-metric-dirichlet} gives \(u_c\), smooth in \(c\).
Uniqueness gives \(u_0=p\).
\end{proof}

For convenience of calculations in the next, we write
\[
 \begin{gathered}
 T=T_u,\qquad H=u-\psi,\qquad h=-\partial_cu,\qquad
 H_+=\max\{H,0\},\\
 \rho=\frac{T^N}{V}=e^{u+cH}\bigl(|s_E|_{h_E}^2+\gamma\bigr)\mu,\qquad
 M_c=\int_{\widehat{\mathcal X}}\rho .
 \end{gathered}
\]
We write \(e=o(1)\) for a nonnegative error \(e\) if
\begin{equation}\label{eq-order}
 \lim_{j\to\infty}\sup_{k>j}
 \limsup_{\delta,\tau\downarrow0}
 \limsup_{\gamma\downarrow0}
 \sup_{0\leq c\leq c_{\max}} e=0 .
\end{equation}

We establish some estimates for the solutions.
\begin{lemma}
\label{lem-metric-parameter}
Let \(\psi\) and \(u=u_c\) be as in
Lemma~\ref{lem-metric-auxiliary-family}. Use the notation
\(T,H,h,\rho,H_+\) introduced above, and interpret \(o(1)\) as in
\eqref{eq-order}. Uniformly for \(0\leq c\leq c_{\max}\), we have
\begin{equation}\label{eq-uniform}
 H\geq-C,\qquad u\leq p+C',\qquad
 H\leq p-\widetilde p_k+C',\qquad |u|\leq C_{j,k}.
\end{equation}
Moreover, \(H\) is uniformly bounded on \(1/2\leq|t|\leq1\).
For a sufficiently large fixed \(R\),
\begin{equation}\label{eq-shell}
 \mu\{H>R-1\}=o(1),\qquad
 \int_{\{R\leq H\leq R+1\}}\rho=o(1).
\end{equation}
At \(c=0\) we also have \(\int_{\{H>R\}}\rho=o(1)\). Finally,
\begin{equation}\label{eq-metric-variation}
 \partial_c\rho=-(\operatorname{tr}_T dd^c h)\rho=(H-(1+c)h)\rho,
\end{equation}
and
\begin{equation}\label{eq-h}
 h\geq-C,\qquad \operatorname{tr}_T dd^c h\leq C,\qquad
 h\leq C+H_+,\qquad |\partial_c\rho|\leq C(1+H_+)\rho.
\end{equation}
\end{lemma}

\begin{proof}
\medskip\noindent\textbf{Step 1.} \emph{Pointwise and collar bounds.}
By Lemma~\ref{lem-metric-auxiliary-family}, \(\psi\in\mathcal P(C_0)\)
for a fixed \(C_0\). Applying Lemma~\ref{lem-level} with \(\sigma=\mu\),
\(c_{\max}/(1+c_{\max})<r<1\), and competitor \(\psi\), we have \(H\geq-C\).
Since \(u\in\mathcal P(0)\), applying \eqref{eq-pcomp}, we have
\[
 -C-C_k\leq\psi-C\leq u\leq p+C',\qquad
 H\leq p-\widetilde p_k+C'.
\]
On \(1/2\leq|t|\leq1\),
\[
 -C\leq H\leq p+C'-(p+a\log|t|^2)\leq C'+a\log4 .
\]

\medskip\noindent\textbf{Step 2.} \emph{The upper level sets.}
Choose \(R>C'+a\log 4+2\). By the collar bound and
\eqref{eq-uniform},
\[
 \mu\{H>R-1\}
 \leq\mu\{|t|<1/2,\ p-\widetilde p_k>1\}
 \leq\int_{\{|t|\leq1/2\}}|p-\widetilde p_k|\,\mu.
\]
On \(K=f^{-1}(\{|t|\leq1/2\})\), By
Lemmas~\ref{lem-metric-limit} and~\ref{lem-metric-auxiliary-family},
for fixed \(k>j\) we have
\[
 \begin{aligned}
 \limsup_{\delta,\tau\downarrow0}\ \limsup_{\gamma\downarrow0}
 \int_K |p-\widetilde p_k|\,\mu
 &\leq \int_K |p^{(j)}-p^{(k)}|\,\mu\\
 &\leq 2\sup_{i\geq j}\int_K|p^{(i)}-\varphi|\,\mu
 \xrightarrow[j\to\infty]{}0 .
 \end{aligned}
\]
The bound is independent of \(c\) and uniform for \(k>j\).
On \(\{R\leq H\leq R+1\}\), we have
\(\rho\leq C e^{c_{\max}(R+1)}\mu\). When \(c=0\), we have \(\rho\leq C\mu\) on
the whole tube, which also gives \(\int_{\{H>R\}}\rho=o(1)\).  This proves
\eqref{eq-shell}.

\medskip\noindent\textbf{Step 3.} \emph{Variation of the Monge--Amp\`ere measure.}
By Lemma~\ref{lem-metric-auxiliary-family}, \(u_c\) depends smoothly
on \(c\) with \(Q\) and \(\psi\) fixed. Thus \(h=0\) on the boundary,
and differentiating both expressions for \(\rho\) yields
\[
 \partial_c\rho
 =-\frac{N}{V}dd^ch\wedge T^{N-1}
 =-(\operatorname{tr}_T dd^c h)\rho
 =\bigl(H-(1+c)h\bigr)\rho .
\]
In particular, \(\operatorname{tr}_T dd^c h=(1+c)h-H\). At an interior minimum
of \(h\), this implies \((1+c)h\geq H\geq-C\). Together with
the boundary condition this gives \(h\geq-C\).

Since \(T_\psi\geq0\) by Lemma~\ref{lem-metric-auxiliary-family}, then
\[
 \operatorname{tr}_T dd^c H=N-\operatorname{tr}_T T_\psi\leq N,
 \qquad
 \operatorname{tr}_T dd^c\bigl((1+c)h-H\bigr)
 \geq(1+c)\bigl((1+c)h-H\bigr)-N .
\]
On the boundary, \((1+c)h-H=-H\leq C\). At an interior maximum,
the last differential inequality gives
\((1+c)h-H\leq N/(1+c)\). Therefore
\(\operatorname{tr}_T dd^c h=(1+c)h-H\leq C\), and thus \(h\leq C+H_+\).
Finally, the lower bound for \(h\) and the upper bound for
\(\operatorname{tr}_T dd^c h\) give
\[
 -C\leq H-(1+c)h\leq H_++C.
\]
Using \eqref{eq-metric-variation} proves \eqref{eq-h}. In
particular, \(\partial_c\rho\geq-C\rho\).
\end{proof}

Set \(G=|\partial t|_T^2\) and \(\kappa=1-|t|^2\). Then
\[
 G T^N=N\sqrt{-1}\,dt\wedge d\bar t\wedge T^n,
 \qquad \operatorname{tr}_T dd^c\kappa=-G .
\]
Recall the regularized exceptional curvature and its positive
trace from \eqref{eq-trace-error}:
\[
 D_\gamma=-dd^c\log|e_E|_{h_E}^2+
                dd^c\log(|s_E|_{h_E}^2+\gamma),
 \qquad \sigma_\gamma=\operatorname{tr}_T(D_\gamma)_+ .
\]
Here \(e_E\) is a local frame of \(\mathcal O(E)\), and the
positive part is taken with respect to \(T\).

The horizontal estimate gives two vanishing terms in the
prescribed limits: the weighted exceptional curvature and the
large-\(G\) tail.

\begin{lemma}\label{prop-schwarz}
Fix $j,k$. As $\gamma\downarrow0$ and then $\delta,\tau\downarrow0$,
the following estimates hold uniformly for $0\leq c\leq c_{\max}$.
Here $o(1)$ refers to \eqref{eq-order}.
\begin{enumerate}[(i)]
\item\label{item-curvature}
We have $\int_{\widehat{\mathcal X}}\kappa\sigma_\gamma\,\rho=o(1)$.
In particular, $\int_K\sigma_\gamma\,\rho=o(1)$ for each compact $K\subset \widehat{\mathcal X}$.
\item\label{item-horizontal}
There exists a constant $C>1$ independent of $j,k$ such that
\begin{equation}\label{eq-schwarz-tail}
 \int_{\{|t|\leq3/4,\ G>C\}}G(1+\log G)\,\rho=o(1).
\end{equation}
\end{enumerate}
\end{lemma}

\begin{proof}

We first prove \ref{item-curvature}.
By \eqref{eq-uniform}, $|u|\leq C_{j,k}$ on $\overline{\widehat{\mathcal X}}$
and $|H|\leq C_0$ on the outer collar. Since $T^N\leq C_{j,k}\mu$,
we can use \eqref{eq-log-control}.

Since
\((\operatorname{tr}_T D_\gamma)\rho=N D_\gamma\wedge T^n/V\),
we apply \eqref{eq-trace-error} and \eqref{eq-exception} to obtain
\[
 \frac1N\int_{\widehat{\mathcal X}}\kappa\sigma_\gamma\,\rho
 \leq\int_{\Delta}\kappa\,\lambda+
       \int_{\Delta}\kappa\,dd^c(A+A_\gamma)+o(1).
\]
 Green's formula gives
\[
 \int_{\Delta}\kappa\,dd^c(A+A_\gamma)
 =-\int_{\Delta}(A+A_\gamma)\,\sqrt{-1}\,dt\wedge d\bar t
   +\int_{\partial\Delta}(A+A_\gamma)(-d^c\kappa).
\]
For fixed data, \(A\) and \(A_\gamma\) are smooth in the collar.
Thus Green's formula is valid by integration on smaller disks
and passage to the boundary.
Since $A_\gamma\geq0$, we obtain from \eqref{eq-log-boundary}
and \eqref{eq-exception-bound}
\[
 \frac1N\int_{\widehat{\mathcal X}}\kappa\sigma_\gamma\,\rho
 \leq C_{j,k}\frac{\delta}{V}
 +\int_{\partial\Delta} A_\gamma(-d^c\kappa)+o(1)
 \leq C_{j,k}\frac{\delta}{\left.V\right|_{\delta=0}}+o(1).
\]
 Since $\left.V\right|_{\delta=0}>0$ and $\inf_K\kappa>0$ for
each nonempty compact $K\subset \widehat{\mathcal X}$, this proves \ref{item-curvature}.

As for \ref{item-horizontal}, the boundary condition and
\eqref{eq-metric-fiber} give
\[
 (T|_{\widehat X_t})^n=V e^Q(|s_E|_{h_E}^2+\tau)\mu_t\quad (|t|=1),\qquad
 G|_{\partial \widehat{\mathcal X}}=N e^{-cH}\frac{|s_E|_{h_E}^2+\tau}{|s_E|_{h_E}^2+\gamma}.
\]
Taking $-dd^c$ of the logarithm of the density of $T^N$ in local
coordinates, we obtain
\[
 \operatorname{Ric}(T)=-(1+c)T+cT_\psi+\varepsilon_jq^*\omega_0
                 +\delta\omega-D_\gamma\geq-(1+c)T-D_\gamma .
\]
Thus the Bochner inequality for $\partial t$ gives
$$\operatorname{tr}_T dd^c\log G\geq-(1+c)-\sigma_\gamma$$ on  $\{G>0\}$.
Choose $A_0$ independent of $j,k$ so that
$e^{A_0-1}>2(1+c_{\max})$ and $A_0\geq1+\log N+c_{\max} C_0$.
Set $L_+=(\log G+|t|^2-A_0)_+$, extended by zero at $G=0$.
On $\{L_+>0\}$ we have $G>e^{A_0-1}$ and
\[
 \operatorname{tr}_T dd^c(\log G+|t|^2-A_0)
 \geq G-(1+c)-\sigma_\gamma\geq G/2-\sigma_\gamma .
\]
To justify the truncation, take smooth convex approximations of
the positive part that vanish on $(-\infty,0]$ and whose
derivatives increase from $0$ to $1$ on $(0,\epsilon)$.
Their compositions with $\log G+|t|^2-A_0$ vanish near $\{G=0\}$.
The chain rule adds a nonnegative term to the Laplacian.
Since
$\kappa|_{\partial \widehat{\mathcal X}}=0$ and $\operatorname{tr}_T dd^c\kappa=-G$, we get
\[
 \frac12\int_{\{L_+>0\}}\kappa G\,\rho+
       \int_{\widehat{\mathcal X}} L_+G\,\rho
 \leq\frac{N}{V}\int_{\partial \widehat{\mathcal X}}L_+(-d^c\kappa)\wedge T^n
       +\int_{\widehat{\mathcal X}}\kappa\sigma_\gamma\,\rho .
\]
On \(\partial\widehat{\mathcal X}\) we have
\(L_+\leq\log(1+\tau/|s_E|_{h_E}^2)\).
The boundary term uses
\(A_\tau=V^{-1}f_*(\log(1+\tau/|s_E|_{h_E}^2)T^n)\), the same
pushforward as \(A_\gamma\) with smoothing parameter \(\tau\).
Consequently,
\[
 \frac{N}{V}\int_{\partial \widehat{\mathcal X}}L_+(-d^c\kappa)\wedge T^n
 \leq N\int_{\partial\Delta}A_\tau(t)(-d^c\kappa)
 \longrightarrow0
\]
by \eqref{eq-log-boundary}. By \ref{item-curvature}
the remaining term also tends to zero.
For $G>C=e^{2A_0+1}$ we have $2L_+\geq1+\log G$.
Thus $$\int_{\{G>C\}}G(1+\log G)\rho\leq2\int_{\widehat{\mathcal X}} L_+G\rho=o(1),$$
which proves \ref{item-horizontal}.
\end{proof}

\subsection{The weighted Bochner estimate and control of the mass}
\label{sub-transport}
In this subsection, we prove that the normalized Monge--Amp\`ere masses remain bounded and their
upper-level tails tend to zero uniformly in \(c\).

Let \(u=u_c\) solve the second problem of \eqref{eq-dir} with
auxiliary potential \(\psi\) from \eqref{eq-metric-test-potential}.
The parameter ranges over \(0\leq c\leq c_{\max}\), with
\(c_{\max}\) fixed.

Take \(R\) from Lemma~\ref{lem-metric-parameter}. It is the fixed
threshold for the shell \(R\leq H\leq R+1\). Take a smooth
nondecreasing cutoff $0\leq\chi\leq1$ equal to zero on
$(-\infty,R]$ and one on $[R+1,\infty)$. Choose a smooth convex
function $f_0$ with $c_{\max}+2\leq f_0'\leq D-1$ for some $D$ and
$f_0''>0$ on $[-R-1,-R]$. Define
\[
 W=e^{-f_0(-H)-cH},\qquad
 \mathfrak p=-\log\frac{\mu}{d\lambda}-u-\log|e_E|_{h_E}^2+f_0(-H).
\]
Here \(d\lambda\) is coordinate volume and \(\mu\) is the volume form
from \(q^*h_0\otimes h_E\). The frame \(e_E\) is a local holomorphic
frame of \(\mathcal O(E)\), and \(s_E\) is its canonical section. Equip \(\mathcal O(E)\) with
the regularized metric
\[
 h_{E,\gamma}=\frac{h_E}{|s_E|_{h_E}^2+\gamma}.
\]
Its curvature is
\(D_\gamma=-dd^c\log|e_E|_{h_E}^2+
dd^c\log(|s_E|_{h_E}^2+\gamma)\). We have
\[
 |s_E|_{h_{E,\gamma}}^2
 =\frac{|s_E|_{h_E}^2}{|s_E|_{h_E}^2+\gamma}\leq1 .
\]

We will show that the weighted Bochner estimate gives a section close to
\(s_E\chi(H)\) whose \(\bar\partial\)-derivative is small in the
weighted norm.

\begin{lemma}\label{lem-bochner}
With the notation above, for a sufficiently large fixed \(C_h\), the weight \(W\) is uniformly
bounded on \(R\leq H\leq R+1\) and satisfies
\begin{equation}\label{eq-W}
 W\geq C^{-1} e^{2H}\geq C'^{-1}
 (1+H_+^2+e^h+h+C_h),\qquad h+C_h\geq1 .
\end{equation}
And there is a section $w=s_E\chi(H)-U$ of $\mathcal O(E)$ with
\begin{equation}\label{eq-bochner}
 \int_{\widehat{\mathcal X}} (|U|_{h_{E,\gamma}}^2+|\bar\partial w|_{T,h_{E,\gamma}}^2)W\rho=o(1).
\end{equation}
The norm of \(\bar\partial w\) uses \(T\) on the form index and
\(h_{E,\gamma}\) on the line bundle, and we take \(\bar\partial w\) in the
sense of distributions.
\end{lemma}

\begin{proof}
\medskip\noindent\textbf{Step 1.} \emph{Bounds for the weight.}
On the shell \(R\leq H\leq R+1\), \(W\leq C\). For \(H\geq0\),
\[
 -f_0(-H)-cH\geq -f_0(0)+(c_{\max}+2-c)H\geq2H-f_0(0).
\]
For \(-C\leq H\leq0\), \(W\) is bounded away from zero. Now
\(-C\leq h\leq C+H_+\) implies \eqref{eq-W} after fixing \(C_h\).

\medskip\noindent\textbf{Step 2.} \emph{Curvature and the weighted estimate.}
View sections of \(\mathcal O(E)\) as top forms with values in
\(-K_{\widehat{\mathcal X}}+E\). The weight \(\mathfrak p\) is a
smooth metric weight on that bundle. For a section \(w\) with
local coefficient \(w_{\rm loc}\), the corresponding norm density is
\[
 |w_{\rm loc}|^2e^{-\mathfrak p}d\lambda
 =|w|_{h_{E,\gamma}}^2W e^{u+cH}(|s_E|_{h_E}^2+\gamma)\mu
 =|w|_{h_{E,\gamma}}^2W\rho .
\]
The density of \(\mu\) and the positivity of \(T_\psi\) give
\[
 dd^c\log(\mu/d\lambda)=q^*\theta-dd^c\log|e_E|_{h_E}^2,
 \qquad dd^cH=T-T_\psi\leq T .
\]
Thus the curvature satisfies
\[
 \begin{aligned}
 dd^c\mathfrak p&=-T+\varepsilon_jq^*\omega_0+\delta\omega-f_0'(-H)dd^cH+
 f_0''(-H)\sqrt{-1}\partial H\wedge\bar\partial H\\
 &\geq-DT+f_0''(-H)\sqrt{-1}\partial H\wedge\bar\partial H .
\end{aligned}
\]

The form
\[
 \Omega=\omega+dd^c[-\log(1-|t|^2)]
       =\omega+\frac{\sqrt{-1}\,dt\wedge d\bar t}{(1-|t|^2)^2}
\]
is a complete K\"ahler metric on the interior by properness of $f$
by the completeness of the Poincar\'e metric on the disk.
For \(\vartheta>0\), use the complete metric \(T_\vartheta=T+\vartheta\Omega\)
and the weight \(\mathfrak p\).
The form
$g=s_E\bar\partial\chi(H)$ is closed and compactly supported in
the interior by the choice of $R$.

For a smooth compactly supported $(-K_{\widehat{\mathcal X}}+E)$-valued
$(N,1)$-form $\zeta$, the Bochner--Kodaira--Nakano inequality
\cite[Chapter VII, (2.1), p.~332]{De12} gives
\[
 \|\bar\partial\zeta\|_{T_\vartheta}^2+\|\bar\partial_\vartheta^*\zeta\|_{T_\vartheta}^2
 +D\|\zeta\|_{T_\vartheta}^2
 \geq\int_{\widehat{\mathcal X}}
 f_0''(-H)\left|\sum_\ell H_\ell\zeta_{\bar\ell}\right|^2 W\rho .
\]

On the line bundle, the norm in the integral uses \(h_{E,\gamma}\).
The displayed square comes from the rank-one curvature term,
and the negative term costs at most $D\|\zeta\|_\vartheta^2$ since
\(T\leq T_\vartheta\). This estimate holds on the joint domain by complete-metric graph
approximation \cite[Chapter VIII, Theorem 3.2(a), pp.~368--370]{De12}
and Fatou. Since \(|s_E|_{h_{E,\gamma}}\leq1\) and
\(\sup_{R\leq H\leq R+1}|\chi'(H)|^2/f_0''(-H)<\infty\),
Cauchy--Schwarz gives,
\[
 |\langle g,\zeta\rangle_{T_\vartheta}|^2
 \leq C\left(\int_{\{R\leq H\leq R+1\}}W\rho\right)
 \bigl(\|\bar\partial_\vartheta^*\zeta\|_{T_\vartheta}^2
                         +D\|\zeta\|_{T_\vartheta}^2\bigr).
\]
\medskip\noindent\textbf{Step 3.} \emph{The approximate solution.}
Let $\mathcal H^0_\vartheta$
and $\mathcal H^1_\vartheta$ denote the corresponding
weighted $L^2$ spaces of bundle-valued $(N,0)$-forms
and $(N,1)$-forms, respectively.

On the space of smooth compactly supported
bundle-valued $(N,1)$-forms, define
\[
\mathcal T_\vartheta(\zeta)
=
\left(\bar\partial_\vartheta^*\zeta,
\sqrt D\,\zeta\right)
\in
\mathcal H^0_\vartheta\oplus\mathcal H^1_\vartheta.
\]
The estimate established above implies
\[
\left|\langle g,\zeta\rangle_{T_\vartheta}\right|^2
\leq
C\left(
\|\bar\partial_\vartheta^*\zeta\|^2_{T_\vartheta}
+D\|\zeta\|^2_{T_\vartheta}
\right).
\]
Therefore, the linear functional
\[
\mathcal L_\vartheta
\bigl(\mathcal T_\vartheta(\zeta)\bigr)
=
\langle g,\zeta\rangle_{T_\vartheta}
\]
is well-defined and bounded on the range of
$\mathcal T_\vartheta$.

By the Hahn--Banach theorem, it extends to the whole
Hilbert space
$\mathcal H^0_\vartheta\oplus\mathcal H^1_\vartheta$.
The Riesz representation theorem then gives
$U_\vartheta\in\mathcal H^0_\vartheta$ and
$V_\vartheta\in\mathcal H^1_\vartheta$ such that
\[
\langle g,\zeta\rangle_{T_\vartheta}
=
\langle U_\vartheta,
\bar\partial_\vartheta^*\zeta\rangle_{T_\vartheta}
+
\sqrt D\,
\langle V_\vartheta,\zeta\rangle_{T_\vartheta},
\]
and
\[
\|U_\vartheta\|^2_{T_\vartheta}
+
\|V_\vartheta\|^2_{T_\vartheta}
\leq
C\int_{\{R\leq H\leq R+1\}}W\rho.
\]
Equivalently, in the sense of distributions,
\[
\bar\partial U_\vartheta+\sqrt D\,V_\vartheta=g.
\]
 Projecting \(V_\vartheta\) onto the
closed-form subspace preserves this representation and its norm
bound. Its orthogonal complement is annihilated by
\(\bar\partial_\vartheta^*\), so the representation extends to
the full adjoint domain.
Therefore
\[
 \bar\partial U_\vartheta+\sqrt D\,V_\vartheta=g,\qquad
 \|U_\vartheta\|_{T_\vartheta}^2+\|V_\vartheta\|_{T_\vartheta}^2
 \leq C\int_{\{R\leq H\leq R+1\}}W\rho .
\]
The top-form norm is independent of \(\vartheta\), and
\(\|V_\vartheta\|_{\vartheta_0}\leq\|V_\vartheta\|_\vartheta\)
for \(0<\vartheta\leq\vartheta_0\), since only the inverse metric on
the antiholomorphic index varies. Take a diagonal weak limit in
the spaces for \(\vartheta_0\downarrow0\). The distributional
identity passes to the limit, and lower semicontinuity followed
by monotone convergence gives, for \(w=s_E\chi(H)-U\),
\[
 \int_{\widehat{\mathcal X}}(|U|_{h_{E,\gamma}}^2+|\bar\partial w|_{T,h_{E,\gamma}}^2)W\rho
 \leq C(1+D)\int_{\{R\leq H\leq R+1\}}W\rho=o(1).
\]
\end{proof}

 The next lemma extends
this estimate to the whole parameter interval and bounds the total
mass. Recall the total mass \(M_c=\int_{\widehat{\mathcal X}}\rho\).
\begin{lemma}\label{lem-metric-mass}
With the cutoff function \(\chi\) above, set
\[
 \eta(H)=\frac{\log(1+\chi(H)^2)}{\log 2},\qquad
 I(c)=\int_{\widehat{\mathcal X}}\eta(H)\rho .
\]
Then, in the order of limits \eqref{eq-order},
\begin{equation}\label{eq-small}
 \sup_{0\leq c\leq c_{\max}}I(c)=o(1),\qquad
 \sup_{0\leq c\leq c_{\max}}M_c\leq C
\end{equation}
for sufficiently advanced indices. In particular,
\(\sup_{0\leq c\leq c_{\max}}\int_{\{H\geq R+1\}}\rho=o(1)\).
\end{lemma}

\begin{proof}
\noindent\textbf{Step 1.} \emph{An interior test function.}
We use the section $w$ given by Lemma~\ref{lem-bochner}.
Let $\xi$ be a smooth cutoff function on the disk, supported in $|t|<3/4$,
with \(0\leq\xi\leq1\) and \(\xi=1\) on \(|t|\leq1/2\).
Recall the horizontal term \(G=|\partial t|_T^2\).
We have \( |\partial\xi|_T^2+|\operatorname{tr}_T dd^c\xi|\leq CG\),
and Stokes' theorem on smooth fibers gives
\[
 \int_{\widehat{\mathcal X}} G\rho=\frac{N}{V}\int_{\Delta}
             \left(\int_{\widehat X_t}T^n\right)\sqrt{-1}\,dt\wedge d\bar t=N\int_{\Delta}\sqrt{-1}\,dt\wedge d\bar t .
\]
Integrating by parts and using \(h\geq-C\), \(\operatorname{tr}_T dd^c h\leq C\)
and \(|\partial\xi|_T^2\leq CG\) yields
\[
 \begin{aligned}
 \int \xi^2 e^{-h}|\partial h|_T^2\rho
 &=\int \xi^2 e^{-h}\operatorname{tr}_T dd^c h\,\rho+
   2\operatorname{Re}\int \xi e^{-h}
     \langle\partial\xi,\partial h\rangle_T\rho\\
 &\leq C(1+M_c)+\tfrac12\int \xi^2 e^{-h}|\partial h|_T^2\rho .
 \end{aligned}
\]
Here and in this proof unqualified integrals are over
\(\widehat{\mathcal X}\). Take a smooth concave function \(p_0\) on
\([0,\infty)\) with \(p_0(0)=0\), \(p_0''=-1\) on an interval
containing the range of \(h+C_h\) on the transition annulus, and
\(p_0'=1\) for large arguments, so that \(1\leq p_0'\leq C\).
Set \(B=\xi^2p_0(h+C_h)\). Using \eqref{eq-W}, boundedness of \(h\)
on the transition annulus, and \(0\leq\xi^4\leq\xi^2\), we obtain
\[
 0\leq B\leq CW,\qquad
 \int|\partial B|_T^2W^{-1}\rho
 \leq C\int(G+\xi^2e^{-h}|\partial h|_T^2)\rho
 \leq C(1+M_c).
\]
Evaluating $p_0$ and its derivatives at $h+C_h$, we obtain
\[
\begin{aligned}
 \operatorname{tr}_T dd^c B
 &=\xi^2p_0'\operatorname{tr}_T dd^c h+\xi^2p_0''|\partial h|_T^2
    +p_0\operatorname{tr}_T dd^c(\xi^2)
    +4\xi p_0'\operatorname{Re}\langle\partial\xi,\partial h\rangle_T\\
 &\leq \xi^2p_0'\operatorname{tr}_T dd^c h+
       C\mathbf{1}_{\{1/2\leq|t|\leq3/4\}}G .
\end{aligned}
\]

\medskip
\noindent\textbf{Step 2.} \emph{Integration by parts and the horizontal estimate.}
Set
\[
 F_w=\log(1+|w|_{h_{E,\gamma}}^2),\qquad
 \mathcal A=\frac{\langle\bar\partial w,w\rangle_{h_{E,\gamma}}}{1+|w|_{h_{E,\gamma}}^2},
\]
In a normal frame, differentiating gives
\[
\begin{aligned}
 dd^c F_w
 &=\sqrt{-1}\partial\mathcal A-\sqrt{-1}\bar\partial\overline{\mathcal A}
 -\frac{|w|_{h_{E,\gamma}}^2}{1+|w|_{h_{E,\gamma}}^2}D_\gamma\\
 &\quad+\frac{\sqrt{-1}}{(1+|w|_{h_{E,\gamma}}^2)^2}
 \bigl(D'_{h_{E,\gamma}}w\wedge\overline{D'_{h_{E,\gamma}}w}-
 \overline{\bar\partial w}\wedge\bar\partial w\bigr),
\end{aligned}
\]
Contract the products in the metric \(h_{E,\gamma}\) and write
\(D'_{h_{E,\gamma}}\) for the \((1,0)\) part of its Chern connection.
Local elliptic regularity for \(\bar\partial\) on sections gives
\(w\in W^{1,2}_{\mathrm{loc}}\). The coefficients of the quadratic
terms are bounded, so smooth approximation gives the identity
in the sense of distributions. Test the identity against
\(BN T^{N-1}/V\). Drop the positive quadratic term and recall
that \(\sigma_\gamma=\operatorname{tr}_T(D_\gamma)_+\). Using
\(|\mathcal A|_T\leq|\bar\partial w|_{T,h_{E,\gamma}}/2\), we have
\[
\begin{aligned}
 \int_{\widehat{\mathcal X}} F_w\operatorname{tr}_T dd^c B\,\rho
 &\geq -\int_{\widehat{\mathcal X}} B\sigma_\gamma\rho-C\int_{\widehat{\mathcal X}} B|\bar\partial w|_{T,h_{E,\gamma}}^2\rho\\
 &\quad-C\bigg(\int_{\widehat{\mathcal X}}|\bar\partial w|_{T,h_{E,\gamma}}^2 W\rho\bigg)^{1/2}
          \bigg(\int_{\widehat{\mathcal X}}|\partial B|_T^2W^{-1}\rho\bigg)^{1/2}\\
 &\geq -o(1)(1+\sqrt{M_c}).
\end{aligned}
\]
Indeed, \(B\leq C_{j,k}\) is supported in \(|t|\leq3/4\), so the
first term tends to zero in the inner limits by
Lemma \ref{prop-schwarz}.\ref{item-curvature}. The other terms use
\eqref{eq-bochner}. On the transition annulus \(w=-U\), and
\[
 GF_w\leq
 \begin{cases}
 C|U|_{h_{E,\gamma}}^2,&G\leq C,\\
 G\log G+|U|_{h_{E,\gamma}}^2,&G>C>1.
 \end{cases}
\]
 Thus \eqref{eq-bochner} and
\eqref{eq-schwarz-tail} imply
\[
 \int_{\{1/2\leq|t|\leq3/4\}} F_wG\rho
 \leq C\int_{\widehat{\mathcal X}}|U|_{h_{E,\gamma}}^2 W\rho+
       \int_{\{|t|\leq3/4,\ G>C\}}G\log G\,\rho=o(1).
\]
Combine the upper bound for \(\operatorname{tr}_T dd^c B\) with
the preceding lower bound for its integral against \(F_w\rho\).
Use \eqref{eq-metric-variation} to obtain
\begin{equation}\label{eq-transport}
 \int_{\widehat{\mathcal X}} \xi^2 p_0'(h+C_h) F_w \,\partial_c\rho
 \leq o(1)(1+\sqrt{M_c}).
\end{equation}

\noindent\textbf{Claim.}
Uniformly on \(0\leq c\leq c_{\max}\), we have
\[
 I'(c)\leq C'I(c)+o(1).
\]

\begin{proof}[Proof of the claim.]
We replace \(F_w\) in \eqref{eq-transport} by
\((\log 2)\eta(H)\). The coefficients \(\xi^2 p_0'(h+C_h)\) are
uniformly bounded.
First, the Lipschitz bound for $\log(1+|\cdot|^2)$ applied to $w$
and $s_E\chi(H)$, together with \eqref{eq-h}, bounds the error by
\[
 C\int_{\widehat{\mathcal X}} |U|_{h_{E,\gamma}}(1+H_+)\rho
 \leq C\left(\int_{\widehat{\mathcal X}}|U|_{h_{E,\gamma}}^2W\rho\right)^{1/2}
       \left(\int_{\widehat{\mathcal X}}\frac{(1+H_+)^2}{W}\rho\right)^{1/2}
 =o(1)\sqrt{M_c}
\]
by \eqref{eq-W} and \eqref{eq-bochner}.
Next, replacing $|s_E|_{h_{E,\gamma}}^2$ by $1$ costs at most
\[
 C_{j,k}\int_{\widehat{\mathcal X}} \frac{\gamma}{|s_E|_{h_E}^2+\gamma}\rho
 \leq C'_{j,k}\gamma ,
\]
since $|H|\leq C_{j,k}$.
On the support of $\eta(H)$ we have $\xi=1$.
Since $\partial_c\rho\geq-C\rho$ by \eqref{eq-h} and $1\leq p_0'\leq C$,  we have
\[
 \int_{\widehat{\mathcal X}} \eta(H)\partial_c\rho
 \leq\int_{\widehat{\mathcal X}} p_0'(h+C_h)\eta(H)\partial_c\rho+C I(c).
\]
In particular the preceding bounds apply to
\(\int\eta(H)\partial_c\rho\). We can differentiate \(I(c)\)
using only \(H\) and \(\rho\), both smooth in \(c\). Since
\(\partial_cH=-h\), \(h\geq-C\), and \(\eta'\geq0\) is supported
on \([R,R+1]\), \eqref{eq-shell} gives
\[
\begin{aligned}
 I'(c)&=\int_{\widehat{\mathcal X}}\eta(H)\partial_c\rho-\int_{\widehat{\mathcal X}} h\eta'(H)\rho\\
 &\leq C I(c)+o(1)(1+\sqrt{M_c}).
\end{aligned}
\]
The density of $\rho$ relative to $\mu$ is bounded on $H\leq R+1$,
and $\eta(H)=1$ elsewhere. Thus $M_c\leq C+I(c)$.
Write $e=o(1)$ for a nonnegative error independent of $c$,
and we have
\[
 e\sqrt{M_c}\leq C e+\tfrac12 I(c)+\tfrac12 e^2.
\]
\end{proof}

Lemma~\ref{lem-metric-parameter} gives the initial estimate
\[
 I(0)\leq\left.\int_{\{H>R\}}\rho\right|_{c=0}=o(1).
\]
Applying Gronwall's inequality \cite{Gro19}, we get
\[
 \sup_{0\leq c\leq c_{\max}}I(c)
 \leq e^{C'c_{\max}}\bigl(I(0)+c_{\max}o(1)\bigr)=o(1).
\]
Together with \(M_c\leq C+I(c)\), this proves \eqref{eq-small}.
As \(\eta(H)=1\) on \(H\geq R+1\), the final assertion follows.
\end{proof}

\subsection{Auxiliary potentials and the metric on the resolution}
\label{sub-metric-conclusion}

In this subsection, we use the mass estimates and comparison to show that the
limiting metric has zero Lelong numbers along the central fiber.

\begin{lemma}
\label{lem-metric-auxlimits}
Let \(p\) be the solution of the second problem in \eqref{eq-dir}
at \(c=0\).
Fix an integer \(a>N/\alpha_0\), where \(\alpha_0\) gives the
initial Lelong number bound \eqref{eq:metric-initial-lelong-bound}.
As above, \(s_E\) is the canonical section of \(E\) with metric
\(h_E\), and \(\mu\) is the volume form induced by
\(q^*h_0\otimes h_E\). For each fixed \(c_{\max}>0\) and all sufficiently large \(j\), there
are \(q^*(\theta+\varepsilon_j\omega_0)\)-plurisubharmonic functions \(u_j^*\) on
\(\widehat{\mathcal X}\) and numbers \(r_j>0\) with \(r_j\to0\), such that
\begin{align}
 \nu(u_j^*,x)&\leq \frac{N}{\alpha}r_j
   \quad\text{for every }x\in\widehat{\mathcal X}, \text{and}
   \label{eq-metric-aux-nu}\\
 \int_{\widehat{\mathcal X}}
   \frac{|s_E|_{h_E}^2 e^{(1+c_{\max})u_j^*}}
        {(e^\varphi+|t|^{2a}e^{p^{(j)}})^{c_{\max}}}\mu
 &\leq C .\label{eq-metric-aux-integral}
\end{align}
Here \(\alpha>0\) and \(C\) may depend on \(a,c_{\max}\) but are
independent of \(j\).
\end{lemma}

\begin{proof}
\noindent\textbf{Step 1.} \emph{Comparison with prescribed densities.}
Take \(u=u_{c_{\max}}\) from \eqref{eq-dir} with
$$\psi=\log(e^{\widetilde p_k}+|t|^{2a}e^p).$$ Here \(\widetilde p_k\) is the
smooth approximant to \(p^{(k)}\) chosen in
Lemma~\ref{lem-metric-auxiliary-family}.

For the family \(u_c\), the quantities used to control the mass are
\[
 H=u_c-\psi,\qquad \rho=\frac{T_{u_c}^N}{V},\qquad
 I(c)=\int_{\widehat{\mathcal X}}\eta(H)\rho,
 \qquad \eta(H)=\frac{\log(1+\chi(H)^2)}{\log 2}.
\]
Here the cutoff function \(\chi=0\) on \((-\infty,R]\) and \(\chi=1\) on
\([R+1,\infty)\), where \(R\) is the threshold from
Lemma~\ref{lem-metric-parameter}. Outside the expression for
\(I(c)\) and its supremum, use \(H\) and \(\rho\) at
\(c=c_{\max}\).

For all sufficiently large $j$ set
\[
 m_j=\sup_{k>j}\limsup_{\delta,\tau\downarrow0}
              \limsup_{\gamma\downarrow0}\sup_{0\leq c\leq c_{\max}}I(c)
       +\frac{1+\int_{\widehat{\mathcal X}}\mu}{j}.
\]
By Lemma~\ref{lem-metric-mass}, \(m_j\to0\).
Choose a cutoff function \(0\leq\eta_1\leq1\) satisfying  $\eta_1(t)=0\ \text{for}\ t\leq R+1$
and $\eta_1(t)=1\ \text{for}\ t\ge R+2$. For each fixed pair \(j,k\),
the slack \(1/j\) in the definition, beyond the added mass
\(j^{-1}\int\mu\), allows us to choose \(\delta,\tau\) sufficiently
small and then \(\gamma\) sufficiently small that the mass of
\(\eta_1(H)\rho+j^{-1}\mu\) is at most \(m_j\). The thresholds can depend on \(j,k\).

Solve the first problem in \eqref{eq-dir} with boundary value
\(Q\) given by \eqref{eq-metric-fiber} and density
\[
 \frac{T_v^N}{V}=
 \frac{\eta_1(H)\rho+j^{-1}\mu}{\int_{\widehat{\mathcal X}}(\eta_1(H)\rho+j^{-1}\mu)} .
\]
Writing the two regions separately gives
\[
 \rho\leq
 \begin{cases}
 e^{C+c_{\max}(R+2)}\bigl(|s_E|_{h_E}^2+\gamma\bigr)\mu\leq C_R\mu,&H\leq R+2,\\
 \eta_1(H)\rho+j^{-1}\mu\leq m_j T_v^N/V,&H>R+2.
 \end{cases}
\]
Consequently
\begin{equation}\label{eq-metric-density-dom}
 \rho\leq C_R\mu+m_j T_v^N/V .
\end{equation}
Let $w_0$ solve the first problem with $g=2^N C_R$.
Take $M_0=\max\{1,2^N C_R\int_{\widehat{\mathcal X}}\mu\}$ in
Lemma~\ref{prop-exp}. Restricting to $\delta\leq\delta_j$
in the inner limits, we obtain \eqref{eq-collarint} for both
$w_0$ and $v$.
Next applying the bounded density case of Lemma~\ref{lem-level}
to \(w_0\) with \(r=1/2\) and \(c_{\max}=0\),
the competitor family \(\mathcal P(0)\) consists of smooth \(w\)
on the closed tube with \(T_w\geq0\) and \(w\leq Q\) on the
boundary. Take \(\psi=w=P_j-C_j'\) with \(C_j'\) chosen
as in the proof of Lemma~\ref{lem-metric-limit}.
It follows that
\[
 w_0\geq P_j-C_j'-C\geq-C_j .
\]
Set \(r_j=m_j^{1/N}\). For all sufficiently large \(j\), we have
\(r_j\leq1/2\).
We have \(T_{r_jv+(1-r_j)w_0}=r_jT_v+(1-r_j)T_{w_0}\).
Positivity of mixed products and \eqref{eq-metric-density-dom} give
\[
 T_{r_jv+(1-r_j)w_0}^N
 \geq m_j T_v^N+2^{-N}T_{w_0}^N\geq T_u^N .
\]
Since \(u=v=w_0=Q\) on the boundary, comparison principle yields
\[
 u\geq r_jv+(1-r_j)w_0\geq r_jv-C_j,
\]
with \(C_j\) independent of \(k,\delta,\tau,\gamma\).

\noindent\textbf{Step 2.} \emph{A simultaneous limit at fixed \(j\).}

Fix a sufficiently large \(j\). For each \(k>j\), choose \(\delta,\tau\)
along the outer sequence defining \(p^{(j)}\), and then choose \(\gamma\)
along the corresponding inner sequence. By the definition of \(m_j\)
and \eqref{eq-small}, the parameters can be chosen so that
\[
\int_{\widehat{\mathcal X}}
\bigl(\eta_1(H)\rho+j^{-1}\mu\bigr)\le m_j,
\qquad
M_{c_{\max}}
=\int_{\widehat{\mathcal X}}\rho\big|_{c=c_{\max}}\le C.
\]
We also require \(\delta,\tau,\gamma\le 1/k\) and
\[
\int_{K_k}
\bigl(|p-p^{(j)}|+|\widetilde p_k-p^{(k)}|\bigr)\,\mu
\le \frac1k,
\]
where \(K_k\) is the \(k\)-th compact set of the exhaustion.

We explain the simultaneous choice of the regularization
parameters. Fix $j$ sufficiently large. For each $k>j$,
first use the successive limits defining $p^{(j)}$ to
choose $\delta_{j,k},\tau_{j,k}>0$ sufficiently small,
and then choose $\gamma_{j,k}>0$ sufficiently small
along the corresponding inner sequence.

By the definition of $m_j$ and the uniform estimates
in Lemma \ref{lem-metric-mass}, these parameters can be chosen so that
\[
\int_{\widehat X}
\left(\eta_1(H)\rho+j^{-1}\mu\right)
\leq m_j,
\qquad
M_{c_{\max}}\leq C,
\]
while simultaneously satisfying
\[
\delta_{j,k},\tau_{j,k},\gamma_{j,k}
\leq \frac1k.
\]
Moreover, by the local $L^1$ convergence in Lemmas \ref{lem-metric-limit}
and \ref{lem-metric-auxiliary-family}, after taking the parameters sufficiently small,
we can arrange
\[
\int_{K_k}|p-p^{(j)}|\,\mu
\leq\frac1k,
\]
and
\[
\int_{K_k}
|\widetilde p_k-p^{(k)}|\,\mu
\leq\frac1k.
\]

Thus, for each fixed $j$, we obtain a diagonal sequence
of regularization parameters as $k\to\infty$ for which
all the above estimates hold simultaneously.
In particular, on every compact subset
$K\Subset\widehat X$, the corresponding sequences
converge in $L^1(K,\mu)$ to the prescribed limits.

Indeed, if $K\Subset\widehat X$, then $K\subset K_k$
for all sufficiently large $k$. Hence
\[
\int_K|p-p^{(j)}|\,\mu\longrightarrow0,
\]
and
\[
\begin{aligned}
\int_K|\widetilde p_k-\phi|\,\mu
&\leq
\int_K|\widetilde p_k-p^{(k)}|\,\mu\\
&\quad+
\int_K|p^{(k)}-\phi|\,\mu
\longrightarrow0.
\end{aligned}
\]
Consequently, after passing to a common subsequence,
both convergences also hold almost everywhere.

By \eqref{eq-collarint}, the sequence \(v\) cannot tend locally uniformly to
\(-\infty\). The comparison \(u\ge r_jv-C_j\) rules out the same
possibility for \(u\). The uniform upper bounds and Lemma~\ref{lem:uniform-exponential-integrability} therefore
allow us, after passing to a further subsequence, to assume that
\[
u\longrightarrow u_j^*,
\qquad
v\longrightarrow v_j^*
\quad\text{in }L^1_{\mathrm{loc}}\text{ and almost everywhere}.
\]
Since \(j\) is fixed and \(\delta\to0\), passing to the limit in the
positivity inequalities shows that both limits are
\(q^*(\theta+\varepsilon_j\omega_0)\)-plurisubharmonic.
The comparison passes to the limit almost everywhere, and then to
the canonical representatives by local averaging:
\[
u_j^*\ge r_jv_j^*-C_j.
\]
By Fatou's lemma and \eqref{eq-collarint},
$$\int_{\widehat{\mathcal X}} e^{-\alpha v_j^*}\mu\leq C$$ with $\alpha>0$ independent of $j$.

If $\nu(v_j^*,x)>N/\alpha$, we could choose
$N/\alpha<d<\nu(v_j^*,x)$. Then $v_j^*(z)\leq d\log|z|^2+O(1)$,
so $$\int_{B(0,r)}e^{-\alpha v_j^*}\mu \ge C_{j,x,d}^{-1}\int_0^r s^{2N-1-2\alpha d}\,ds=+\infty.$$ It is a contradiction. Thus
\[
 \nu(u_j^*,x)\leq r_j\nu(v_j^*,x)\leq \frac{N}{\alpha}r_j .
\]
This proves \eqref{eq-metric-aux-nu}.

Along the same diagonal,
\[
 e^\psi\longrightarrow e^\varphi+|t|^{2a}e^{p^{(j)}}
 \quad\text{almost everywhere}.
\]
Since \(p^{(j)}\) is
bounded, and \(\widehat X_0\) has measure zero, the limit is positive off \(\widehat X_0\). At \(c=c_{\max}\), the
densities
\[
\frac{\rho}{\mu}
=
\frac{(|s_E|_{h_E}^2+\gamma)e^{(1+c_{\max})u}}
     {(e^\psi)^{c_{\max}}}
\longrightarrow
\frac{|s_E|_{h_E}^2e^{(1+c_{\max})u_j^*}}
     {(e^\varphi+|t|^{2a}e^{p^{(j)}})^{c_{\max}}}
\qquad \text{almost everywhere}.
\]
Finally, by Fatou's lemma,
\[
\begin{aligned}
\int_{\widehat{\mathcal X}}
\frac{|s_E|_{h_E}^2 e^{(1+c_{\max})u_j^*}}
     {\bigl(e^\varphi+|t|^{2a}e^{p^{(j)}}\bigr)^{c_{\max}}}\,\mu
&\le \liminf_{k\to\infty}
      \int_{\widehat{\mathcal X}}\rho\\
&= \liminf_{k\to\infty} M_{c_{\max}}
\le C.
\end{aligned}
\]

\end{proof}

The final proposition constructs a singular metric with semipositive
curvature and zero Lelong numbers on the resolved central fiber.

\begin{proposition}\label{prop-metric}
In the setting \ref{kahler-setting},
after shrinking \(\Delta\), the line bundle \(q^*K_{\mathcal X}\)
admits a singular Hermitian metric whose curvature current is
semipositive and whose Lelong numbers vanish along
\(f^{-1}(0)\).
\end{proposition}

\begin{proof}
\medskip\noindent\textbf{Step 1.} \emph{Construction of the limiting metric potential.}
If \(N=\dim\widehat{\mathcal X}=1\), then \(\pi\) is a finite
map of normal curves. The general fiber is connected and reduced,
so the degree is one. Hence \(\mathcal X\cong\Delta\),
and pulling back the flat metric on \(K_\Delta\) proves the claim.

Assume \(N\geq2\) and shrink the disk as in
Subsection~\ref{sub-measure}. The hypothesis gives
\eqref{eq-metric-positivity}. Lemmas~\ref{lem-metric-collar}
and~\ref{lem-metric-dirichlet} provide the common boundary values
and the solutions at \(c=0\). By Lemma~\ref{lem-metric-limit},
using the uniform integrability of Lemma~\ref{prop-exp}, we can fix
\(p^{(j)},\varphi\) and \(\alpha_0>0\) such that
\[
 q^*\theta+dd^c\varphi\geq0,\qquad
 \nu(\varphi,x)\leq N/\alpha_0,\qquad
 \sup_j\sup_{\widehat{\mathcal X}}p^{(j)}\leq C .
\]
Choose an integer \(a>N/\alpha_0\). For arbitrary fixed \(c_{\max}>0\),
apply Lemma~\ref{lem-metric-auxlimits} to these potentials.
It gives \(u_j^*\) satisfying both \eqref{eq-metric-aux-nu} and
\eqref{eq-metric-aux-integral}.

\medskip\noindent\textbf{Step 2.} \emph{The local weighted estimate.}
Fix \(x\in\widehat X_0\). If \(\nu(\varphi,x)>0\), take any
\(0<\lambda_x<\nu(\varphi,x)\). The logarithmic growth estimate
\cite[Chapter III]{De12} gives
\begin{equation}\label{eq-pole}
 \varphi(z)\leq\lambda_x\log|z|^2+O(1)
\end{equation}
in coordinates centered at \(x\).
Since \(t(x)=0\), we also have \(|t(z)|\leq C|z|\). On a sufficiently
small coordinate ball \(B(0,r)\) with \(r<1\), the uniform upper
bound for \(p^{(j)}\) and \eqref{eq-pole} give
\[
 e^{\varphi(z)}+|t(z)|^{2a}e^{p^{(j)}}
 \leq C\bigl(|z|^{2\lambda_x}+|z|^{2a}\bigr)
 \leq C'|z|^{2\lambda_x}.
\]

Let \(e_E\) be a local holomorphic frame of \(\mathcal O(E)\) on
\(B(0,r)\), and write \(s_E=g_Ee_E\), where \(g_E\) is a local equation
of \(E\) with its multiplicities. After shrinking the ball, the smooth
positive functions \(|e_E|_{h_E}^2\) and \(\mu/d\lambda_z\) are bounded
below by positive constants. In particular,
\[
|s_E|_{h_E}^2\,\mu
= |g_E|^2 |e_E|_{h_E}^2 \frac{\mu}{d\lambda_z}\,d\lambda_z
\ge C_0^{-1}|g_E|^2\,d\lambda_z.
\]

Combining these inequalities and applying \eqref{eq-metric-aux-integral},
we obtain
\[
\begin{aligned}
&\int_{B(0,r)}
|g_E|^2 e^{(1+c_{\max})u_j^*}
|z|^{-2c_{\max}\lambda_x}\,d\lambda_z \\
&\qquad\le C_0 C'^{-c_{\max}}
\int_{B(0,r)}
\frac{|s_E|_{h_E}^2 e^{(1+c_{\max})u_j^*}}
     {\bigl(e^\varphi+|t|^{2a}e^{p^{(j)}}\bigr)^{c_{\max}}}\,\mu
<+\infty .
\end{aligned}
\]

Let \(\Phi_j\) be a smooth local potential for
\(q^*(\theta+\varepsilon_j\omega_0)\). Since \(u_j^*+\Phi_j\) and
\(\log|g_E|^2\) are plurisubharmonic and the exponential is convex
and increasing, the function
\[
\exp\!\bigl(\log|g_E|^2+(1+c_{\max})(u_j^*+\Phi_j)\bigr)
\]
is plurisubharmonic. It differs from
\(|g_E|^2e^{(1+c_{\max})u_j^*}\) by the smooth factor
\(e^{(1+c_{\max})\Phi_j}\), which is bounded above and bounded away
from zero on a smaller coordinate ball.

For \(0<|z|<r/2\), the ball \(B(z,|z|/2)\) lies in \(B(0,r)\) and
has Euclidean volume proportional to \(|z|^{2N}\). Moreover,
\(|\zeta|\le \tfrac32|z|\) on \(B(z,|z|/2)\). Thus the submean
inequality and the preceding weighted integrability estimate give
\[
\begin{aligned}
|g_E(z)|^2e^{(1+c_{\max})u_j^*(z)}
&\le C_j|z|^{-2N}
   \int_{B(z,|z|/2)}
   |g_E(\zeta)|^2e^{(1+c_{\max})u_j^*(\zeta)}\,d\lambda_\zeta\\
&\le C_j\left(\frac32\right)^{2c_{\max}\lambda_x}
   |z|^{2c_{\max}\lambda_x-2N}
   \int_{B(0,r)}
   |g_E(\zeta)|^2e^{(1+c_{\max})u_j^*(\zeta)}
   |\zeta|^{-2c_{\max}\lambda_x}\,d\lambda_\zeta\\
&\le C_j'|z|^{2c_{\max}\lambda_x-2N}.
\end{aligned}
\]

Take logarithms to get
\[
\log|g_E(z)|^2+(1+c_{\max})u_j^*(z)
\le (c_{\max}\lambda_x-N)\log|z|^2+\log C_j'.
\]
By additivity of Lelong numbers and the identity
\(\nu(\log|g_E|^2,x)=\operatorname{ord}_x(E)\),
\[
\begin{aligned}
 c_{\max}\lambda_x-N\leq \nu\bigl(\log|g_E|^2+(1+c_{\max})u_j^*,x\bigr)
&=\nu(\log|g_E|^2,x)+(1+c_{\max})\nu(u_j^*,x)\\
&=\operatorname{ord}_x(E)+(1+c_{\max})\nu(u_j^*,x).
\end{aligned}
\]

\medskip\noindent\textbf{Step 3.} \emph{Vanishing of the Lelong numbers.}
Then by \eqref{eq-metric-aux-nu},
\[
 c_{\max}\lambda_x\leq N+\operatorname{ord}_x(E)
                         +(1+c_{\max})\frac{N}{\alpha}r_j .
\]
First send \(j\to\infty\) at fixed \(c_{\max}\), so that \(r_j\to0\)
and then let \(\lambda_x\uparrow\nu(\varphi,x)\). So we obtain
\[
 \nu(\varphi,x)\leq\frac{N+\operatorname{ord}_x(E)}{c_{\max}},
\]
which also holds when \(\nu(\varphi,x)=0\).
The potential \(\varphi\) was fixed before choosing \(c_{\max}\), so
letting \(c_{\max}\to\infty\) gives \(\nu(\varphi,x)=0\) at every
\(x\in\widehat X_0\).

The singular Hermitian metric
\[
 h=(q^*h_0)e^{-\varphi}
 \quad\text{on }q^*K_{\mathcal X}
\]
has curvature current \(q^*\theta+dd^c\varphi\geq0\).
Its local weights differ from \(\varphi\) by smooth functions,
so their Lelong numbers vanish along \(f^{-1}(0)\).
\end{proof}

\section{Relative semiampleness and extension for K\"ahler one-parameter degenerations}
\label{sec-matsu-questionsAbundant}

In this section, we give an affirmative answer to Matsumura's extension problem~\cite[Problem~1.8]{Mat22} when the
canonical bundle is nef along each irreducible component of the central
fiber and at least one smooth fiber is abundant.  Combined with OpenAI's solution for abundance conjecture, this gives an affirmative answer to Matsumura's Problem~1.8
\cite[Problem~1.8]{Mat22} without any further assumptions.

\begin{theorem}
\label{thm-matsu-abundantExtension}
Let $\pi:X\to\Delta$ be a K\"ahler one-parameter degeneration with $X_0=\sum_{i=1}^kD_i$.
Suppose that
$K_{\mathcal{X}/\Delta}|_{D_i}$ is nef for each $i$, and that
 there exists a base point $\xi\neq 0$ such that $K_{X_{\xi}}$ is abundant, i.e.,
\begin{equation}
\label{eq-matsu-oneFiberAbundance}
\kappa(X_{\xi},K_{X_{\xi}})=\nu(X_{\xi},K_{X_{\xi}}).
\end{equation}
Then after shrinking the disk centered at $0$, there exists an
integer $d\geq1$ such that
\begin{enumerate}[\rm{(}i\rm{)}]
\item\label{item-matsu-conclusionRelativeGeneration}
$K_X^{\otimes d}$ is generated relative to
$\pi:X\to\Delta$;

\item\label{item-matsu-conclusionSemipositiveMetric}
$K_X$ carries a smooth Hermitian metric with
semipositive curvature;

\item\label{item-matsu-conclusionTorsionFreeness}
for every $m\geq1$ and $q\geq0$,
\[
  R^q\pi_*K_X^{\otimes m}
\]
is torsion free, and thus locally free on $\Delta$;

\item\label{item-matsu-conclusionExtension}
for every $m\geq1$, the restriction map
\[
  H^0(X,K_X^{\otimes m})
  \longrightarrow H^0(X_0,K_X^{\otimes m}|_{X_0})
\]
is surjective.
\end{enumerate}
\end{theorem}

\begin{remark}\label{rk-oai-abdan}
Recall that OpenAI announced the results in
\cite[Theorem~1.1]{OAI26a} and \cite[Theorem~1.2]{OAI26b}.
\cite[Theorem~1.1]{OAI26a} establishes Campana's orbifold
Iitaka subadditivity, which implies the logarithmic Iitaka
subadditivity, which is  required in \cite[Theorem~1.2]{OAI26b}.
The latter establishes log abundance for compact K\"ahler
varieties in arbitrary dimension.
In particular, these results imply that every nef canonical
bundle on a smooth compact K\"ahler manifold is semiample.
Thus the  abundance hypothesis for one fiber in
Theorem \ref{thm-matsu-abundantExtension} is automatic.
Consequently, Theorem \ref{thm-matsu-abundantExtension}
gives an affirmative answer to Matsumura's Problem~1.8
\cite[Problem~1.8]{Mat22} without any further assumption.
\end{remark}

\subsection{Relative semiampleness criterion}
Recall that
Fujino's relative semiampleness characterization
\cite[Remark~2.7]{F10} (see also
\cite[Lemma~3.12]{Fuj10}) states that, for a proper
surjective morphism between normal algebraic varieties,
a nef and abundant Cartier divisor is semiample if and
only if its relative section algebra is finitely generated.
However, this  criterion does not directly apply
to a general K\"ahler morphism.

We establish the following criterion for a K\"ahler morphism.

\begin{lemma}
\label{lem-matsu-relativeSemiampleness}
Let $S\subset\mathbb C$ be a disk centered at $0$, and let
$\pi:X\to S$ be a proper surjective K\"ahler morphism with
connected fibers from a connected complex manifold.
Put $X_t=\pi^{-1}(t)$.
Let $L$ be a $\pi$-nef line bundle, where nefness is
understood in the analytic sense on the reduced compact fibers.
Assume that
\begin{enumerate}[\rm{(}1\rm{)}]
\item the relative section algebra
$\mathcal R(X/S,L)=\bigoplus_{j\geq0}\pi_*L^{\otimes j}$
is locally finitely generated over $\mathcal O_S$;
\item There exists a nonempty Zariski open subset $U\subset S$
such that $L|_{X_t}$ is semiample for each $t\in U$.
\end{enumerate}
Then, after replacing $S$ by a smaller disk centered at $0$,
$L$ is $\pi$-semiample, i.e., there is an integer $d\geq1$
such that the evaluation map
\[
  \pi^*\pi_*L^{\otimes d}\longrightarrow L^{\otimes d}
\]
is surjective.
\end{lemma}

Our proof combines Nakayama's relative  Iitaka
reduction theorem (Lemma~\ref{lem-nakayama-relativeIitaka})
with Fujino's  finite generation criterion
(\cite[Lemma~23.4]{Fu22}).
The former produces an auxiliary projective morphism
$g:Z\to S$, to which the latter can be applied.

We first give Nakayama's relative Iitaka reduction theorem.

\begin{lemma}[{\cite[Proposition~2.17]{Nakayama87}}]
\label{lem-nakayama-relativeIitaka}
Let $\rho:X\to S$ be a proper surjective morphism from a
normal complex variety onto a complex variety, and let $L$
be a line bundle on $X$. Assume that
\begin{enumerate}[\rm{(}1\rm{)}]
\item every irreducible component $\Gamma$ of every fiber
of $\rho$ belongs to Fujiki's class $\mathcal C$, and
$L|_\Gamma$ is quasi-nef;
\item $L|_{X_t}$ is good for a general $t\in S$.
\end{enumerate}
Then, for any $s\in S$, after replacing $S$ by an open
neighborhood $S_1$ of $s$, there exist complex manifolds
$Y$ and $Z$, a proper bimeromorphic morphism
$\mu:Y\to X_1$, a proper fiber space (i.e., a proper surjective morphism
with connected general fibers) $h:Y\to Z$, and
a projective surjective morphism $g:Z\to S_1$, where
$X_1:=\rho^{-1}(S_1)$ and $\rho_1:=\rho|_{X_1}$,
such that
\[
\begin{array}{ccc}
Y&\xrightarrow{\ h\ }&Z\\
\downarrow\mu&&\downarrow g\\
X_1&\xrightarrow{\ \rho_1\ }&S_1
\end{array}
\]
is commutative, and there exists a $g$-nef
$\mathbb Q$-divisor $H$ on $Z$ satisfying
\begin{enumerate}[\rm{(}i\rm{)}]
\item $H|_{Z_t}$ is nef and big \footnote{It follows from  the proof of Corollary~3.14 that the word ``big'' is missing after ``nef and'' in
 \cite[Proposition~2.17.(d)]{Nakayama87}.} for a general $t\in S_1$,
where $Z_t:=g^{-1}(t)$;
\item $\mu^*L\sim_{\mathbb Q}h^*H$.
\end{enumerate}

\end{lemma}

Now we are ready to prove Lemma \ref{lem-matsu-relativeSemiampleness}.

\begin{proof}[Proof of Lemma \ref{lem-matsu-relativeSemiampleness}]
Since $\pi$ is a K\"ahler morphism, every reduced fiber is
a compact K\"ahler space. In particular, each irreducible
component $\Gamma$ of every fiber belongs to Fujiki's
class $\mathscr C$.
Moreover, $L|_\Gamma$ is clearly quasi-nef in Nakayama's sense
(\cite[Definition~2.6]{Nakayama87}).
By the generic smoothness theorem
(e.g., \cite[Theorems~1.21, 1.22 and 2.8]{PR94}),
there exists a dense Zariski open subset
$S^\circ\subset S$ over which $\pi$ is smooth.
Then $L|_{X_t}$ is semiample for a general
$t\in S$, with $X_t$ smooth.
By considering the Kodaira morphism associated with a
globally generated positive tensor power of $L$,
\cite[Remark~2.11.1]{Nakayama87} shows that this tensor
power is good and thus
$L$ is good in Nakayama's sense (\cite[Definition~2.11]{Nakayama87}).

Thus we may apply Lemma~\ref{lem-nakayama-relativeIitaka}
at $s=0$ and shrinking $S$  to obtain a commutative diagram
\[
\begin{array}{ccc}
Y&\xrightarrow{\ h\ }&Z\\
\downarrow\mu&&\downarrow g\\
X&\xrightarrow{\ \pi\ }&S,
\end{array}
\]
where $Y$ and $Z$ are complex manifolds,
$\mu:Y\to X$ is a proper bimeromorphic morphism,
$h:Y\to Z$ is a proper fiber space, and
$g:Z\to S$ is projective.
Moreover, there exists a $g$-nef $\mathbb Q$-divisor
$H$ on $Z$ such that $H|_{Z_t}$ is nef and big for
a general $t\in S$, and
\[
  \mu^*L\sim_{\mathbb Q}h^*H.
\]
In particular,  we have
\begin{equation}\label{two-iso-push}
    \mu_*\mathcal O_Y=\mathcal O_X, \qquad  h_*\mathcal O_Y=\mathcal O_Z.
\end{equation}

\medskip\noindent\textbf{Step 1.} \emph{Relative   semiampleness of $D$}


Choose an integer $r\geq1$ sufficiently divisible such
that $D:=rH$ is a Cartier divisor and
\[
  \vartheta:
  \mu^*L^{\otimes r}
  \xrightarrow{\ \cong\ }
  h^*\mathcal O_Z(D).
\]
Note that $D$ is $g$-nef and $g$-big.
Furthermore, for each
integer $k\geq0$, the projection formula and
\eqref{two-iso-push} give
\[
\begin{aligned}
  g_*\mathcal O_Z(kD)
  &\cong g_*h_*h^*\mathcal O_Z(kD)\\
  &\cong (g\circ h)_*h^*\mathcal O_Z(kD)\\
  &\cong (\pi\circ\mu)_*\mu^*L^{\otimes rk}\\
  &\cong \pi_*\mu_*\mu^*L^{\otimes rk}\\
  &\cong \pi_*L^{\otimes rk}.
\end{aligned}
\]
These isomorphisms are compatible with multiplication and thus
\begin{equation}\label{iso-alge-DL}
   \bigoplus_{k\geq0}g_*\mathcal O_Z(kD)
  \cong
  \bigoplus_{k\geq0}\pi_*L^{\otimes rk}
\end{equation}
as graded $\mathcal O_S$-algebras.
The RHS is the $r$-th Veronese subalgebra
of $\mathcal R(X/S,L)$, and is therefore locally
finitely generated over $\mathcal O_S$.

Note that  $g:Z\to S$ is projective, $Z$ is smooth, $S$ is a
normal Stein space, and $D$ is $g$-nef and $g$-big.  Then by Fujino's  criterion
\cite[Lemma~23.4]{Fu22} for relative semiampleness, we obtain that $D$ is semiample, i.e., there exists an integer
$a\geq1$ such that the evaluation map
\[
  g^*g_*\mathcal O_Z(aD)
  \longrightarrow\mathcal O_Z(aD)
\]
is surjective.

\medskip\noindent\textbf{Step 2.} \emph{Relative   semiampleness of $L$}


By the the graded algebra isomorphism \eqref{iso-alge-DL} and
the commutativity $\pi\circ\mu=g\circ h$, we obtain isomorphisms
\begin{equation}\label{gra-com-iso-mupi}
   \begin{aligned}
  \mu^*\pi^*\pi_*L^{\otimes ra}
  &\cong (\pi\circ\mu)^*\pi_*L^{\otimes ra}\\
  &\cong (g\circ h)^*\pi_*L^{\otimes ra}\\
  &\cong h^*g^*\pi_*L^{\otimes ra}\\
  &\cong h^*g^*g_*\mathcal O_Z(aD).
\end{aligned}
\end{equation}
Via
$\vartheta^{\otimes a}$,  we obtain
\begin{equation}\label{vartheta-tens-ra}
    \mu^*L^{\otimes ra}
  \cong h^*\mathcal O_Z(aD).
\end{equation}

Let
\[
  \operatorname{ev}_{\pi}:
  \pi^*\pi_*L^{\otimes ra}\longrightarrow L^{\otimes ra}
\]
and
\[
  \operatorname{ev}_{g}:
  g^*g_*\mathcal O_Z(aD)\longrightarrow\mathcal O_Z(aD)
\]
be the natural evaluation maps.

Under isomorphisms \eqref{gra-com-iso-mupi} and  \eqref{vartheta-tens-ra}, the pullback morphism
\[
  \mu^*\operatorname{ev}_{\pi}:
  \mu^*\pi^*\pi_*L^{\otimes ra}
  \longrightarrow\mu^*L^{\otimes ra}
\]
corresponds to
\[
  h^*\operatorname{ev}_{g}:
  h^*g^*g_*\mathcal O_Z(aD)
  \longrightarrow h^*\mathcal O_Z(aD).
\]
Since $\operatorname{ev}_{g}$ is surjective,  it follows that $\mu^*\operatorname{ev}_{\pi}$
is surjective.

Let
\[
  \mathfrak a
  :=
  \operatorname{im}\left(
    \pi^*\pi_*L^{\otimes ra}
    \otimes L^{\otimes(-ra)}
    \longrightarrow\mathcal O_X
  \right)
\]
be the evaluation ideal.
Since $\mu^*\operatorname{ev}_{\pi}$ is surjective,
the morphism
\[
\begin{aligned}
  \mu^*\operatorname{ev}_{\pi}
  \otimes\operatorname{id}_{\mu^*L^{\otimes(-ra)}}:
  &\ \mu^*\pi^*\pi_*L^{\otimes ra}
  \otimes\mu^*L^{\otimes(-ra)}\\
  &\longrightarrow
  \mu^*L^{\otimes ra}
  \otimes\mu^*L^{\otimes(-ra)}
  \cong\mathcal O_Y
\end{aligned}
\]
is surjective. Its image is precisely the extended ideal
$\mathfrak a\mathcal O_Y$.
Thus $\mathfrak a\mathcal O_Y=\mathcal O_Y$.

Note that  $\mathfrak a=\mathcal O_X$. Indeed, suppose that $\mathfrak a_x$ is a proper ideal in
$\mathcal O_{X,x}$ for some $x\in X$.
Choose $y\in\mu^{-1}(x)$.
Then
\[
  \mathfrak a_x\mathcal O_{Y,y}
  \subseteq\mathfrak m_{X,x}\mathcal O_{Y,y}
  \subseteq\mathfrak m_{Y,y},
\]
contradicting
$\mathfrak a\mathcal O_Y=\mathcal O_Y$.

Then by the definition of $\mathfrak a$ and the invertibility
of $L^{\otimes ra}$, the evaluation map
\[
  \pi^*\pi_*L^{\otimes ra}
  \longrightarrow L^{\otimes ra}
\]
is surjective.
Taking $d=ra$ then  completes the proof of Lemma \ref{lem-matsu-relativeSemiampleness}.
\end{proof}

\subsection{Relative finite generation of canonical graded algebra}

We first recall the following relative
finite generation  by Fujino (see \cite{F15} for its absolute version).

\begin{lemma}[{\cite[Theorem~1.22]{Fu22}}]\label{lem-Fu-finige}
    Let $\pi: X \rightarrow Y$ be a proper morphism from a K\"ahler manifold $X$ to a complex analytic space $Y$. Let $\Delta$ be an effective $\mathbb{Q}$-divisor on $X$ such that $\lfloor\Delta\rfloor=0$ and that $\operatorname{Supp} \Delta$ is a simple normal crossing divisor on $X$. Then
$$
R\left(X / Y, K_X+\Delta\right)=\bigoplus_{m \in \mathbb{N}} \pi_* \mathcal{O}_X\left(\left\lfloor m\left(K_X+\Delta\right)\right\rfloor\right)
$$
is a locally finitely generated graded $\mathcal{O}_Y$-algebra, where $\mathcal{O}_X\left(\left\lfloor m\left(K_X+\Delta\right)\right\rfloor\right)$ is understood as $\omega_X^{\otimes m} \otimes \mathcal{O}_X(\lfloor m \Delta\rfloor)$.
\end{lemma}

We now recall the global stability of canonical semiampleness in a smooth fiberwise K\"ahler family.

\begin{lemma}[{\cite[Theorem 3.16]{CRW26b}}]\label{lem-open-semiample}
Let $\varpi:\mathcal{X}\to \Delta$ be a smooth family of compact K\"ahler manifolds. If the canonical line bundle of one fiber $X_0$ is semiample, then the canonical line bundles of all fibers are semiample.
\end{lemma}

We now give the global stability  of canonical nefness for K\"ahler one-parameter degenerations, stated in the following form.

\begin{lemma}[{\cite[Theorem 4.2]{CRW26b}}]\label{lemma-nef-degeneration}
Let  \(\pi:\mathcal{X}\to\Delta\) be a K\"ahler one-parameter degeneration with $X_0=\sum_{i=1}^kD_i$.
Suppose that
$K_{\mathcal{X}/\Delta}|_{D_i}$ is nef for each $i$. Then $K_{X_t}$ is nef for
each $t\neq 0$.
Consequently, $K_{\mathcal{X}/\Delta}$ is $\pi$-nef.
\end{lemma}

By Nakayama \cite[Theorem 5.5]{Nakayama87} and Fujino \cite[Theorem 4.8]{F10}, abundance is equivalent to semi-ampleness for canonical line bundles of compact K\"ahler manifolds  under the nef condition.

\begin{lemma}\label{lem-abun=semiam}
Let $X$ be a compact complex manifold in the Fujiki class
$\mathscr{C}$, and assume that $K_X$ is nef. Then the following
conditions are equivalent:
\begin{enumerate}[\rm{(}i\rm{)}]
\item $K_X$ is abundant, i.e.,
\[
\kappa(X)=\nu(K_X).
\]
\item $K_X$ is semi-ample.
\end{enumerate}
\end{lemma}

\subsection{Proof of Theorem \ref{thm-matsu-abundantExtension}}

We are now ready to prove Theorem \ref{thm-matsu-abundantExtension}.

\begin{proof}[Proof of Theorem \ref{thm-matsu-abundantExtension}]
It follows from Lemma \ref{lem-Fu-finige} with zero boundary that the relative
canonical algebra
\[
  \bigoplus_{j\geq0}\pi_*K_X^{\otimes j}
\]
is locally finitely generated.  By Lemmas \ref{lem-open-semiample},
\ref{lemma-nef-degeneration} and \ref{lem-abun=semiam},
$K_{X_t}$ is semiample for each
$t\in\Delta\setminus\{0\}$.  Since $K_X|_{X_t}\cong K_{X_t}$ by the adjunction formula,
$K_X|_{X_t}$ is semiample for each
$t\in\Delta\setminus\{0\}$. We apply Lemma \ref{lem-matsu-relativeSemiampleness} to
$L=K_X$ and obtain an integer $d\geq1$ such that the evaluation map
\[
  \pi^*(\pi_*K_X^{\otimes d})
  \longrightarrow K_X^{\otimes d}
\]
is surjective after shrinking the disk.
This proves \ref{item-matsu-conclusionRelativeGeneration}.

Since the direct image $\pi_*K_X^{\otimes d}$ of $K_X^{\otimes d}$  is torsion free and the base is
a smooth curve, it is locally free.
After shrinking the disk again,  we  choose a frame $s_1,\ldots,s_N$ of $\pi_*K_X^{\otimes d}$.
Let $S_1,\ldots,S_N$ be the corresponding global sections of
$K_X^{\otimes d}$ under the natural isomorphism
\[
  H^0(\Delta,\pi_*K_X^{\otimes d})
  \cong H^0(X,K_X^{\otimes d}).
\]
By \ref{item-matsu-conclusionRelativeGeneration},
$S_1,\ldots,S_N$ generate $K_X^{\otimes d}$ on $X$.

In a local frame $e$ of $K_X$, write
$S_j=f_je^{\otimes d}$.
The weights
\begin{equation}
\label{eq-matsu-smoothFubiniStudy}
  \varphi=\frac{1}{d}\log\left(\sum_{j=1}^N|f_j|^2\right)
\end{equation}
define a smooth Hermitian metric $h_K$ on $K_X$, with
\[
  \sqrt{-1}\,\Theta_{h_K}(K_X)
  =\sqrt{-1}\,\partial\bar\partial\varphi\geq0.
\]
 This proves
\ref{item-matsu-conclusionSemipositiveMetric}.

For each integer $m\geq1$, equip $K_X^{\otimes(m-1)}$
with the induced metric $h_{m-1}:=h_K^{\otimes(m-1)}$, which
 is smooth and has semipositive curvature.
Applying \cite[Corollary 1.5]{Mat22} to
$(K_X^{\otimes(m-1)},h_{m-1})$, we obtain that
\[
  R^q\pi_*\bigl(K_X\otimes K_X^{\otimes(m-1)}
  \otimes\mathcal I(h_{m-1})\bigr)
  \cong R^q\pi_*K_X^{\otimes m}
\]
is torsion free for each $m\geq1$ and $q\geq0$. This proves  \ref{item-matsu-conclusionTorsionFreeness}.

For each $m\geq1$, since
$\mathcal I(h_K^{\otimes(m-1)})=\mathcal O_X$,  applying
\cite[Corollary 1.9]{Mat22} to
$$(F,h)=(K_X^{\otimes(m-1)},h_K^{\otimes(m-1)})$$
gives the surjectivity \ref{item-matsu-conclusionExtension} (the torsion freeness of
$R^1\pi_*K_X^{\otimes m}$ together with
the restriction exact sequence and Cartan's Theorem~B
also gives this surjectivity).
\end{proof}

\section*{AI Declaration}
The authors used ChatGPT as an auxiliary tool to explore extension for Fujiki one-parameter degenerations, especially  in computing
Monge--Amp\`ere masses and deriving uniform estimates. The authors also used DeepSeek to revise sentences and improve the organization and readability. After using these tools, the authors reviewed and edited the content as needed and take full responsibility for the content of the paper.

\end{document}